\documentclass[a4paper,11pt,reqno]{amsart}
\usepackage[a4paper,textwidth=148mm,textheight=230mm,centering,headsep=5mm,footskip=10mm]{geometry}
\usepackage[T1]{fontenc}
\usepackage[utf8]{inputenc}
\usepackage{amssymb}
\usepackage{mathrsfs}
\usepackage{lmodern}
\usepackage{microtype}
\usepackage{needspace}
\usepackage{pgfplots}
\pgfplotsset{compat=1.16}
\usepgfplotslibrary{fillbetween}
\usetikzlibrary{decorations.pathreplacing}
\usepackage{enumitem}

\setlist[enumerate]{before={}}
\usepackage[hidelinks]{hyperref}
\hypersetup{
  pdftitle={Uniqueness, nondegeneracy and sharp radial coercivity for mixed-dispersion Schr\"odinger equations},
  pdfauthor={Basti\'an Aceit\'on and Salom\'on Alarc\'on},
  pdfsubject={Geometry of positive profiles and the radial spectral gap},
  pdfkeywords={Mixed dispersion, uniqueness, nondegeneracy, radial spectral gap, Pohozaev identity, Nehari manifold}
}
\numberwithin{equation}{section}
\newtheorem{theorem}{Theorem}[section]
\newtheorem{proposition}[theorem]{Proposition}
\newtheorem{lemma}[theorem]{Lemma}
\newtheorem{corollary}[theorem]{Corollary}
\theoremstyle{remark}

\newcommand{\R}{\mathbb{R}}
\newcommand{\dd}{\,\mathrm{d}}

\newcommand{\spanop}{\operatorname{span}}
\allowdisplaybreaks[1]
\AtBeginDocument{%
  \setlength{\abovedisplayskip}{10pt plus 2pt minus 2pt}%
  \setlength{\belowdisplayskip}{10pt plus 2pt minus 2pt}%
  \setlength{\abovedisplayshortskip}{4pt plus 2pt}%
  \setlength{\belowdisplayshortskip}{8pt plus 2pt minus 2pt}%
  \setlength{\jot}{4pt}%
  \setlength{\parskip}{1.5pt plus 0.5pt}%
}
\newcommand{\Neh}{\mathcal{N}_{p}}
\title[Uniqueness and sharp radial coercivity]
  {Uniqueness, nondegeneracy and sharp radial coercivity for mixed-dispersion Schr\"odinger equations}

\author{Basti\'an Aceit\'on}
\address{Departamento de Matem\'atica, Universidad T\'ecnica Federico Santa Mar\'ia,
Avenida Espa\~na 1680, Casilla 110-V, Valpara\'iso 2390123, Chile}
\email{bastian.aceiton@sansano.usm.cl}

\author{Salom\'on Alarc\'on}
\address{Departamento de Matem\'atica, Universidad T\'ecnica Federico Santa Mar\'ia,
Avenida Espa\~na 1680, Casilla 110-V, Valpara\'iso 2390123, Chile}
\email{salomon.alarcon@usm.cl}

\date{}
\begin{document}
\begin{abstract}
Let $N\ge2$, $\gamma,\beta,\omega>0$, and let $p>1$ be $H^{2}$-subcritical.
For $\beta^{2}\ge4\gamma\omega$ we prove that $\gamma\Delta^{2}u-\beta\Delta u+\omega u=u^{p}$ in $\R^{N}$ has a unique positive $H^{2}$ solution up to translations.
The solution is nondegenerate and has Morse index one.
For $\beta^{2}>4\gamma\omega$, this answers a question of Bonheure, Cast\'eras, Moreira dos Santos, and Nascimento.
The main step is to prove radial coercivity at every positive profile without assuming minimality.
We recast the constrained radial problem as a cooperative system for a flux and a centered primitive.
The logarithmic slope $X(r)=-ru'(r)/u(r)$ of the centered profile generates a positive comparison pair for this system.
A local Pohozaev identity and a flux comparison yield a positive remainder in the equation for the flux of $X$.
This remainder gives both $X'(r)>0$ for $r>0$ and, through a coupled Picone identity, a strict radial spectral gap.
On the signed radial Nehari manifold the gap makes every critical point locally attracting under the negative gradient flow.
All trajectories converge, so connectedness gives uniqueness at fixed parameters.
We characterize the extremals of the sharp radial inequality and express its deficit as a sum of three weighted squares.
Under the full orthogonality constraints, the sharp constant relative to the free quadratic form is attained in angular degree zero, one, or two.
At  $\omega=\beta^{2}/(4\gamma)$ the radial linearization remains invertible, allowing local continuation of the positive branch to sign-changing solutions for the odd nonlinearity.
For $\omega>\beta^{2}/(4\gamma)$, every nonzero real $H^{2}$ solution with nonlinearity $|u|^{p-1}u$ changes sign and, if radial, oscillates at infinity.
\end{abstract}
\maketitle

\section{Introduction and main results}\label{sec:introduction}

We prove uniqueness up to translations and nondegeneracy of positive solutions $u\in H^{2}(\R^{N})$ of
\begin{equation}\label{pa:eq:profile}
 \mathcal{P}u:=\gamma\Delta^{2}u-\beta\Delta u+\omega u=u^{p}
 \quad\text{in }\R^{N}.
\end{equation}
We also prove a sharp radial coercivity inequality for the linearized operator and determine the range of $\omega$ for which positive solutions exist.
Throughout the paper, unless otherwise stated, we assume that
\begin{equation}\label{eq:parameter-range}
 \begin{gathered}
 N\ge2,
 \qquad \gamma,\omega>0,\qquad\beta\ge2\sqrt{\gamma\omega},
 \qquad\mbox{and}\qquad 1<p<p_{S}(N),\quad \mbox{where} \\
 p_{S}(N)=
 \begin{cases}
 \infty, & N=2,3,4,\\
 \frac{N+4}{N-4}, & N\ge5.
 \end{cases}
 \end{gathered}
\end{equation}
Here $p_{S}(N)$ is the $H^{2}$-critical power. 
Each such solution gives rise to a standing wave $\psi(t,x)=e^{i\omega t}u(x)$ of the mixed-dispersion fourth-order nonlinear Schr\"odinger equation
\begin{equation}\label{eq:intro-evolution}
 i\partial_{t}\psi-\gamma\Delta^{2}\psi+\beta\Delta\psi+|\psi|^{p-1}\psi=0\quad\text{in }\R\times\R^{N}.
\end{equation}
Karpman and Shagalov~\cite[(1.1)]{KarpmanShagalov} studied solitary waves of this type. 
A biharmonic term also occurs in nonparaxial corrections~\cite[Section~2.1, (7)--(8)]{FIP}.
The condition on $\beta$ in~\eqref{eq:parameter-range} allows us to write
\begin{equation}\label{eq:intro-factorization}
\!\!\mathcal{P}\!=\!\gamma(-\Delta+a_{0})(-\Delta+b_{0}),\,\,\,\text{where }\, 0<a_{0}\le b_{0}, \,\, a_{0}+b_{0}\!=\!\frac{\beta}{\gamma},\,\mbox{ and }\,\,
a_{0}b_{0}=\frac{\omega}{\gamma}.\!\!
\end{equation}
In particular, the Green kernel of $\mathcal{P}$ is positive. 
We refer to $\beta\ge2\sqrt{\gamma\omega}$ as the factorization range. 
To compare this problem with its second-order limit, we set
$$
 \begin{array}[c]{c}\delta=\dfrac{\gamma\omega}{\beta^{2}}\qquad\mbox{and}\qquad
 v_{\delta}(x)=\omega^{-\frac{1}{p-1}}
 u\Big(\sqrt{\frac{\beta}{\omega}}\,x\Big).\end{array}
$$
Then
$$
 \delta\Delta^{2} v_{\delta}-\Delta v_{\delta}+v_{\delta}=v_{\delta}^{p}
 \quad\text{in }\R^{N}\qquad\mbox{and}\qquad
 1-4\delta=\frac{(b_{0}-a_{0})^{2}}{(a_{0}+b_{0})^{2}}.
$$
Thus $0<\delta\le\frac{1}{4}$, and $\delta=\frac{1}{4}$ precisely when the two factors coincide.

For each such $\delta$, the main difficulty is to establish a radial spectral gap at \emph{every} positive profile.
An estimate restricted to least-action solutions, that is, to minimizers of the action among nonzero solutions, would leave open the possibility of other positive critical points.

\subsection{Previous results and the second-order limit}

For $\beta>-2\sqrt{\gamma\omega}$, $N\geq 1$, and $p$ in the $H^{2}$-subcritical range, Bonheure and Nascimento~\cite[Theorem~1.1]{BN} proved the existence of real least-action solutions. 
In the factorization range they also proved radial symmetry and strict radial decrease for positive solutions in this class.
For $p=3$ and $N\le3$, they proved uniqueness of such solutions up to translations for small $\delta>0$~\cite[Theorem~1.3]{BN}.
For $1<p<1+4/N$, $N\geq 1$, Bonheure, Cast\'eras, Moreira dos Santos, and Nascimento~\cite[Theorem~4.6]{BCdSN} proved uniqueness and nondegeneracy of positive least-action solutions for small $\delta>0$. 
Choi, Hong, and Seok~\cite[Theorem~1.1]{ChoiHongSeok} obtained uniqueness up to translations and phase shifts and nondegeneracy of least-action solutions for small $\delta>0$, for odd powers $p>1$ in dimensions $N=1,2$ and for $p=3$ in dimension $N=3$.
Luo, Tang, and Wang~\cite[Theorem~1.4]{LTW} proved that, for $N\ge1$ and $p$ in the $H^{1}$-subcritical range, every least-action solution is nondegenerate for small $\delta>0$ (uniqueness is left open there).
These perturbative arguments use convergence in $H^{1}$, up to translations, to the positive solution of
$$
 -\Delta v_{0}+v_{0}=v_{0}^{p}\quad\text{in }\R^{N}
$$
(see~\cite[Theorem~1.2]{BN}, \cite[Proposition~2.3]{ChoiHongSeok}, and \cite[Lemma~2.1]{LTW}).
Uniqueness of the centered limit is due to Kwong~\cite{Kwong}.

\begin{figure}[htbp]
 \centering
\pgfplotsset{layers/profile/.define layer set={
   axis background,pre main,axis grid,main,axis ticks,axis lines,
   axis tick labels,axis descriptions,axis foreground
 }{/pgfplots/layers/standard}}
 \begin{tikzpicture}
\begin{axis}[
    width=.94\linewidth,
    height=.49\linewidth,
    xmin=1.8,xmax=14.35,ymin=0,ymax=1.025,
    xtick={2,3,...,14},
    ytick={0,.25,.5,.75,1},
    yticklabel style={/pgf/number format/fixed,/pgf/number format/precision=2},
    tick label style={font=\scriptsize},
    label style={font=\footnotesize},
    xlabel={dimension $N$ (integer)},
    ylabel={$s=\frac{p-1}{p+1}$},
    axis x line=bottom,axis y line=left,
    axis background/.style={fill=gray!5},
    grid=major,grid style={draw=gray!18,line width=.2pt},
    set layers=profile,
    legend style={at={(.98,.98)},anchor=north east,
        font=\scriptsize,fill=white,draw=gray!55,
        inner sep=2pt,legend cell align=left},
    clip=true,
]
\addplot[name path=zero,draw=none,domain=2:14,samples=121,forget plot] {0};
\addplot[name path=second,draw=none,domain=2:14,samples=121,forget plot] {2/x};
\addplot[name path=fourth,draw=none,domain=2:14,samples=121,forget plot] {min(1,4/x)};
\addplot[draw=none,fill=gray!15,forget plot] fill between[of=zero and second];
\addplot[draw=none,fill=gray!43,forget plot] fill between[of=second and fourth];
\addplot[black!75,dashed,line width=1pt,domain=2:14,samples=121,forget plot] {2/x};
\addplot[black,line width=1pt,domain=4:14,samples=121,forget plot] {4/x};
\addplot[only marks,mark=*,mark size=1.7pt,mark options={fill=white,draw=black},
    samples at={5,6,7,8,9,10,11,12,13,14},forget plot] {4/x};
\node[font=\scriptsize,anchor=west,text=black!70]
    at (axis cs:8.55,.64) {outside the stated range};
\coordinate (limitLeft) at (axis cs:2,1);
\coordinate (limitMid) at (axis cs:3,1);
\coordinate (limitRight) at (axis cs:4,1);
\addlegendimage{area legend,draw=none,fill=gray!15}
\addlegendentry{$H^{1}$-subcritical range}
\addlegendimage{area legend,draw=none,fill=gray!43}
\addlegendentry{$H^{1}$-critical and supercritical range}
\end{axis}
\draw[decorate,decoration={brace,amplitude=3pt},line width=.5pt]
    ([yshift=2pt]limitLeft) -- ([yshift=2pt]limitRight);
\node[font=\scriptsize,anchor=south,inner sep=1pt]
    at ([yshift=5.5pt]limitMid) {$p\to\infty$};
\end{tikzpicture}
 \caption{Exponent range of Theorem~\ref{nd:thm:full-range} for $0<\delta\le\frac{1}{4}$.
The shading covers $0<s=\frac{p-1}{p+1}<\min\{1,\frac{4}{N}\}$.
For $N=2,3,4$ this includes every finite $p>1$, with $s\uparrow1$ as $p\to\infty$.
The dashed curve $s=\frac{2}{N}$ belongs to the dark region for $N\ge3$.
Open circles exclude the $H^{2}$-critical power.
In the dark region the Pohozaev identity rules out a positive
finite-energy profile for the limiting second-order equation.}\label{fig:parameter-region}
\end{figure}
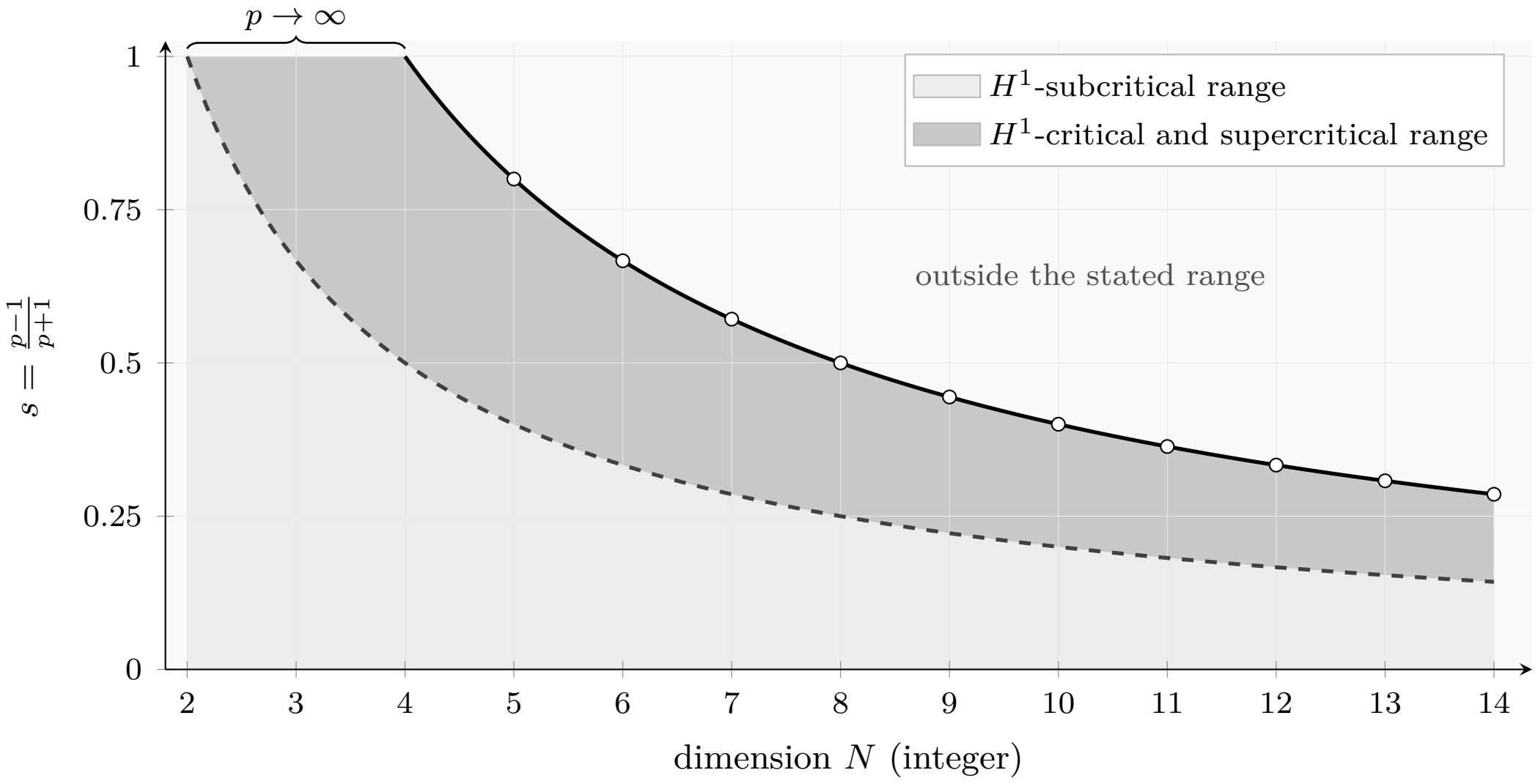

There is a natural obstruction to treating the full range \eqref{eq:parameter-range} by perturbation from $\delta=0$.
Indeed, for $N\ge3$ and $p\ge\frac{N+2}{N-2}$, the energy and Pohozaev identities for a classical finite-energy solution $v_{0}\in H^{1}(\R^{N})\cap L^{p+1}(\R^{N})$ of the limiting equation yield
$$
 \left(N-2-\frac{2N}{p+1}\right)\|\nabla v_{0}\|_{2}^{2}+
 \left(N-\frac{2N}{p+1}\right)\|v_{0}\|_{2}^{2}=0,
$$
where the first coefficient is nonnegative and the second is positive. 
Thus $v_{0}=0$. 
Figure~\ref{fig:parameter-region} shows the range where this obstruction occurs. For $N\ge5$, the analogous energy and Pohozaev identities for \eqref{pa:eq:profile} exclude nonzero classical profiles in $H^{2}(\R^{N})\cap L^{p+1}(\R^{N})$ for $p\ge p_{S}(N)$.

Bonheure, Cast\'eras, Moreira dos Santos, and Nascimento~\cite[p.~5032]{BCdSN} asked whether positive least-action solutions are unique and nondegenerate for every~$\beta\ge2\sqrt{\gamma\omega}$, in the $H^{2}$-subcritical range of~\cite[Theorem~1.1]{BN}.
Through~\eqref{eq:intro-factorization}, equation~\eqref{pa:eq:profile} becomes a second-order system with powers $(1,p)$. 
In a different context, Cassani and Romani~\cite{CassaniRomani} study Hamiltonian elliptic systems with a prescribed bilinear mass.
For $N\ge2$ and the fixed-frequency system with equal masses, they prove uniqueness of positive solutions up to translations and nondegeneracy when both nonlinear powers are strictly larger than one and lie below the Sobolev critical hyperbola.
For powers $(1,p)$ the same hyperbola gives exactly $1<p<p_{S}(N)$.
At the double root $a_{0}=b_{0}$, Guo and Pu~\cite[Corollary~1.4]{GP} independently proved uniqueness up to translations and nondegeneracy of positive $H^{2}$ solutions of~\eqref{pa:eq:profile}.

Theorem~\ref{nd:thm:full-range} covers the full factorization range.
For $N\ge3$, this includes the entire interval $\frac{N+2}{N-2}\le p<p_{S}(N)$.
For distinct factors, this answers the question raised by Bonheure et al.~\cite{BCdSN}.
Whether the factors are distinct or coincide, the same coupled Picone identity yields a lower bound for the radial spectral gap in terms of the profile alone and an exact representation of the deficit in the sharp radial inequality as a sum of three weighted squares.

\subsection{Main results}

Let $H^{s}_{\rm rad}(\R^{N})$
denote the real radial subspace of $H^{s}(\R^{N})$.
The quadratic form and the real linearization at a positive profile $u$ are, respectively, 
$$
 \begin{gathered}
 Q(v)=\int_{\R^{N}}\left(\gamma|\Delta v|^{2}+  \beta|\nabla v|^{2}+\omega|v|^{2}\right)\dd x\qquad\mbox{and}\qquad
 L_{+}=\mathcal{P}-pu^{p-1}.
 \end{gathered}
$$
For real $\phi\in H^{2}(\R^{N})$, the form of $L_{+}$ is
$$
 \langle L_{+}\phi,\phi\rangle
 =Q(\phi)-p\int_{\R^{N}}u^{p-1}\phi^{2}\dd x.
$$

\Needspace{6\baselineskip}
\begin{theorem}[Uniqueness, nondegeneracy and coercivity]\label{nd:thm:full-range}
Assume~\eqref{eq:parameter-range}.
\begin{enumerate}[leftmargin=2em,label=\textup{(\roman*)}]
\item Equation~\eqref{pa:eq:profile} has exactly one positive $H^{2}(\R^{N})$ solution up to translations.
It is smooth and radial about its unique maximum $x_{0}$. Writing $u(r)$
for the radial profile about $x_{0}$ and $X(r)=-ru'(r)/u(r)$, we have
$$
 u'(r)<0,\quad X'(r)>0\qquad\forall r>0,
$$
and
$$
 \frac{\dd^{2}}{\dd t^{2}}\log u(e^{t})=-e^{t}X'(e^{t})<0
 \qquad\forall t\in\R .
$$
The profile and its derivatives through order five decay as $O(e^{-\eta|x-x_{0}|})$ for every $0<\eta<\sqrt{a_{0}}$.
Every nonzero real $H^{2}$ solution of $\mathcal{P}v=|v|^{p}$ in \(\R^{N}\) is positive and is a translate of this profile.
\item The operator $L_{+}$, self-adjoint in $L^{2}(\mathbb{R}^{N})$ with domain $H^{4}(\mathbb{R}^{N})$, has Morse index one, i.e., exactly one negative eigenvalue counted with multiplicity. 
Moreover,
\begin{equation}\label{nd:eq:full-range-kernel}
 \ker(L_{+})=\spanop\{\partial_{1}u,\ldots,\partial_{N}u\}.
\end{equation}
\item Center $u$ at the origin and set $U=\gamma^{-\frac{1}{p-1}}u$.
Let
$$
 \begin{aligned}
 \mathscr{E}_{\rm rad}
 &=\left\{\phi\in H^{2}_{\rm rad}(\R^{N})\ \middle|\
                 \int_{\R^{N}}u^{p}\phi\dd x=0\right\},\\
 \Lambda&=\inf_{\phi\in\mathscr{E}_{\rm rad}\setminus\{0\}}
      \frac{Q(\phi)}{\int_{\R^{N}}u^{p-1}\phi^{2}\dd x}.
 \end{aligned}
$$
Then $\Lambda>p$ and
\begin{equation}\label{eq:intro-optimal-quotient}
 \min_{\phi\in\mathscr{E}_{\rm rad}\setminus\{0\}}
 \frac{\langle L_{+}\phi,\phi\rangle}{Q(\phi)}
 =1-\frac{p}{\Lambda} .
\end{equation}
The minimizers of both quotients are the nonzero multiples of $Ug$, where $g$ is smooth and $g'(r)>0$ for every $r>0$. 
For each $\phi \in\mathscr{E}_{\rm rad}$, the deficit $\langle L_{+}\phi,\phi\rangle-(1-p/\Lambda)Q(\phi)$ is a sum of three weighted squares, given by~\eqref{pi:eq:sharp} and~\eqref{eq:deficit-u}.

There also exists $c_{u}>0$ such that, for every real $\phi\in H^{2}(\R^{N})$,
\begin{equation}\label{eq:intro-coercivity}
 \begin{gathered}
  \langle L_{+}\phi,\phi\rangle\ge c_{u}\|\phi\|_{H^{2}}^{2}\\
  \text{if }\int_{\R^{N}}u^{p}\phi\dd x=0\quad\text{and}\quad
  \int_{\R^{N}}\phi\,\partial_{j} u\dd x=0
  \quad\forall j\in\{1,\ldots,N\}.
 \end{gathered}
\end{equation}
\end{enumerate}
In particular, all assertions hold at the double root $a_{0}=b_{0}$, that is, for $\beta=2\sqrt{\gamma\omega}$.
\end{theorem}

The kernel description~\eqref{nd:eq:full-range-kernel} also holds for distributional solutions of $L_{+}\phi=0$ in $L^{p+1}(\R^{N})$ or $L^{\infty}(\R^{N})$.
Indeed, exponential decay and H\"older's inequality give $u^{p-1}\phi\in L^{2}(\R^{N})$. 
Inverting the positive symbol of $\mathcal{P}$ in tempered distributions gives $\phi\in H^{4}(\R^{N})$.

The gap $1-p/\Lambda>0$ and angular comparison give nondegeneracy.
The uniqueness proof uses only the sign of the gap.
One linear equation gives the sharper bound~\eqref{eq:quantitative-bound}, which improves~\eqref{pi:eq:gap} (Proposition~\ref{prop:increment-gap}).
Under the constraints in~\eqref{eq:intro-coercivity}, Theorem~\ref{nd:thm:radial-gap} gives the optimum relative to $Q$ as $\min\{1-p/\Lambda,\mu_{1},\mu_{2}\}$.
Here $\mu_{1}$ is optimal in degree one after removing translations in $L^{2}$, and $\mu_{2}$ is optimal in degree two and controls all higher degrees (Proposition~\ref{nd:prop:angular}).

\begin{corollary}[The second linearized operator]\label{cor:Lminus}
Under~\eqref{eq:parameter-range}, let $u$ be a positive $H^{2}$ solution of~\eqref{pa:eq:profile} and let $L_{-}=\mathcal{P}-u^{p-1}$, self-adjoint in $L^{2}(\R^{N})$ with domain $H^{4}(\R^{N})$. 
Then
$$
 L_{-}\ge0\quad\text{and}\quad \ker L_{-}=\spanop\{u\}.
$$
\end{corollary}

For $z=a+ib\in H^{2}(\R^{N};\mathbb{C})$, with $a,b$ real, let $Q(z)=Q(a)+Q(b)$ and set
$$
 \mathcal{S}_{\omega}(z)=\frac{1}{2}Q(z)-\frac{1}{p+1}\|z\|_{p+1}^{p+1}.
$$
At fixed frequency $\omega$, a \emph{least-action solution} is a nonzero $H^{2}$ solution of $\mathcal{P}z=|z|^{p-1}z$ that minimizes $\mathcal{S}_{\omega}$ among all such solutions.

\begin{corollary}[Least-action solutions]\label{cor:profiles}
Under~\eqref{eq:parameter-range}, let $u$ be the positive $H^{2}$ solution of~\eqref{pa:eq:profile} centered at the origin. 
The complex least-action solutions and the minimizers in $H^{2}(\R^{N};\mathbb{C})$ of $Q$ under $\|z\|_{p+1}=1$ are, respectively,
$$
 e^{i\tau}u(\cdot-y)\qquad\text{and}\qquad
 e^{i\tau}\frac{u(\cdot-y)}{\|u\|_{p+1}},
 \qquad \tau\in\R,\quad y\in\R^{N} .
$$
The real-linear operator $\mathscr{L}:H^{4}(\R^{N};\mathbb{C})\to L^{2}(\R^{N};\mathbb{C})$ obtained by linearizing $z\mapsto\mathcal{P}z-|z|^{p-1}z$ at $u$ has kernel
$\spanop_{\R}\{iu,\partial_{1}u,\ldots,\partial_{N}u\}$.
The weak kernel in $H^{2}(\R^{N};\mathbb{C})$ is the same.
\end{corollary}

For distinct factors the constant-phase property was established in~\cite[Theorem~3.9]{BCdSN}. 
The simplicity of the zero eigenvalue of $L_{-}$ is discussed for nondegenerate least-action solutions in~\cite[Section~5.2]{BCdSN}.
Our proof applies directly at each positive profile, including the double root.
For $1+4/N<p<1+8/N$, Liu, Romani, and Su~\cite[Theorem~1.3]{LiuRomaniSu}
show that, for a suitable frequency $\omega$, the least-action solutions at $\omega$ coincide with the critical-mass energy minimizers whose Lagrange multiplier is $\omega$.

\Needspace{10\baselineskip}
\begin{theorem}[The positive branch and the sharp frequency threshold]\label{thm:frequency-threshold}
Fix $N\ge2$, $1<p<p_{S}(N)$, and $\gamma,\beta>0$. Set $\omega_{*}=\frac{\beta^{2}}{4\gamma}$ and consider, for $\omega>0$,
$$
 \gamma\Delta^{2}v-\beta\Delta v+\omega v=|v|^{p-1}v
 \quad\text{in }\R^{N} .
$$
\begin{enumerate}[leftmargin=2em,label=\textup{(\roman*)}]
\item A positive $H^{2}(\R^{N})$ solution exists if and only if $0<\omega\le\omega_{*}$.
\item For $0<\omega\le\omega_{*}$, let $u_{\omega}$ be the positive profile centered at the origin.
The map $\omega\mapsto u_{\omega}$ is $C^{1}$ from $(0,\omega_{*}]$ into $H^{4}_{\rm rad}(\R^{N})$.
The radial linearization remains invertible at $\omega_{*}$, and the branch admits a locally unique $C^{1}$ continuation through $\omega_{*}$ in $H^{4}_{\rm rad}(\R^{N})$.
\item For $\omega>\omega_{*}$, every nonzero real $H^{2}(\R^{N})$ solution changes sign.
If it is radial, it takes both signs at arbitrarily large radii.
\end{enumerate}
\end{theorem}

In particular, the profiles on the continued branch oscillate at infinity as soon as $\omega$ exceeds $\omega_{*}$.
Bonheure et al.~\cite[Theorem~3.7]{BCdSN} proved that, for $\omega>\omega_{*}$ and $1<p<p_{S}(N)$, every nonzero real radial $H^{2}$ solution changes sign.

In dimension one, Natali and Pastor~\cite[Proposition~3.1]{NataliPastor} used total positivity to study the spectrum at an explicit cubic wave with $\beta=\gamma=1$ and $\omega=\frac{4}{25}$. 
In~\cite[Section~3.6]{BCdSN}, Bonheure et al. discuss uniqueness in one dimension and prove in Theorem~3.16 that the translation mode spans the kernel. 
Our uniqueness argument uses the compactness in Proposition~\ref{prop:PS}\textup{(i)}, which fails for $N=1$.

For $N\ge2$ at the double root, $\mathcal{P}=\gamma(-\Delta+a_{0})^{2}$ and the positive profiles solve an integral equation with a Bessel potential. 
By the bounds of Lemma~\ref{pa:lem:kernels}, the result of Ma and Chen~\cite[Theorem~1]{MaChen2008} applies. 
Every positive profile is then radially symmetric and decreasing about some point.
This gives an alternative, in this case, to the moving plane argument for systems used below.
\subsection{Outline of the proof}\label{sec:method-comparison}

By the factorization and the moving plane theorem of Busca and Sirakov~\cite[Theorem~1]{BS}, every positive profile is radial about its unique maximum (Proposition~\ref{prop:symmetry-N}). 
Once centered, the profiles are exactly the critical points of the signed action~\eqref{eq:functional} on
$$
 \Neh=\left\{v\in H^{2}_{\rm rad}(\R^{N})\setminus\{0\}\ \middle|\
               Q(v)=\int_{\R^{N}}v|v|^{p}\dd x\right\}.
$$
At a critical point $u$ the constrained Hessian is the form of $L_{+}$ on $T_{u}\Neh=\mathscr{E}_{\rm rad}$. 
Radial coercivity makes each such point locally attracting under the negative gradient flow.
The Palais--Smale condition and a local estimate for the signed action ensure convergence of every trajectory. 
The disjoint open basins cover the connected manifold $\Neh$, so there is only one critical point.

The difficulty in proving radial coercivity is that every nonzero variation in $\mathscr{E}_{\rm rad}$ changes sign.
Write $U=\gamma^{-\frac{1}{p-1}}u$ and $\phi=Uh$, and set
$$
 M=r^{N-1}U^{2}\qquad\text{and}\qquad n=r^{N-1}U^{p+1}.
$$
The constraint $\int_{0}^{\infty} nh\dd r=0$ allows us to write the flux and the centered primitive as
$$
 f=Mh',\qquad
 v=\mathcal{D}_{h}=-\int_{0}^{r} n(s)h(s)\dd s
              =\int_{r}^{\infty} n(s)h(s)\dd s .
$$
Both are positive on $(0,\infty)$ whenever $h'>0$.
For a general $F$ we subtract its mean with respect to $n\dd r$ before taking the primitive, as in~\eqref{pi:eq:D}.
After normalization of the measure, $-\mathcal{D}_{F}/n$ is the one-dimensional Stein pseudo-inverse applied to $F$~\cite[Section~2.1]{GermainSwan}.

By the fourth-order Picone identity~\eqref{pi:eq:form}, after cancellation of a common factor, the Rayleigh quotient for $\Lambda-1$ has a quadratic form in $f$ as numerator and $\int_{0}^{\infty} nh^{2}\dd r$ as denominator.
Since $v'=-nh$, integration by parts gives
$$
 \int_{0}^{\infty}\frac{(q')^{2}}{n}\dd r
 -2\int_{0}^{\infty}\frac{fq}{M}\dd r
 =\int_{0}^{\infty}\frac{(q'-v')^{2}}{n}\dd r
 -\int_{0}^{\infty} nh^{2}\dd r
$$
for $q\in C_{c}^{\infty}(0,\infty)$.
For fixed $f$ the minimum of the left-hand side over the weighted energy space of Section~\ref{sec:picone} is attained at $q=v$ and equals the negative of the denominator.
Thus, to prove $\Lambda-1\ge\lambda$ for $\lambda>0$, it suffices to add $\lambda$ times the left-hand side to the numerator and prove nonnegativity for independent $f$ and $q$.
Applying Picone's identity~\cite[\S2, (7)]{Picone} to the two components gives a weighted analogue of Allegretto's identity for weakly coupled elliptic systems~\cite[Lemma~1, (4)]{Allegretto85}, \cite[(3)]{Allegretto86}.

For the second-order expressions $\mathscr{B},\mathscr{C}$ in~\eqref{pi:eq:BC}, the pair $(MF',\mathcal{D}_{F})$ satisfies $\mathscr{C}\mathcal{D}_{F}=F'$ by construction.
Proposition~\ref{pi:pr:picone} thus reduces the proof of $\Lambda>p$ to finding an admissible $F$ with $F'>0$ such that $\mathscr{B}(MF')\ge\lambda\mathcal{D}_{F}$ for some $\lambda>p-1$.

We take the logarithmic slope $X=-rU'/U$.
The flux comparison of Lemma~\ref{nd:lem:flux} and the local Pohozaev identity of Lemma~\ref{lem:log-radius} give
$$
 \mathscr{B}(MX')=(p-1)W+\mathcal{R}_{U},\qquad
 W=\mathcal{D}_{X}=\frac{rn}{p+1},\qquad \mathcal{R}_{U}>0 .
$$
The same remainder gives both properties we need.
First, the maximum principle applied to the flux equation gives $MX'>0$.
Second, the endpoint estimates~\eqref{pi:eq:eps} show that $\varepsilon_{U}=\inf_{r>0}\mathcal{R}_{U}(r)/W(r)>0$ and that $\mathcal{R}_{U}-\varepsilon_{U} W$ is strictly positive for large $r$.
Proposition~\ref{pi:pr:picone} applied to $(MX',W)$ now yields $\Lambda>p+\varepsilon_{U}$.

The proof of the gap requires no information on the zeros of an extremal.
For the role of such information in other proofs of radial nondegeneracy, see \cite[proof of Lemma~2.1, Case~3]{CGNT}, \cite[Lemma~4.1]{FL}, and \cite[Theorem~2.3 and Lemma~7.1]{FLS}.
We then show that every extremal is a multiple of $Ug$ with $g'>0$ (Lemma~\ref{pi:lem:g}).
For $g$ the flux equation holds with $\Lambda-1$ in place of $p-1$ and with zero remainder.
The three squares in~\eqref{pi:eq:sharp} then give the exact deficit.

For a second-order equation with a double-power nonlinearity, Song and Zou~\cite[Lemma~2.3, Proposition~3.3 and (3.7)--(3.8)]{SongZou} also exploit the logarithmic slope and, for $N\ge3$, estimate the radial Morse index through a weighted Poincar\'e inequality and a positive supersolution of a scalar equation. 
Here the Nehari constraint leads to a coupled comparison for the flux and the centered primitive.

The comparison in Section~\ref{sec:picone} depends only on the weights and the positive pair.
It may therefore be useful for fourth-order Poincar\'e inequalities with variable coefficients whenever the energy admits a flux representation.
On a ball the boundary conditions must also be compatible with the flux and the primitive.

Sections~\ref{pa:sec:prelim} and~\ref{sec:radial} supply the coercivity needed for uniqueness in Section~\ref{sec:uniqueness}.

Section~\ref{sec:quant} gives a second proof of $\Lambda>p$.
On the radial subspace of $L^{2}(u^{p+1}\dd x)$ set $\mathcal{T} k=u^{-1}\mathcal{P}^{-1}(u^{p} k)$ and $Y=p\mathcal{T} X$. 
Since $\mathcal{T}$ preserves monotonicity (Lemma~\ref{lem:order}) and $(X-Y)'>0$ by the dilation identity in~\eqref{eq:Y-comparison} and Lemma~\ref{nd:lem:flux}, Lemma~\ref{lem:contraction} gives strict contraction of $p\mathcal{T}$ on the mean-zero subspace.
Cauchy--Schwarz for the energy form yields $\Lambda>p$.
Proposition~\ref{prop:increment-gap} uses $Y$ in the Picone identities.
Comparing the centered primitives of $Y$ and $X$ improves both the Pohozaev bound~\eqref{pi:eq:gap} and the bound from $Y'/X'$ (see~\eqref{eq:quantitative-bound}).

In Section~\ref{sec:threshold} we prove Theorem~\ref{thm:frequency-threshold}.
At $\omega_{*}$ the implicit function theorem gives the local continuation in the radial space (see the proof of Corollary~\ref{cor:global-branch}).
For $\omega>\omega_{*}$, the limiting radial equation has no real characteristic roots.
By normalizing the Cauchy data along a sequence of radii tending to infinity, we prove that every nontrivial real radial solution of $\mathcal{P} w=\zeta(r)w$ oscillates at infinity whenever $\zeta$ is continuous and tends to zero.
If $v\ge0$ were a nontrivial solution of the nonlinear equation, its spherical mean would satisfy this radial equation with $\zeta$ equal to the ratio of the spherical means of $v^{p}$ and $v$.
This ratio, set to zero wherever the denominator vanishes, is continuous and tends to zero at infinity.
The spherical mean of $v$ would therefore change sign, a contradiction (Proposition~\ref{prop:radial-oscillation}).\medskip

\noindent\textbf{Related independent work.}
When this paper was ready for submission, a preprint by Guo and Pu~\cite{GP} on the Lane--Emden system with positive mass appeared on arXiv (December 17, 2026).
The two works were carried out independently.

Guo and Pu establish uniqueness and nondegeneracy of positive finite-energy solutions for equal masses and pairs of powers below the critical hyperbola whose product exceeds one.
One of the powers may be linear or sublinear.
For equation~\eqref{pa:eq:profile}, their Corollary~1.4 covers the double root $a_{0}=b_{0}$ throughout the $H^{2}$-subcritical range.
Their Proposition~6.2 also gives Morse index one and coercivity under weighted orthogonality conditions.
For $a_{0}\ne b_{0}$, no rescaling makes the two masses equal.
Writing the system with a common mass introduces an additional linear term.

At the double root, the two works share several radial comparisons (see their (3.13) and Lemma~3.3).
For the exponent pair $(1,p)$, the operator introduced in their Section~4.3 coincides, after normalization, with $\mathcal{T}$ of Section~\ref{sec:quant}. Their Proposition~4.2 then yields the strict radial gap $\Lambda>p$.
The preservation of monotonicity and the dilation identities are also common to both arguments, which draw on the approach of Cassani and Romani~\cite{CassaniRomani}.

Our results cover the full factorization range.
The coupled Picone identity gives quantitative bounds for the radial spectral gap and an exact representation of the deficit at the optimal constant. 
We also characterize the radial extremals, determine the sharp coercivity constant under the full constraints, and establish the sharp frequency threshold.
Our uniqueness argument uses the gradient flow on $\Neh$ at fixed parameters, while Guo and Pu use continuation in the exponents.


\section{Positivity and angular decomposition}\label{pa:sec:prelim}

We reduce the nondegeneracy problem to the radial sector.
Once the profile is centered, the translation modes span the kernel
in degree one. To treat the higher degrees, we show that the Green
kernels decrease strictly with the angular degree. It follows that
the optimal coercivity constant for all $\ell\ge2$ is attained at $\ell=2$.

In Sections~\ref{pa:sec:prelim} and~\ref{sec:radial} we assume
\eqref{eq:parameter-range} and work with real functions on $\R^{N}$.
For a positive solution $u$ of~\eqref{pa:eq:profile}, we write
\begin{equation}\label{pa:eq:factorization}
 \begin{gathered}
 a_{0}=\frac{\beta-\sqrt{\beta^{2}-4\gamma\omega}}{2\gamma},\qquad
 b_{0}=\frac{\beta+\sqrt{\beta^{2}-4\gamma\omega}}{2\gamma},\\
 \mathcal{A}=(-\Delta+a_{0})(-\Delta+b_{0}),\qquad
 U=\gamma^{-\frac{1}{p-1}}u,\\
 \mathcal{P}=\gamma\mathcal{A}\qquad\text{and}\qquad
 \mathcal{A}U=U^{p}\quad\text{in }\R^{N}.
 \end{gathered}
\end{equation}
The symbol of $\mathcal{P}$ is comparable to $(1+|\xi|^{2})^{2}$.
Thus $\mathcal{P}$ is self-adjoint in $L^{2}(\R^{N})$, with operator
domain $H^{4}(\R^{N})$ and form domain $H^{2}(\R^{N})$. We also write
$\mathcal{P}$ for the induced isomorphism from $H^{2}(\R^{N})$ onto
$H^{-2}(\R^{N})$. By coercivity, Sobolev embedding, and H\"older's
inequality, there are $c_{Q},C>0$ such that for all $v,\phi\in H^{2}(\R^{N})$
and $f\in H^{-2}(\R^{N})$,
\begin{equation}\label{eq:weak-inverse}
 \begin{gathered}
 c_{Q}\|v\|_{H^{2}}^{2}\le Q(v)\le C\|v\|_{H^{2}}^{2},\qquad
 \|\mathcal{P}^{-1}f\|_{H^{2}}\le C\|f\|_{H^{-2}},\qquad\text{and}\\
 \left|\int_{\R^{N}}|v|^{p}\phi\dd x\right|
 \le\|v\|_{p+1}^{p}\|\phi\|_{p+1}
 \le C\|v\|_{H^{2}}^{p}\|\phi\|_{H^{2}}.
 \end{gathered}
\end{equation}
In particular, $\mathcal{P}v=|v|^{p}$ is understood in $H^{-2}(\R^{N})$,
with all of $H^{2}(\R^{N})$ as test space. Constants may depend on the
parameters, the profile, and, in weighted estimates, the decay exponent.

\subsection{Regularity and decay}

We estimate derivatives through order five so that the infinitesimal
translations $\partial_{j}U$ and the dilation $x\cdot\nabla U$ belong
to $H^{4}(\R^{N})$. For exponential decay see
Bonheure et al.~\cite[Theorem~3.10]{BCdSN}, who assume at the double
root that $u>0$ and $u,\Delta u\to0$ at infinity. 
For the precise asymptotic behavior at infinity of positive radial solutions for small $\delta>0$, see Luo, Tang, and Wang~\cite[Theorem~1.6 and Remark~1.7]{LTW}.

\begin{lemma}[Regularity and decay]\label{pa:lem:kernels}
\leavevmode
\begin{enumerate}[label=\textup{(\roman*)}]
\item For $t>0$ let $H_{t}(x)=(4\pi t)^{-\frac{N}{2}}e^{-\frac{|x|^{2}}{4t}}$ be the heat kernel on $\R^{N}$. For $c>0$, define
\begin{equation}\label{pa:eq:G}
 \Phi_{c}(x)=\int_{0}^{\infty} e^{-ct}(4\pi t)^{-\frac{N}{2}}
                  e^{-\frac{|x|^{2}}{4t}}\dd t\qquad\mbox{and}\qquad
  G_{\mathcal{P}}=\frac{1}{\gamma}\Phi_{a_{0}}*\Phi_{b_{0}}.
\end{equation}
Then $G_{\mathcal{P}}>0$ almost everywhere,
$\int_{\R^{N}}G_{\mathcal{P}}(x)\dd x=\frac{1}{\omega}$, and
$$
 \int_{\R^{N}} e^{\eta|x|}
 \bigl(G_{\mathcal{P}}(x)+|\nabla G_{\mathcal{P}}(x)|+|D^{2}G_{\mathcal{P}}(x)|\bigr)\dd x
 <\infty
 \quad \forall\eta\in\left(0,\sqrt{a_{0}}\right).
$$
If $z,f\in L^{2}(\R^{N})$ satisfy $\mathcal{P}z=f$ in distributions on $\R^{N}$, then $z=G_{\mathcal{P}}*f$.
\item Every nonzero real weak solution $u\in H^{2}(\R^{N})$ of $\mathcal{P}u=|u|^{p}$ is positive, bounded, and smooth. 
Moreover, $u(x)\to0$ as $|x|\to\infty$, and $u$ solves~\eqref{pa:eq:profile}.
\item For each such solution, let $U$ be as in~\eqref{pa:eq:factorization} and set $V=(-\Delta+a_{0})U$.
Then $V>0$, and for each $0<\eta<\sqrt{a_{0}}$ there is a constant $C_{\eta}$ such that
\begin{equation}\label{eq:derivative-decay}
 \sum_{\substack{\nu\in\mathbb{N}_{0}^{N}\\|\nu|\le 5}}|D^{\nu} U(x)|
 +\sum_{\substack{\nu\in\mathbb{N}_{0}^{N}\\|\nu|\le 3}}|D^{\nu} V(x)|
 \le C_{\eta} e^{-\eta|x|}\qquad\forall x\in\R^{N}.
\end{equation}
In particular, $U\in H^{5}(\R^{N})$ and $V\in H^{3}(\R^{N})$.
\end{enumerate}
\end{lemma}
\Needspace{5\baselineskip}
\begin{proof}\leavevmode
\begin{enumerate}[label=\textup{(\roman*)}]
\item The positivity of the heat kernel $H_{t}$ gives
$\Phi_{c},G_{\mathcal{P}}>0$ almost everywhere. By Tonelli's theorem,
$$
 \|\Phi_{c}\|_{1}=\frac{1}{c}\quad\text{and}\quad
 \|G_{\mathcal{P}}\|_{1}=\frac{1}{\gamma a_{0}b_{0}}=\frac{1}{\omega} .
$$
To estimate the Hessian of $G_{\mathcal{P}}$ we place one derivative
on each factor. Fix $0<\eta<\sqrt{c}$, set $w_{\eta}(x)=e^{\eta|x|}$,
and choose $\frac{\eta^{2}}{c}<\kappa<1$. Using
$$
 \eta|x|\le\frac{\kappa|x|^{2}}{4t}+\frac{\eta^{2}t}{\kappa}
 \quad\text{and}\quad \nabla H_{t}(x)=-\frac{x}{2t}H_{t}(x),
$$
we obtain, by the change of variables $x=\sqrt{t}\,y$,
$$
 e^{-ct}\bigl(\|w_{\eta} H_{t}\|_{1}+\|w_{\eta}\nabla H_{t}\|_{1}\bigr)
 \le C(1+t^{-\frac{1}{2}})e^{-(c-\frac{\eta^{2}}{\kappa})t}
 \in L^{1}(0,\infty).
$$
Thus $w_{\eta}\Phi_{c},w_{\eta}\nabla\Phi_{c}\in L^{1}(\R^{N})$, with the
derivative taken in distributions. For $0<\eta<\sqrt{a_{0}}$ this
holds for both factors. Since $w_{\eta}(x)\le w_{\eta}(x-y)w_{\eta}(y)$,
for all multi-indices $\alpha,\rho$ of order at most one we have
$$
 \begin{aligned}
 \gamma D^{\alpha+\rho}G_{\mathcal{P}}
 &=D^{\alpha}\Phi_{a_{0}}*D^{\rho}\Phi_{b_{0}},\\
 \gamma\|w_{\eta} D^{\alpha+\rho}G_{\mathcal{P}}\|_{1}
 &\le\|w_{\eta} D^{\alpha}\Phi_{a_{0}}\|_{1}
     \|w_{\eta} D^{\rho}\Phi_{b_{0}}\|_{1}<\infty
 \end{aligned}
$$
by Young's inequality.

With the convention $\widehat{H}_{t}(\xi)=e^{-t|\xi|^{2}}$, integration
in $t$ gives
$$
 \widehat{\Phi}_{c}(\xi)=\frac{1}{|\xi|^{2}+c}
 \quad\text{and}\quad
 \widehat{G}_{\mathcal{P}}(\xi)
 =\frac{1}{\gamma(|\xi|^{2}+a_{0})(|\xi|^{2}+b_{0})} .
$$
The latter multiplier preserves $\mathscr{S}(\R^{N})$. Thus for
$z,f\in L^{2}(\R^{N})$ with $\mathcal{P}z=f$, inversion in
$\mathscr{S}'(\R^{N})$ gives $\widehat{z}=\widehat{G}_{\mathcal{P}}\widehat{f}$.
Since $G_{\mathcal{P}}\in L^{1}(\R^{N})$, this is precisely $z=G_{\mathcal{P}}*f$.

\item Write $S_{c}f=\Phi_{c}*f$ for $c>0$. For $1<q<\infty$ and
$f\in\mathscr{S}(\R^{N})$, we have $(-\Delta+c)S_{c}f=f$. By Young's
inequality and the Calder\'on--Zygmund estimate~\cite[Corollary~9.10, (9.33)]{GT},
$$
 \begin{aligned}
 c\|S_{c}f\|_{q}&\le\|f\|_{q},\qquad
 \|\nabla S_{c}f\|_{q}\le\|\nabla\Phi_{c}\|_{1}\|f\|_{q},\\
 \|D^{2}S_{c}f\|_{q}&\le C_{N,q}\|\Delta S_{c}f\|_{q}
 =C_{N,q}\|cS_{c}f-f\|_{q}\le2C_{N,q}\|f\|_{q} .
 \end{aligned}
$$
By density, $S_{c}$ maps $L^{q}(\R^{N})$ boundedly into $W^{2,q}(\R^{N})$.
By the multiplier formula in \textup{(i)},
$\frac{1}{\gamma} S_{a_{0}}S_{b_{0}}$ inverts $\mathcal{P}$ on
$\mathscr{S}'(\R^{N})$ and agrees with the weak inverse on
$H^{-2}(\R^{N})\cap L^{q}(\R^{N})$. Commuting up to two derivatives
through $S_{a_{0}}$ gives, even when $a_{0}=b_{0}$,
\begin{equation}\label{eq:elliptic-Lq}
 \|\mathcal{P}^{-1}f\|_{W^{4,q}(\R^{N})}
 \le C\|S_{b_{0}}f\|_{W^{2,q}(\R^{N})}\le C_{q}\|f\|_{q}
 \quad\forall f\in L^{q}(\R^{N}).
\end{equation}

Let $u$ be a nonzero weak solution. By~\eqref{eq:weak-inverse},
$u=\mathcal{P}^{-1}(|u|^{p})$. Thus each finite $r>p$ for which
$u\in L^{r}(\R^{N})$ gives
$$
 \|u\|_{W^{4,\frac{r}{p}}(\R^{N})}\le C_{r}\|u\|_{r}^{p} .
$$
For $N=2,3$ we already have $H^{2}(\R^{N})\hookrightarrow L^{\infty}(\R^{N})$.
For $N=4$ we may take any finite $r>\max\{2,p\}$ by Sobolev embedding,
and $\frac{r}{p}>1=\frac{N}{4}$ gives boundedness.

Suppose $N\ge5$. Starting at $r_{0}=\frac{2N}{N-4}$, we apply
\eqref{eq:elliptic-Lq} and Sobolev embedding as long as
$1<\frac{r_{j}}{p}<\frac{N}{4}$. This gives $u\in L^{r_{j+1}}(\R^{N})$ with
\begin{equation}\label{eq:bootstrap-exponents}
 \frac{1}{r_{j+1}}=\frac{p}{r_{j}}-\frac{4}{N}
 \quad\text{and}\quad
 \frac{1}{r_{j}}=\frac{4}{N(p-1)}
   +p^{j}\left(\frac{N-4}{2N}-\frac{4}{N(p-1)}\right).
\end{equation}
By subcriticality, $r_{0}>p$ and the coefficient of $p^{j}$ is negative.
Thus the exponents increase until $\frac{r_{j}}{p}\ge\frac{N}{4}$ after
finitely many steps. Strict inequality gives boundedness.
In the borderline case, choose a finite $r>\frac{pN}{4}$ and
apply~\eqref{eq:elliptic-Lq} once more to obtain
$$
 u\in W^{4,\frac{N}{4}}(\R^{N})\hookrightarrow L^{r}(\R^{N})
 \quad\Longrightarrow\quad
 u\in W^{4,\frac{r}{p}}(\R^{N})\hookrightarrow L^{\infty}(\R^{N}).
$$

Fix a finite $q>N$. Since $u\in L^{2}(\R^{N})\cap L^{\infty}(\R^{N})$,
\eqref{eq:elliptic-Lq} and Morrey's inequality give
$$
 |u|^{p}\in L^{2}(\R^{N})\cap L^{q}(\R^{N})
 \quad\text{and}\quad
 u\in W^{4,q}(\R^{N})\hookrightarrow C^{0,1-\frac{N}{q}}(\R^{N}).
$$
Uniform continuity and square integrability imply $u(x)\to0$ at infinity. The representation in
\textup{(i)} holds everywhere by continuity of translations of
$G_{\mathcal{P}}$ in $L^{1}(\R^{N})$. Therefore
$$
 u(x)=\int_{\R^{N}}G_{\mathcal{P}}(x-y)|u(y)|^{p}\dd y>0
 \qquad\forall x\in\R^{N} .
$$
Since $u$ is bounded away from zero on compact sets and $q>N$,
$u\in W^{k,q}_{\rm loc}(\R^{N})$ implies $u^{p}\in W^{k,q}_{\rm loc}(\R^{N})$
for every $k\ge4$. For $\chi\in C_{c}^{\infty}(\R^{N})$ the commutator
$[\mathcal{P},\chi]$ has order at most three, so
$$
 \mathcal{P}(\chi u)=\chi u^{p}+[\mathcal{P},\chi]u
 \in W^{k-3,q}(\R^{N})
 \quad\Longrightarrow\quad
 \chi u\in W^{k+1,q}(\R^{N})
$$
by~\eqref{eq:elliptic-Lq} applied to the derivatives.
Iteration from $k=4$ gives smoothness.

\item Fix $0<\eta<\sqrt{a_{0}}$. Since $u$ vanishes at infinity,
we may choose $R>0$ so that
$$
 \|w_{\eta} G_{\mathcal{P}}\|_{1}\sup_{|y|\ge R}u(y)^{p-1}\le\frac{1}{2} .
$$
For $T>0$ set $\zeta_{T}(x)=e^{\eta\min\{|x|,T\}}$.
Then $\|\zeta_{T}u\|_{\infty}<\infty$.
By $\zeta_{T}(x)\le w_{\eta}(x-y)\zeta_{T}(y)$, splitting at $|y|=R$ gives
$$
 \begin{aligned}
 \|\zeta_{T}u\|_{\infty}
 &\le \|w_{\eta} G_{\mathcal{P}}\|_{1}\|\zeta_{T}u^{p}\|_{\infty}\\
 &\le \|w_{\eta} G_{\mathcal{P}}\|_{1}e^{\eta R}\|u\|_{\infty}^{p}
       +\frac{1}{2}\|\zeta_{T}u\|_{\infty} .
 \end{aligned}
$$
Absorb the last term, let $T\to\infty$, and apply \textup{(i)} to obtain
$$
 \begin{aligned}
 \|w_{\eta} u\|_{\infty}&\le 2\|w_{\eta} G_{\mathcal{P}}\|_{1} e^{\eta R}\|u\|_{\infty}^{p},\\
 \|w_{\eta} D^{\nu} u\|_{\infty}&\le
 \|w_{\eta} D^{\nu} G_{\mathcal{P}}\|_{1}\|w_{\eta} u^{p}\|_{\infty}<\infty
 \quad\text{for }|\nu|\le2 .
 \end{aligned}
$$

For $1<p<2$ the second derivative of $s^{p}$ is singular at zero.
We handle all $p>1$ by rescaling the amplitude. For $x\in\R^{N}$ put
$$
 v_{x}(y)=e^{\eta|x|}u(x+y)\qquad\forall y\in B_{2}(0).
$$
Then
$$
 \|v_{x}\|_{C^{2}(B_{2}(0))}
 \le C_{\eta}\sup_{|y|<2}e^{\eta(|x|-|x+y|)}
 \le C_{\eta} e^{2\eta}.
$$
For $0<\sigma<\min\{1,p-1\}$, $s^{p-1}$ is $\sigma$-H\"older
on the common range of the $v_{x}$. Hence
$$
 \begin{aligned}
 \|\nabla(v_{x}^{p})\|_{C^{0,\sigma}(B_{2}(0))}
 &\le C\|v_{x}^{p-1}\|_{C^{0,\sigma}(B_{2}(0))}
       \|\nabla v_{x}\|_{C^{0,\sigma}(B_{2}(0))}\le C,\\
 \|u^{p}\|_{C^{1,\sigma}(B_{2}(x))}
 &=e^{-p\eta|x|}\|v_{x}^{p}\|_{C^{1,\sigma}(B_{2}(0))}\le Ce^{-p\eta|x|} .
 \end{aligned}
$$

By \textup{(ii)}, both $U$ and $V$ are smooth.
Apply the Schauder estimate~\cite[Corollary~6.3]{GT} successively to
$$
 (-\Delta+b_{0})V=U^{p}\quad\text{and}\quad
 (-\Delta+a_{0})U=V .
$$
On $B_{2}(x)$ both components are $O( e^{-\eta|x|})$ by the bounds for $|\nu|\le2$, and $e^{-p\eta|x|}\le e^{-\eta|x|}$.
Differentiating to orders one and three on nested balls $B_{r}=B_{r}(x)$ gives
$$
 \begin{aligned}
 \|V\|_{C^{3,\sigma}(B_{3/2})}
 &\le C\bigl(\|V\|_{L^{\infty}(B_{2})}
           +\|U^{p}\|_{C^{1,\sigma}(B_{2})}\bigr)\le C_{\eta} e^{-\eta|x|},\\
 \|U\|_{C^{5,\sigma}(B_{1})}
 &\le C\bigl(\|U\|_{L^{\infty}(B_{3/2})}
           +\|V\|_{C^{3,\sigma}(B_{3/2})}\bigr)
 \le C_{\eta} e^{-\eta|x|} .
 \end{aligned}
$$
This proves~\eqref{eq:derivative-decay}, hence also the Sobolev bounds.
Finally,
\[
 V(x)=\int_{\R^{N}}\Phi_{b_{0}}(x-y)U(y)^{p}\dd y>0
 \qquad\forall x\in\R^{N} .\qedhere
\]
\end{enumerate}
\end{proof}

\smallskip\noindent\emph{A remainder identity for positive Green kernels.}
To compare two angular modes of $L_{+}$, we shall apply the Green
operator in one degree to a source from another. The following identity
allows us to do so even when the form domains differ. Its first
application, with the profile itself, gives the kernel of $L_{-}$.

Let $A\ge cI$, $c>0$, be self-adjoint on a real space $L^{2}(\nu)$,
where $\nu$ is $\sigma$-finite. Suppose $A^{-1}$ has a symmetric
kernel $K>0$ almost everywhere, with
$$
 (A^{-1}\varphi)(x)=\int K(x,y)\varphi(y)\dd\nu(y)
 \qquad\forall\varphi\in L^{2}(\nu),
$$
the integral converging absolutely for almost every $x$.
Let $W\in L^{\infty}(\nu)$ and $h\in L^{2}(\nu)$ be positive almost
everywhere and suppose $A^{-1}(Wh)\le h$. We do not require
$h\in D(A^{\frac{1}{2}})$. Set
$$
 \dd\pi(x,y)=K(x,y)(Wh)(x)(Wh)(y)\dd\nu(x)\dd\nu(y).
$$
For $f\in D(A^{\frac{1}{2}})$ write $z=A^{-1}(Wf)$ and $g=\frac{f}{h}$. Then
\begin{equation}\label{eq:positive-green-remainder}
 \begin{aligned}
 \|A^{\frac{1}{2}}f\|_{2}^{2}-\int Wf^{2}\dd\nu
 &=\|A^{\frac{1}{2}}(f-z)\|_{2}^{2}
   +\frac{1}{2}\iint |g(x)-g(y)|^{2}\dd\pi(x,y)\\
 &\quad+\int\bigg(1-\frac{A^{-1}(Wh)}{h}\bigg)Wf^{2}\dd\nu .
 \end{aligned}
\end{equation}
Indeed, by symmetry and Tonelli's theorem,
$$
 \begin{aligned}
 \iint g(y)^{2}\dd\pi(x,y)=\iint g(x)^{2}\dd\pi(x,y)
 &=\int g^{2}Wh\,A^{-1}(Wh)\dd\nu\\
 &=\int\frac{A^{-1}(Wh)}{h}Wf^{2}\dd\nu\le\int Wf^{2}\dd\nu .
 \end{aligned}
$$
Thus the mixed term is integrable. Fubini's theorem and
$z\in D(A)$ with $Az=Wf$ give
$$
 \begin{aligned}
 \iint g(x)g(y)\dd\pi(x,y)&=\langle Wf,z\rangle=\|A^{\frac{1}{2}}z\|_{2}^{2},\\
 \langle A^{\frac{1}{2}}f,A^{\frac{1}{2}}z\rangle&=\langle f,Az\rangle
     =\int Wf^{2}\dd\nu .
 \end{aligned}
$$
Expanding the two squares now gives~\eqref{eq:positive-green-remainder}.

All three terms are nonnegative. As $\pi$ and $\nu\otimes\nu$ are
equivalent, vanishing of the double integral forces $f=th$ for some
$t\in\R$. If $A^{-1}(Wh)=h$, then $h\in D(A)$ and $Ah=Wh$. Otherwise,
equality in the last term requires $t=0$. We conclude that
$$
 \left\{f\in D(A^{\frac{1}{2}})\ \middle|\ \|A^{\frac{1}{2}}f\|_{2}^{2}=\int Wf^{2}\dd\nu\right\}
 =\begin{cases}
 \spanop\{h\} &\text{if }A^{-1}(Wh)=h,\\
 \{0\} &\text{otherwise}.
 \end{cases}
$$
\begin{proof}[Proof of Corollary~\ref{cor:Lminus}]
By Lemma~\ref{pa:lem:kernels}, $u^{p-1}$ is bounded and $L_{-}=\mathcal{P}-u^{p-1}$ is self-adjoint in $L^{2}(\R^{N})$ with domain $H^{4}(\R^{N})$.
The kernel $G_{\mathcal{P}}(x-y)$ in~\eqref{pa:eq:G} is symmetric and positive almost everywhere. 
Moreover,
$$
 \|G_{\mathcal{P}}*|f|\|_{2}\le\frac{1}{\omega}\|f\|_{2}
 \quad\forall f\in L^{2}(\R^{N})
 \quad\text{and}\quad \mathcal{P}^{-1}(u^{p})=u .
$$
Thus~\eqref{eq:positive-green-remainder} applies with  $A=\mathcal{P}\ge\omega I$ and $W=u^{p-1}$, $h=u$. 
The last term vanishes, so for every $f\in H^{2}(\R^{N})$ and $z=\mathcal{P}^{-1}(u^{p-1}f)$ we have
$$
 Q(f)-\int_{\R^{N}}u^{p-1}f^{2}\dd x
 =Q(f-z)+\frac{1}{2}\iint
 \left|\frac{f(x)}{u(x)}-\frac{f(y)}{u(y)}\right|^{2}\dd\pi(x,y)\ge0 .
$$
Hence $L_{-}\ge0$ and the equality case gives
$\ker(L_{-})=\ker(L_{-}^{\frac{1}{2}})=\spanop\{u\}$.
\end{proof}

\subsection{Symmetry}

\begin{proposition}[Symmetry]\label{prop:symmetry-N}
Assume~\eqref{eq:parameter-range}, and let $u\in H^{2}(\R^{N})$ be a nonzero real
weak solution of $\mathcal{P}u=|u|^{p}$ in $\R^{N}$. Let $U$ be as in
\eqref{pa:eq:factorization} and set $V=(-\Delta+a_{0})U$.
Then $U$ and $V$ are radially symmetric about a common point
$x_{0}\in\R^{N}$. With $r=|x-x_{0}|$, their radial derivatives satisfy
$$
 U'(r),\,V'(r)<0\qquad\forall r>0.
$$
\end{proposition}

\begin{proof}
By Lemma~\ref{pa:lem:kernels} and~\eqref{pa:eq:factorization},
$(U,V)$ is a smooth positive solution of
$$
 \Delta U-a_{0}U+V=0
 \quad\text{and}\quad
 \Delta V-b_{0}V+U^{p}=0
 \qquad\text{in }\R^{N},
$$
with both components tending to zero at infinity. The nonlinearity
$(s,t)\mapsto(-a_{0}s+t,-b_{0}t+s^{p})$ is autonomous and $C^{1}$ on
$(0,\infty)^{2}$. Its Jacobian
$$
 \begin{pmatrix}-a_{0}&1\\ps^{p-1}&-b_{0}\end{pmatrix}
$$
has strictly positive off-diagonal entries there, so \textup{(H1)--(H3)} of
Busca and Sirakov~\cite[p.~42]{BS} hold.
For \textup{(H4)}, choose $\varepsilon>0$ with $p\varepsilon^{p-1}<a_{0}b_{0}$
and take any two points $(s_{i},t_{i})\in(0,\infty)^{2}$ with
$|(s_{i},t_{i})|<\varepsilon$ for $i=1,2$. Evaluating row $i$ of the
negative Jacobian at $(s_{i},t_{i})$ gives the matrix
$$
 \begin{pmatrix}a_{0}&-1\\-ps_{2}^{p-1}&b_{0}\end{pmatrix},
$$
which has positive leading principal minors $a_{0}$ and $a_{0}b_{0}-ps_{2}^{p-1}$.
Thus~\cite[Theorem~1, p.~43]{BS} gives a common center of symmetry
and strict negativity of both radial derivatives for every $r>0$.
\end{proof}

Henceforth we translate each profile so that its center is the origin.
In particular, $u'(r)<0$ for every $r>0$.
\par\Needspace{12\baselineskip}

\subsection{Angular modes}\label{pa:sec:angular}
Differentiating the profile equation yields a positive solution $-u'$ of the linearized equation in degree one. 
To compare it with higher modes we project the heat kernel onto spherical harmonics.
The degree enters only through the order of a modified Bessel function. 
For a related Gaussian representation of the Riesz potential in the Choquard equation, see Xia, Zhang, and Zhang~\cite[Lemma~8.1, (8.3)--(8.5)]{XZZ}.

We work in $\mathcal{H}=L^{2}((0,\infty),r^{N-1}\dd r)$.
We suppress the surface area factor in radial pairings, so $\|f(|\cdot|)\|_{2}^{2}=|\mathbb{S}^{N-1}|\|f\|_{\mathcal{H}}^{2}$.
For each $\ell\ge0$, choose a real orthonormal basis $(Y_{\ell m})_{m=1}^{m_{\ell}}$ of the spherical harmonics of degree $\ell$ with respect to surface measure $\dd\sigma$.
The map $f\mapsto fY_{\ell m}$, where $(fY_{\ell m})(r\theta)=f(r)Y_{\ell m}(\theta)$, identifies $\mathcal{H}$ isometrically with the corresponding sector of $L^{2}(\R^{N})$.

\smallskip\noindent\emph{The heat kernel in each degree.}
Write $\nu_{N}=\frac{N-2}{2}$. 
For $e\in\mathbb{S}^{N-1}$ and $\kappa>0$ the Funk--Hecke formula~\cite[Theorem~2.22]{AtkinsonHan} takes the form
$$
 \int_{\mathbb{S}^{N-1}}e^{\kappa e\cdot\theta}Y_{\ell m}(\theta)\dd\sigma(\theta)
 =(2\pi)^{\frac{N}{2}}\kappa^{-\nu_{N}}I_{\ell+\nu_{N}}(\kappa)Y_{\ell m}(e),
$$
where
$$
 I_{\lambda}(\kappa)=
 \sum_{j=0}^{\infty}
 \frac{\left(\frac{\kappa}{2}\right)^{\lambda+2j}}
      {j!\,\Gamma(\lambda+j+1)}
 \qquad\forall\lambda\ge0 .
$$
To fix the normalization, including when $N=2$, recall that
$r^{\ell} Y_{\ell m}(\theta)$ extends to a homogeneous harmonic polynomial on $\R^{N}$.
Completing the square and using the mean value property about $ze$, we obtain
$$
 \int_{\R^{N}}e^{-\frac{|x|^{2}}{2}+ze\cdot x}|x|^{\ell} Y_{\ell m}\big(\tfrac{x}{|x|}\big)\dd x
 =(2\pi)^{\frac{N}{2}}e^{\frac{z^{2}}{2}}z^{\ell} Y_{\ell m}(e)
 \qquad\forall z\in\R .
$$
Gaussian decay permits termwise integration on bounded $z$-intervals.
In polar coordinates, comparison of the coefficients of $z^{k}$ shows that the angular moment vanishes unless $k=\ell+2j$ for some integer $j\ge0$. 
In that case
$$
 \int_{0}^{\infty} r^{N-1+2\ell+2j}e^{-\frac{r^{2}}{2}}\dd r
 =2^{\nu_{N}+\ell+j}\Gamma(\nu_{N}+\ell+j+1),
$$
and hence
$$
 \frac{1}{k!}\int_{\mathbb{S}^{N-1}}(e\cdot\theta)^{k}Y_{\ell m}(\theta)\dd\sigma(\theta)
 =\frac{(2\pi)^{\frac{N}{2}}Y_{\ell m}(e)}{2^{\nu_{N}+\ell+2j}j!\,\Gamma(\nu_{N}+\ell+j+1)} .
$$
Summing the exponential series gives the stated formula.

For $t,r,s>0$ set $\kappa=\frac{rs}{2t}$. The projected heat kernel is
$$
 H_{\ell,t}(r,s)
 =\frac{e^{-\frac{r^{2}+s^{2}}{4t}}}{(4\pi t)^{\frac{N}{2}}}
 (2\pi)^{\frac{N}{2}}\kappa^{-\nu_{N}}I_{\ell+\nu_{N}}(\kappa).
$$
Indeed, writing $y=s\theta$ in the convolution and using $|re-s\theta|^{2}=r^{2}+s^{2}-2rs\,e\cdot\theta$ gives
$$
 (H_{t}*(fY_{\ell m}))(re)=Y_{\ell m}(e)\int_{0}^{\infty} H_{\ell,t}(r,s)f(s)\,s^{N-1}\dd s
 \quad\forall f\in C_{c}^{\infty}(0,\infty).
$$
By density and self-adjointness each sector reduces $e^{t\Delta}$, hence also $-\Delta$. 
The kernel is independent of $m$, so the restriction of $-\Delta$ transported to $\mathcal{H}$ depends only on $\ell$. 
Denoting it by $T_{\ell}$, we have
$$
 \begin{aligned}
 D(T_{\ell})&=\{f\in\mathcal{H}\mid fY_{\ell m}\in H^{2}(\R^{N})\},\\
 T_{\ell} f&=-f''-\frac{N-1}{r}f'
          +\frac{\ell(\ell+N-2)}{r^{2}}f
       \quad\text{in }\mathscr{D}'(0,\infty).
 \end{aligned}
$$
The domain inherited from $\R^{N}$ fixes the realization at the origin, also in degree zero.

\smallskip\noindent\emph{Sector forms.}
Since $pu^{p-1}$ is radial and bounded, $\mathcal{P}$ and $L_{+}$
restrict in degree $\ell$ to
$$
 A_{\ell}=\gamma(T_{\ell}+a_{0})(T_{\ell}+b_{0})
 \quad\text{and}\quad A_{\ell}-pu^{p-1} .
$$
By the spectral theorem,
$$
 D(A_{\ell})=\{f\in\mathcal{H}\mid fY_{\ell m}\in H^{4}(\R^{N})\}
 \quad\text{and}\quad D(A_{\ell}^{\frac{1}{2}})=D(T_{\ell}).
$$
For $f\in D(T_{\ell})$ set
$$
 Q_{\ell}[f]=\|A_{\ell}^{\frac{1}{2}}f\|_{\mathcal{H}}^{2}
 \quad\text{and}\quad
 J_{+}[f]=p\int_{0}^{\infty} u^{p-1}f^{2}\,r^{N-1}\dd r .
$$
For $\phi\in H^{2}(\R^{N})$ denote its orthogonal projection onto the
$(\ell,m)$ sector by $f_{\ell m}Y_{\ell m}$.
Each projection commutes with $\mathcal{P}^{\frac{1}{2}}$ and multiplication
by $u^{\frac{p-1}{2}}$. Parseval's identity gives
$$
 \begin{aligned}
 Q(\phi)&=\sum_{\ell=0}^{\infty}\sum_{m=1}^{m_{\ell}}Q_{\ell}[f_{\ell m}],\\
 \langle L_{+}\phi,\phi\rangle
 &=\sum_{\ell=0}^{\infty}\sum_{m=1}^{m_{\ell}}
       \big(Q_{\ell}[f_{\ell m}]-J_{+}[f_{\ell m}]\big).
 \end{aligned}
$$
The harmonic expansion thus converges in $H^{2}(\R^{N})$
by~\eqref{eq:weak-inverse}.
\Needspace{9\baselineskip}
\begin{proposition}[Angular decomposition]\label{nd:prop:angular}
Assume~\eqref{eq:parameter-range}, and let $u\in H^{2}(\R^{N})$ be a positive
solution of~\eqref{pa:eq:profile} centered at the origin. Then
\begin{enumerate}[label=\textup{(\roman*)},leftmargin=*]
\item For $f\in D(T_{1})$ we have $Q_{1}[f]\ge J_{+}[f]$, with equality
if and only if $f\in\spanop\{u'\}$. Moreover,
$$
 0<\mu_{1}:=
 \min_{\substack{0\ne f\in D(T_{1})\\f\perp_{\mathcal{H}}u'}}
 \frac{Q_{1}[f]-J_{+}[f]}{Q_{1}[f]}<1 .
$$
\item For every $\ell\ge2$,
$$
 \begin{gathered}
 Q_{\ell}[f]-J_{+}[f]\ge\mu_{2} Q_{\ell}[f]\qquad\forall f\in D(T_{\ell}),\\
 0<\mu_{2}:=\min_{0\ne f\in D(T_{2})}
 \frac{Q_{2}[f]-J_{+}[f]}{Q_{2}[f]}<1 .
 \end{gathered}
$$
The inequality is strict for $\ell>2$ and $f\ne0$.
\item Write $\ker_{H^{2}}(L_{+})$ for the weak kernel of $L_{+}:H^{2}(\R^{N})\to H^{-2}(\R^{N})$. 
Then
\begin{equation}\label{nd:eq:kernel-decomposition}
 \ker_{H^{2}}(L_{+})
 =\bigl(\ker_{H^{2}}(L_{+})\cap H^{2}_{\rm rad}(\R^{N})\bigr)
 \oplus\spanop\{\partial_{1}u,\ldots,\partial_{N}u\}.
\end{equation}
\end{enumerate}
\end{proposition}

\begin{proof}
\emph{Comparison of the Green kernels.}
The series for $I_{\lambda}$ gives, for $\lambda\ge0$ and $\kappa>0$,
$$
 I_{\lambda}'=I_{\lambda+1}+\frac{\lambda}{\kappa}I_{\lambda}
 \quad\text{and}\quad
 I_{\lambda+1}'=I_{\lambda}-\frac{\lambda+1}{\kappa}I_{\lambda+1}.
$$
The same series gives
$\frac{I_{\lambda+1}(\kappa)}{I_{\lambda}(\kappa)}
 \sim\frac{\kappa}{2(\lambda+1)}$ as $\kappa\downarrow0$.
Thus $I_{\lambda+1}<I_{\lambda}$ near zero. At a first point of
equality the derivative of $I_{\lambda+1}-I_{\lambda}$ would be
nonnegative, whereas the two identities above give
$$
 (I_{\lambda+1}-I_{\lambda})'(\kappa)
 =-\frac{2\lambda+1}{\kappa}I_{\lambda}(\kappa)<0 .
$$
Consequently
$$
 \begin{alignedat}{2}
 0&<I_{\lambda+1}(\kappa)<I_{\lambda}(\kappa)
 &&\quad\text{for all }\lambda\ge0,\ \kappa>0,\\
 0&<H_{\ell+1,t}(r,s)<H_{\ell,t}(r,s)
 &&\quad\text{for all }\ell\ge0,\ t,r,s>0 .
 \end{alignedat}
$$

By~\eqref{pa:eq:G} and the semigroup property,
$$
 G_{\mathcal{P}}=\int_{0}^{\infty}\zeta(t)H_{t}\dd t,\qquad
 \zeta(t)=\frac{1}{\gamma}\int_{0}^{t} e^{-a_{0} v-b_{0}(t-v)}\dd v .
$$
In particular, $0<\zeta(t)\le\frac{t}{\gamma} e^{-a_{0}t}$, with equality
at the double root. Put
$$
 K_{\ell}(r,s)=\int_{0}^{\infty}\zeta(t)H_{\ell,t}(r,s)\dd t .
$$
To include the diagonal $r=s$ it suffices to estimate $H_{0,t}$.
For fixed $r,s>0$ and $0<t\le1$, the inequality
$1-\cos\varphi\ge\frac{2\varphi^{2}}{\pi^{2}}$ on $[0,\pi]$ gives
$$
 \begin{aligned}
 H_{0,t}(r,s)
 &=\int_{\mathbb{S}^{N-1}}H_{t}(re-s\theta)\dd\sigma(\theta)\\
 &\le C_{N} t^{-\frac{N}{2}}\int_{0}^{\infty}
 e^{-\frac{rs}{\pi^{2}t}\varphi^{2}}\varphi^{N-2}\dd\varphi
 \le C_{r,s,N}t^{-\frac{1}{2}},
 \end{aligned}
$$
where $\cos\varphi=e\cdot\theta$. For $t\ge1$ the bound
$H_{0,t}(r,s)\le|\mathbb{S}^{N-1}|(4\pi t)^{-\frac{N}{2}}$ suffices.
Integration in $t$ yields
\begin{equation}\label{nd:eq:angular-comparison}
 0<K_{\ell+1}(r,s)<K_{\ell}(r,s)=K_{\ell}(s,r)<\infty
 \qquad\forall r,s>0,\quad\forall\ell\ge0 .
\end{equation}
Since the heat semigroup preserves constants,
$$
 \int_{0}^{\infty} K_{\ell}(r,s)\,s^{N-1}\dd s
 \le \int_{0}^{\infty} K_{0}(r,s)\,s^{N-1}\dd s
 =\int_{0}^{\infty}\zeta(t)\dd t=\frac{1}{\omega} .
$$
By symmetry and Schur's test, $K_{\ell}$ defines a bounded operator
on $\mathcal{H}$. To identify it, note that
$$
 \int_{0}^{\infty}\zeta(t)e^{-\lambda t}\dd t
 =\frac{1}{\gamma(\lambda+a_{0})(\lambda+b_{0})}
 \qquad\forall\lambda\ge0 .
$$
The spectral theorem and the projected heat kernel formula give
$$
 (A_{\ell}^{-1}f)(r)=\int_{0}^{\infty} K_{\ell}(r,s)f(s)\,s^{N-1}\dd s
 \qquad\text{for a.e. }r>0,
$$
first for $f\in C_{c}^{\infty}(0,\infty)$ by Fubini, then for every $f\in\mathcal{H}$ by density.
Schur's bound applied to $|f|$ gives absolute convergence almost everywhere.
Together with $A_{\ell}\ge\omega I$, this verifies the hypotheses on the operator and its Green kernel in~\eqref{eq:positive-green-remainder} for every $\ell\ge0$.

\smallskip\noindent\emph{Attainment in each sector.}
For $\ell\ge1$ put
$$
 \rho_{\ell}=\inf_{0\ne f\in D(T_{\ell})}\frac{Q_{\ell}[f]}{J_{+}[f]} .
$$
We shall need attainment also on the subspace orthogonal to
$u'$ in degree one. We first prove that
$u^{\frac{p-1}{2}}\mathcal{P}^{-\frac{1}{2}}$ is compact on $L^{2}(\R^{N})$.
Indeed, $\mathcal{P}^{-\frac{1}{2}}$ maps $L^{2}(\R^{N})$ boundedly into
$H^{2}(\R^{N})$, so $\mathbf{1}_{B_{R}}u^{\frac{p-1}{2}}\mathcal{P}^{-\frac{1}{2}}$
is compact by Rellich, and
$$
 \|\mathbf{1}_{\R^{N}\setminus B_{R}}u^{\frac{p-1}{2}}\mathcal{P}^{-\frac{1}{2}}\|
 \le\frac{1}{\sqrt{\omega}}\sup_{|x|\ge R}u(x)^{\frac{p-1}{2}}
 \longrightarrow0\qquad\text{as }R\to\infty .
$$
Restriction to the $(\ell,m)$ sector now gives compactness of
$u^{\frac{p-1}{2}}A_{\ell}^{-\frac{1}{2}}$ on $\mathcal{H}$.
If $E\subset D(T_{\ell})$ is a nonzero subspace closed in the form norm,
$A_{\ell}^{\frac{1}{2}}E$ is closed in $\mathcal{H}$. Taking
$x=A_{\ell}^{\frac{1}{2}}f$ gives
$$
 \min_{0\ne f\in E}\frac{Q_{\ell}[f]}{J_{+}[f]}
 =\Big( p \max\Big\{  \|u^{\frac{p-1}{2}}A_{\ell}^{-\frac{1}{2}} x\|_{\mathcal{H}}^{2}  \, \,\Big|\,\,x\in A_{\ell}^{\frac{1}{2}}E \,,\, \|x\|_{\mathcal{H}}=1
 \Big\} \Big)^{-1}>0 ,
$$
since this compact operator is injective and its restriction to
$A_{\ell}^{\frac{1}{2}}E$ attains its norm.

\begin{enumerate}[label=\textup{(\roman*)},leftmargin=*]
\item \emph{Degree one.} By Lemma~\ref{pa:lem:kernels},
$u\in H^{5}(\R^{N})$. Differentiation of~\eqref{pa:eq:profile} gives
$$
 \partial_{j} u(r\theta)=u'(r)\theta_{j}
 \quad\text{and}\quad \mathcal{P}\partial_{j} u=pu^{p-1}\partial_{j} u
 \qquad\forall j\in\{1,\ldots,N\}.
$$
Thus $u'\in D(A_{1})$ and $A_{1}^{-1}(pu^{p-1}u')=u'$.
By Proposition~\ref{prop:symmetry-N}, $-u'>0$ on $(0,\infty)$.
For related uses of translations see \cite[Lemma~2.1]{CGNT}
and~\cite[Lemma~7.2]{FLS}. By~\eqref{eq:positive-green-remainder}
with $A=A_{1}$, $W=pu^{p-1}$, and $h=-u'$,
$$
 \rho_{1}=1\quad\text{and}\quad
 \{f\in D(T_{1})\mid Q_{1}[f]=J_{+}[f]\}
 =\ker(A_{1}-pu^{p-1})=\spanop\{u'\}.
$$
Since the coordinate functions span the degree-one harmonics,
$$
 \phi\perp_{L^{2}}\partial_{j} u\quad\forall j=1,\ldots,N
 \quad\Longleftrightarrow\quad
 f_{1m}\perp_{\mathcal{H}}u'\quad\forall m=1,\ldots,m_{1} .
$$
The orthogonality condition is closed in the form norm since
$A_{1}\ge\omega I$. Attainment and the equality case just proved give
$$
 \min_{\substack{0\ne f\in D(T_{1})\\ f\perp_{\mathcal{H}}u'}}
 \frac{Q_{1}[f]}{J_{+}[f]}>1 .
$$
Since $\frac{Q_{1}[f]-J_{+}[f]}{Q_{1}[f]}=1-\frac{J_{+}[f]}{Q_{1}[f]}$, the same minimizer
attains $\mu_{1}$ and $0<\mu_{1}<1$.

\item \emph{Higher degrees.}
Let $w$ attain $\rho_{\ell}$ for some $\ell\ge1$.
Since $pu^{p-1}w\in\mathcal{H}$, the Euler equation yields
$$
 w\in D(A_{\ell})\quad\text{and}\quad w=\rho_{\ell} A_{\ell}^{-1}(pu^{p-1}w).
$$
We need only $|w|\in\mathcal{H}$, since we take the modulus in the source. Set
$$
 z=\rho_{\ell} A_{\ell}^{-1}(pu^{p-1}|w|)\in D(A_{\ell})
 \quad\text{and}\quad w_{\pm}=\max\{\pm w,0\}.
$$
If $w$ changes sign, then by~\eqref{nd:eq:angular-comparison}
$$
 z-|w|=2\rho_{\ell}\min\{A_{\ell}^{-1}(pu^{p-1}w_{+}),A_{\ell}^{-1}(pu^{p-1}w_{-})\}>0
 \quad\text{a.e.}
$$
This would give
$$
 \rho_{\ell} J_{+}[z]\le Q_{\ell}[z]
 =p\rho_{\ell}\int_{0}^{\infty} u^{p-1}z|w|\,r^{N-1}\dd r
 <\rho_{\ell} J_{+}[z].
$$
Thus $w$ has one sign, strictly so by its integral equation.
Choose $w_{\ell}>0$ a.e., with $w_{1}=-u'$.

For $\ell\ge j\ge1$, the kernel ordering gives
$$
 A_{\ell}^{-1}(p\rho_{j} u^{p-1}w_{j})
 \le A_{j}^{-1}(p\rho_{j} u^{p-1}w_{j})=w_{j},
$$
strictly a.e. if $\ell>j$. Apply~\eqref{eq:positive-green-remainder}
with $A=A_{\ell}$, $W=p\rho_{j} u^{p-1}$, and $h=w_{j}$. No assumption that
$w_{j}\in D(T_{\ell})$ is needed. 
This distinction matters when $N=2$ and $j=1$.
Indeed, since $U=\Phi_{a_{0}}*V$, $\int_{\R^{2}}\Phi_{a_{0}}=1/a_{0}$,
and $V$ is strictly radially decreasing, we have
$$
 2U''(0)=a_{0}U(0)-V(0)<0 .
$$
Thus $u'(r)=u''(0)r+O(r^{3})$ as $r\downarrow0$, with $u''(0)<0$.
Since $u'\in D(T_{1})$, the assumption that $u'\in D(T_{\ell})$
for some $\ell\ge2$ would imply
$$
 (T_{\ell}-T_{1})u'=\frac{\ell^{2}-1}{r^{2}}u'
 \in L^{2}((0,1),r\dd r),
$$
contrary to the expansion above.
For $\ell=j$ we get
$$
 \{f\in D(T_{j})\mid Q_{j}[f]=\rho_{j}J_{+}[f]\}=\spanop\{w_{j}\}.
$$
For $\ell>j$ the last term alone gives
$$
 \begin{aligned}
 (\rho_{\ell}-\rho_{j})J_{+}[w_{\ell}]
 &=Q_{\ell}[w_{\ell}]-\rho_{j}J_{+}[w_{\ell}]\\
 &\ge p\rho_{j}\int_{0}^{\infty}
 \bigg(1-\frac{A_{\ell}^{-1}(p\rho_{j} u^{p-1}w_{j})}{w_{j}}\bigg)
 u^{p-1}w_{\ell}^{2}\,r^{N-1}\dd r>0 .
 \end{aligned}
$$
Thus $1=\rho_{1}<\rho_{2}<\cdots$, and for $\ell\ge2$ and $f\in D(T_{\ell})$,
$$
 Q_{\ell}[f]-J_{+}[f]\ge
 \left(1-\frac{1}{\rho_{\ell}}\right)Q_{\ell}[f]
 \ge\left(1-\frac{1}{\rho_{2}}\right)Q_{\ell}[f].
$$
The last bound is strict for $\ell>2$ and $f\ne0$. Equality at
$w_{2}$ gives $\mu_{2}=1-\frac{1}{\rho_{2}}$.

\item \emph{Reduction to degree zero.}
If $\phi\in\ker_{H^{2}}(L_{+})$, then
$\mathcal{P}\phi=pu^{p-1}\phi\in L^{2}(\R^{N})$, whence $\phi\in H^{4}(\R^{N})$.
Projection onto the $(\ell,m)$ sector gives, for every $\ell\ge0$
and $m=1,\ldots,m_{\ell}$,
$$
 (A_{\ell}-pu^{p-1})f_{\ell m}=0
 \quad\text{and}\quad Q_{\ell}[f_{\ell m}]=J_{+}[f_{\ell m}] .
$$
Parts \textup{(i)} and \textup{(ii)} give
$$
 f_{1m}\in\spanop\{u'\}\quad\forall m=1,\ldots,m_{1}
 \quad\text{and}\quad f_{\ell m}=0\quad
 \forall\ell\ge2,\ \forall m=1,\ldots,m_{\ell} .
$$
The radial kernel and the translations are orthogonal, giving~\eqref{nd:eq:kernel-decomposition}.\qedhere
\end{enumerate}
\end{proof}
\section{The radial spectral gap and optimal coercivity}\label{sec:radial}

We prove that the constrained quotient $\Lambda$ of
Theorem~\ref{nd:thm:full-range} satisfies $\Lambda>p$ at every
centered positive solution. This is the estimate needed in
Section~\ref{sec:uniqueness}, where the profile is not known
a priori to minimize the action.

The comparison function is the logarithmic derivative
$X=-rU'/U$ associated with dilations of the profile. A local
Pohozaev identity gives a positive remainder in the equation
for the flux $MX'$, where $M=r^{N-1}U^{2}$. We use this remainder
twice, first to prove $X'>0$ and then, through two Picone
identities, to bound $\Lambda$ from below. Replacing $X$ by an
extremal gives the exact radial deficit. Proposition~\ref{nd:prop:angular}
then accounts for the nonradial modes.

\subsection{Radial fluxes and resolvent quotients}\label{sec:flux}

Let $U\in H^{2}(\R^{N})$ be a centered positive solution of
$\mathcal{A}U=U^{p}$ in $\R^{N}$. By Proposition~\ref{prop:symmetry-N},
$U'(r)<0$ for every $r>0$. By Lemma~\ref{pa:lem:kernels}\,\textup{(iii)},
for every $0<\eta<\sqrt{a_{0}}$ there is a constant $C_{\eta}>0$ such that
\begin{equation}\label{eq:power-decay-assumption}
 \sum_{\substack{\nu\in\mathbb{N}_{0}^{N}\\|\nu|\le 5}}
 |D^{\nu} U(x)|
 \le C_{\eta} e^{-\eta|x|}\qquad\forall x\in\R^{N}.
\end{equation}
Subcriticality gives the positive coefficient
\begin{equation}\label{eq:tau-p}
 \tau_{p}=4-\frac{N(p-1)}{p+1}
       =\frac{N+4-(N-4)p}{p+1}>0.
\end{equation}
\Needspace{6\baselineskip}
The factorization~\eqref{pa:eq:factorization} gives
\begin{equation}\label{nd:eq:normalized-fourth-order}
 \begin{gathered}
 (-\Delta+a_{0})U=V,\qquad
 (-\Delta+b_{0})V=U^{p},\\
 V=(-\Delta+b_{0})^{-1}U^{p}>0
 \quad\text{and}\quad
 L_{p}=\mathcal{A}-pU^{p-1}.
 \end{gathered}
\end{equation}
Lemma~\ref{pa:lem:kernels}\,\textup{(iii)} also gives exponential decay of
$V$ and its derivatives through order three. Since $U$ and
$V$ are smooth and radial, $U',V'=O(r)$ as $r\downarrow0$.
Let $S_{c}=(-\Delta+c)^{-1}$ for $c>0$ and $\dd\mu=r^{N-1}U^{p+1}\dd r$.
This is a finite measure with full support on $(0,\infty)$.
The second component $V$ and the resolvent $S_{c}U$ have
opposite monotonicities relative to $U$. Write
\begin{equation}\label{nd:eq:flux-definitions}
 w=\frac{V}{U},\qquad
 \eta_{c}=\frac{S_{c}U}{U},\qquad
 \Psi=a_{0}\eta_{a_{0}}+b_{0}\eta_{b_{0}}.
\end{equation}

\begin{lemma}[Monotonicity of radial quotients]\label{nd:lem:flux}
With $H_{\theta}$ the heat kernel, put
$\mathcal{Q}(\theta,r)=(H_{\theta}*U)(r)/U(r)$. For every $\theta>0$,
$$
 \partial_{r}\mathcal{Q}(\theta,r)>0\quad\forall r>0
 \quad\text{and}\quad
 \partial_{rr}\mathcal{Q}(\theta,0)>0.
$$
For each $c>0$, the functions $\eta_{c}$ and $\Psi$ belong to $L^{2}(\mu)$.
Moreover,
\begin{equation}\label{nd:eq:flux-signs}
 w'(r)<0,\qquad \eta_{c}'(r)>0,\qquad \Psi'(r)>0\qquad\forall r>0.
\end{equation}
\end{lemma}

\begin{proof}
Set $M=r^{N-1}U^{2}$. For any smooth radial function $v$ the flux
$$
 M\left(\frac{v}{U}\right)'=r^{N-1}(Uv'-U'v)
$$
satisfies
\begin{equation}\label{eq:quotient-flux}
 \frac{1}{M}\left[M\left(\frac{v}{U}\right)'\right]'=\frac{\Delta v}{U}-\frac{v}{U}\frac{\Delta U}{U},
 \qquad \frac{\Delta U}{U}=a_{0}-w .
\end{equation}

\smallskip\noindent\emph{The component ratio.}
For $Z_{w}=Mw'$, the second equation
in~\eqref{nd:eq:normalized-fourth-order} gives
$$
 \frac{Z_{w}'}{M}=(b_{0}-a_{0})w+w^{2}-U^{p-1}.
$$
Since $U'<0$, differentiation gives
\begin{equation}\label{nd:eq:first-flux}
 -\left(\frac{Z_{w}'}{M}\right)'
 +(2w+b_{0}-a_{0})\frac{Z_{w}}{M}=(U^{p-1})'<0 .
\end{equation}
The Wronskian formula for $Z_{w}$ gives, for each $0<\eta<\sqrt{a_{0}}$,
$$
 Z_{w}(r)=
 \begin{cases}
  O(r^{N})&\text{as }r\downarrow0,\\
  O(r^{N-1}e^{-2\eta r})&\text{as }r\to\infty .
 \end{cases}
$$
If $Z_{w}$ were nonnegative anywhere, it would attain a nonnegative
maximum at some $r_{0}>0$. At that point $Z_{w}'=0$ and
$2w+b_{0}-a_{0}>0$, so~\eqref{nd:eq:first-flux} would give
$$
 0>M(r_{0})(U^{p-1})'(r_{0})
 =-Z_{w}''(r_{0})+(2w(r_{0})+b_{0}-a_{0})Z_{w}(r_{0})\ge0 .
$$
Thus $w'<0$ on $(0,\infty)$.

\smallskip\noindent\emph{The heat flow.}
The sign of $w'$ determines the sign of the source in the parabolic equation for the flux. 
Write $U_{\theta}=H_{\theta}*U$ for $\theta>0$ and $U_{0}=U$.
By~\eqref{eq:quotient-flux} and the heat equation,
$$
 \partial_{\theta}\mathcal{Q}
 =\frac{\partial_{r}(M\partial_{r}\mathcal{Q})}{M}+(a_{0}-w)\mathcal{Q} .
$$
Applying $M\partial_{r}$ and using
$$
 M\partial_{r}\big((a_{0}-w)\mathcal{Q}\big)
 =(a_{0}-w)M\partial_{r}\mathcal{Q}-Mw'\mathcal{Q} ,
$$
we find that $F=e^{-a_{0}\theta}M\partial_{r}\mathcal{Q}$ satisfies
\begin{equation}\label{eq:heat-flux}
 \partial_{\theta} F-M\partial_{r}\left(\frac{\partial_{r}F}{M}\right)+wF
 =-e^{-a_{0}\theta}Mw'\mathcal{Q}>0
 \qquad\forall\theta,r>0 .
\end{equation}
We check the boundary behavior before applying the minimum principle.
For $0\le k\le4$, the derivatives $\nabla^{k} U$ are bounded and uniformly continuous by~\eqref{eq:power-decay-assumption}. 
Hence
$$
 \|\nabla^{k} U_{\theta}\|_{\infty}\le\|\nabla^{k} U\|_{\infty}
 \quad\text{and}\quad
 \|\nabla^{k} U_{\theta}-\nabla^{k} U\|_{\infty}\to0
 \quad\text{as }\theta\downarrow0.
$$
In particular, for each $T>0$,
$$
 F\in C([0,T]\times(0,\infty))\cap C^{1,2}((0,T]\times(0,\infty)),
 \qquad F(0,r)=0\quad\forall r>0 .
$$
Radial symmetry gives $|U_{\theta}'(r)|\le r\|\nabla^{2}U\|_{\infty}$.
Consequently, uniformly in $\theta\ge0$,
$$
 M|\partial_{r}\mathcal{Q}|\le r^{N-1}\big(U|U_{\theta}'|+|U'|\|U\|_{\infty}\big)
 =\begin{cases}
 O(r^{N})&\text{as }r\downarrow0,\\
 O(r^{N-1}e^{-\eta r})&\text{as }r\to\infty .
 \end{cases}
$$
If $\inf_{[0,T]\times(0,\infty)}F<0$, these uniform bounds force
the infimum to be attained at some $(\theta_{0},r_{0})$ with
$0<\theta_{0}\le T$ and $0<r_{0}<\infty$. At that point,
$$
 \partial_{\theta} F\le0,\quad \partial_{r}F=0,\quad
 \partial_{rr}F\ge0,\qquad
 0<\partial_{\theta} F-\partial_{rr}F+wF\le0
$$
by~\eqref{eq:heat-flux}, using the left derivative if $\theta_{0}=T$.
Thus $F\ge0$. The same argument at a zero excludes equality
for $\theta,r>0$, proving $\partial_{r}\mathcal{Q}>0$.

At $r=0$ the first derivative vanishes by symmetry. For every
$\theta>0$, using $U_{\theta}=U\mathcal{Q}$ and
$\Delta U_{\theta}=H_{\theta}*((a_{0}-w)U)$, we obtain
$$
 \begin{aligned}
 NU(0)\partial_{rr}\mathcal{Q}(\theta,0)
 &=\Delta U_{\theta}(0)-\mathcal{Q}(\theta,0)\Delta U(0)\\
 &=\int_{\R^{N}}H_{\theta}(x)\big(w(0)-w(|x|)\big)U(x)\dd x>0 .
 \end{aligned}
$$

\smallskip\noindent\emph{Resolvent quotients.}
For $c>0$, formula~\eqref{pa:eq:G} and Tonelli's theorem give
$$
 S_{c}U=\int_{0}^{\infty} e^{-c\theta}U_{\theta}\dd\theta
 \quad\text{and}\quad
 \|\nabla^{k}(S_{c}U)\|_{\infty}\le\frac{1}{c}\|\nabla^{k} U\|_{\infty}
 \quad\text{for }0\le k\le4 .
$$
On compact radial intervals, including the origin, $U$ is bounded away from zero. 
The same heat kernel bounds therefore allow up to four derivatives under the integral for $\eta_{c}$, by dominated convergence. 
In particular,
\begin{equation}\label{eq:resolvent-slope}
 \begin{aligned}
 \eta_{c}'(r)&=\int_{0}^{\infty} e^{-c\theta}\partial_{r}\mathcal{Q}(\theta,r)\dd\theta>0,\\
 \Psi'(r)&=a_{0}\eta_{a_{0}}'(r)+b_{0}\eta_{b_{0}}'(r)>0\qquad\forall r>0 .
 \end{aligned}
\end{equation}
Finally, Young's inequality and $\|\Phi_{c}\|_{1}=1/c$ give
$$
 \|\eta_{c}\|_{L^{2}(\mu)}^{2}
 =\int_{0}^{\infty} U^{p-1}(S_{c}U)^{2}\,r^{N-1}\dd r
 \le \frac{\|U\|_{\infty}^{p-1}}{c^{2}}\|U\|_{\mathcal{H}}^{2}<\infty .
$$
Thus $\Psi\in L^{2}(\mu)$ as well.
\end{proof}

\subsection{A local Pohozaev identity and the logarithmic slope}\label{sec:log-radius}

We shall use the logarithmic slope of the fourth-order profile,
\begin{equation}\label{eq:log-slope}
 X(r)=-\frac{rU'(r)}{U(r)}\qquad\forall r>0.
\end{equation}
The scalar problem illustrates the role of the Pohozaev function.
Kwong~\cite[(4.10), Lemma~21]{Kwong} studied the intersections of
$-rv'/v$ with horizontal lines through the zeros of $rv'+\lambda v$.
For $N\ge3$, Tang~\cite[Proposition~2.5(i)--(ii) and (A.7)]{TangBound}
related the derivative of this slope to the Pohozaev function of a
positive radial $H^{1}$ solution.

For comparison, let $v$ be a smooth positive radial solution of
$-\Delta v+v=v^{p}$ with $v,v'$ exponentially decaying, $N\ge2$, and
$p>1$ subcritical for $H^{1}(\R^{N})$. Its radial energy satisfies
$$
 e(r)=(v')^{2}+\frac{2v^{p+1}}{p+1}-v^{2},\qquad
 e'(r)=-\frac{2(N-1)}{r}(v')^{2}\quad\forall r>0 .
$$
Since $e(\infty)=0$ and $v$ cannot be constant on a tail, $e>0$.
Thus $v^{p-1}>\frac{p+1}{2}$ at every critical point, including the origin. 
The equation gives $v''<0$ at each such point, so $v'<0$ on $(0,\infty)$. 
Put
$$
 P_{\rm sc}(r)=r^{N} e(r)+(N-2)r^{N-1}vv'.
$$
The scalar equation gives
$$
 P_{\rm sc}'(r)=r^{N-1}v^{2}
 \left[\left(\frac{2N}{p+1}-(N-2)\right)v^{p-1}-2\right].
$$
The bracket decreases strictly to $-2$ by subcriticality. 
Since $P_{\rm sc}(0)=P_{\rm sc}(\infty)=0$, the derivative changes sign once, from positive to negative. 
Hence $P_{\rm sc}>0$ and
$$
 r^{N-1}v^{2}\left(-\frac{rv'}{v}\right)'
 =P_{\rm sc}(r)+\frac{p-1}{p+1}r^{N}v^{p+1}>0
 \qquad\forall r>0 .
$$

For the fourth-order problem the Pohozaev function enters the
\emph{equation} for the flux $MX'$. A second term, involving the
derivative of $V/U$, has the same favorable sign by
Lemma~\ref{nd:lem:flux}. Recall the two weights
$$
 M=r^{N-1}U^{2},\qquad n=r^{N-1}U^{p+1}=MU^{p-1},
 \qquad \dd\mu=n\dd r .
$$
Unless limits or a measure are indicated, integrals in the radial
variable are taken over $(0,\infty)$ with respect to $\dd r$.
For $F\in L^{2}(\mu)$ define its mean and centered primitive by
\begin{equation}\label{pi:eq:D}
 \begin{aligned}
 \overline{F}&=\frac{\int_{0}^{\infty} nF\dd r}{\int_{0}^{\infty} n\dd r},\\
 \mathcal{D}_{F}(r)&=\int_{0}^{r} n(s)\big(\overline{F}-F(s)\big)\dd s\\
 &=\int_{r}^{\infty} n(s)\big(F(s)-\overline{F}\big)\dd s .
 \end{aligned}
\end{equation}
In particular $X\in L^{2}(\mu)$, since for each $0<\eta<\sqrt{a_{0}}$,
\begin{equation}\label{eq:X-integrable}
 \begin{aligned}
 \int_{0}^{\infty} nX^{2}\dd r
 &=\int_{0}^{\infty} r^{N+1}U^{p-1}(U')^{2}\dd r\\
 &\le C_{\eta}^{p+1}\int_{0}^{\infty} r^{N+1}e^{-(p+1)\eta r}\dd r<\infty
 \end{aligned}
\end{equation}
by~\eqref{eq:power-decay-assumption}.
To give the two equations the same diagonal part, we shift the
second component by a multiple of $U$. Set
$$
 c=\frac{a_{0}+b_{0}}{2},\qquad d=\frac{b_{0}-a_{0}}{2},\qquad
 H=(-\Delta+c) U=V+dU,\qquad z=\frac{H}{U}=w+d .
$$

\begin{lemma}[Strict concavity in the logarithmic radius]\label{lem:log-radius}
For every centered positive profile under~\eqref{eq:parameter-range},
\begin{equation}\label{eq:log-shape}
 X'(r)>0\quad\forall r>0
 \qquad\text{and}\qquad
 \frac{\dd^{2}}{\dd t^{2}}\log U(e^{t})=-e^{t}X'(e^{t})<0
 \quad\forall t\in\R .
\end{equation}
For each $\lambda>1$, the ratio $U(\lambda r)/U(r)$ has strictly negative derivative on $(0,\infty)$, and $X(r)\to\infty$ as $r\to\infty$.
The mean and centered primitive of $X$ satisfy
$$
 \overline{X}=\frac{N}{p+1},\qquad W:=\mathcal{D}_{X}=\frac{rn}{p+1}.
$$
For the flux $Z_{X}=MX'$ we have the uniform estimate
$$
 \varepsilon_{U}:=\inf_{r>0}
 \left(\frac{-M(Z_{X}'/M)' +2z Z_{X}}{W}-(p-1)\right)>0 .
$$
\end{lemma}

\begin{proof}
We first construct the positive remainder $\mathcal{R}_{U}$.
The essential point is to recognize it in the equation for $MX'$, where it will give both the strict sign of $X'$ and the quantitative bound in the statement.

\smallskip\noindent\emph{Step 1. The local Pohozaev identity.}
Since $a_{0}=c-d$ and $b_{0}=c+d$, the factorization of $\mathcal{A}$ and Lemma~\ref{nd:lem:flux} give
\begin{align*}
 \mathcal{A}&=(-\Delta+c)^{2}-d^{2},\qquad z=w+d>d,\qquad z'=w'<0,\\
 -\Delta U&=H-cU,\qquad -\Delta H=U^{p}+d^{2}U-cH.
\end{align*}
For $s>0$ and $t\in\R$, define
$$
 F(s,t)=\frac{t^{2}}{2}-cst+\frac{s^{p+1}}{p+1}+\frac{d^{2}s^{2}}{2}.
$$
Evaluating $F$ and its derivatives at $(U,H)$, we have
$$
 (r^{N-1}U')'=-r^{N-1}F_{t}
 \quad\text{and}\quad
 (r^{N-1}H')'=-r^{N-1}F_{s} .
$$
In the Pohozaev identity we choose the weights to cancel $U'H'$ and $U^{p+1}$ simultaneously. 
This requires $\alpha+\sigma=N-2$ and $\alpha(p+1)=N$, so
$$
 \alpha=\frac{N}{p+1},\qquad \sigma=N-2-\alpha,\qquad
 \text{and}\qquad \tau_{p}=4-N+2\alpha>0 .
$$

The local Pohozaev function below is a specialization of the variational
identity of van der Vorst~\cite[Theorem~2.1, (2.3)]{vdVorst}.
For the weights, see also the calculation following (4.19)
in~\cite{vdVorst} and Hulshof and van der Vorst~\cite[(15)--(16)]{HulshofVdV}.
For the Lagrangian $F(U,H)-\nabla U\cdot\nabla H$, the vector field
$x\mapsto x$, and the matrix $\operatorname{diag}(\alpha,\sigma)$,
the corresponding flux is
$$
 x\big(F-\nabla U\cdot\nabla H\big)
 +(x\cdot\nabla U+\alpha U)\nabla H
 +(x\cdot\nabla H+\sigma H)\nabla U .
$$
Multiplying its radial component by $r^{N-1}$ gives
\begin{equation}\label{eq:local-P}
 P(r)=r^{N}(U'H'+F)+r^{N-1}(\alpha UH'+\sigma U'H)
 \qquad\forall r>0 .
\end{equation}
Using $U''+F_{t}=-(N-1)U'/r$ and $H''+F_{s}=-(N-1)H'/r$ gives
\begin{align*}
 \big[r^{N}(U'H'+F)\big]'&=r^{N-1}\big[NF+(2-N)U'H'\big],\\
 (r^{N-1}UH')'&=r^{N-1}(U'H'-UF_{s}),\\
 (r^{N-1}U'H)'&=r^{N-1}(U'H'-HF_{t}).
\end{align*}
Combining these identities, we find
$$
 \begin{aligned}
 \frac{P'}{r^{N-1}}
 &= (2-N+\alpha+\sigma)U'H'+NF-\alpha UF_{s}-\sigma HF_{t}\\
 &=\left(\frac{N}{2}-\sigma\right)H^{2}-c(N-\alpha-\sigma)UH\\
 &\quad+\left(\frac{N}{p+1}-\alpha\right)U^{p+1}
    +\left(\frac{N}{2}-\alpha\right)d^{2}U^{2} .
 \end{aligned}
$$
The coefficients of $U'H'$ and $U^{p+1}$ vanish.
Since $H=zU$, $\frac{N}{2}-\sigma=\frac{\tau_{p}}{2}$, and
$\frac{N}{2}-\alpha=2-\frac{\tau_{p}}{2}$, this reduces to
\begin{equation}\label{eq:local-P-sign}
 \frac{P'(r)}{r^{N-1}U(r)^{2}}=q(z(r)),\qquad
 q(s)=\frac{\tau_{p}}{2}s^{2}-2cs+\left(2-\frac{\tau_{p}}{2}\right)d^{2} .
\end{equation}

\smallskip\noindent\emph{Step 2. Positivity of the remainder.}
The combination that will occur in the flux equation is
$$
 \mathcal{R}_{U}=2P-\tau_{p} Mz',\qquad Mz'=r^{N-1}(UH'-HU').
$$
In~\eqref{eq:local-P} we have $F=O(1)$ and $U',H'=O(r)$ at zero.
At infinity $U,U',H,H'=O(e^{-\eta r})$ for $0<\eta<\sqrt{a_{0}}$ by~\eqref{eq:power-decay-assumption}. 
Since $p+1>2$,
$$
 \begin{alignedat}{2}
 P(r),Mz'(r)&=O(r^{N}) &&\quad(r\downarrow0),\\
 |P(r)|+r|Mz'(r)|&=O(r^{N}e^{-2\eta r}) &&\quad(r\to\infty).
 \end{alignedat}
$$
In particular $P$ and $\mathcal{R}_{U}$ vanish at both ends.
We claim that $P'$ changes sign exactly once.
The leading coefficient of $q$ is positive and
$$
 q(d)=-2a_{0}d<0\quad\text{if }d>0,\qquad
 q(s)=s\left(\frac{\tau_{p}}{2}s-2c\right)\quad\text{if }d=0 .
$$
In either case $q$ has precisely one zero in $(d,\infty)$. 
Since $z>d$ is strictly decreasing, $q(z)$ can change sign only once, from positive to negative. 
It must do so, since
$$
 \int_{0}^{\infty} Mq(z)\dd r=P(\infty)-P(0)=0 .
$$
In particular $q(z(0))>0$. 
The first integral below is positive up to the sign change and the second is positive thereafter. 
Thus
$$
 P(r)=\int_{0}^{r} M(s)q(z(s))\dd s
     =-\int_{r}^{\infty} M(s)q(z(s))\dd s>0\qquad\forall r>0 .
$$
Since $z'<0$, it follows that $\mathcal{R}_{U}>2P$ on $(0,\infty)$.
The coefficient $\tau_{p}$ in $\mathcal{R}_{U}$ also cancels the quadratic term in $z$ upon differentiation. 
Indeed, by the equation for $Mw'$ in Lemma~\ref{nd:lem:flux},
$$
 (Mz')'=M(w^{2}+2dw-U^{p-1})=M(z^{2}-d^{2}-U^{p-1}).
$$
Combining this with~\eqref{eq:local-P-sign} gives
\begin{equation}\label{pi:eq:R-derivative}
 \begin{aligned}
 \mathcal{R}_{U}'
 &=2Mq(z)-\tau_{p} M(z^{2}-d^{2}-U^{p-1})\\
 &=\tau_{p} n-4M(cz-d^{2}).
 \end{aligned}
\end{equation}
The cumulative integrals in the first version of Cassani and
Romani~\cite{CassaniRomani} motivated our study of dilations.
For $a_{0}=b_{0}=1$ we have $z=V/U$, so integrating
\eqref{pi:eq:R-derivative} from zero gives
$$
 \mathcal{R}_{U}(r)=\int_{0}^{r}\big(\tau_{p} U(s)^{p+1}-4U(s)V(s)\big)\,s^{N-1}\dd s>0
 \qquad\forall r>0 .
$$

\smallskip\noindent\emph{Step 3. Equations in the logarithmic radius.}
Use $t=\log r$ and a dot for $\partial_{t}=r\partial_{r}$. 
Since $\dot{U}=-XU$ and $-\Delta U=(z-c)U$,
$$
 \ddot{U}=(X^{2}-\dot{X})U=r^{2}\Delta U-(N-2)\dot{U}
        =\big((N-2)X-r^{2}(z-c)\big)U .
$$
For the second component,
$$
 (Mz')'=\big(r^{N-2}U^{2}\dot{z}\big)'
 =r^{N-3}U^{2}\big(\ddot{z}+(N-2-2X)\dot{z}\big).
$$
Equating the two expressions for $\ddot{U}$, differentiating once, and using the equation for $Mz'$ from Step~2, we obtain
\begin{equation}\label{eq:DX-system}
 \begin{aligned}
 \dot{X}&=X^{2}+X-\frac{r^{2}U''}{U}=X(X-N+2)+r^{2}(z-c),\\
 \ddot{X}&=(2X-N+2)\dot{X}+r^{2}(2(z-c)+\dot{z}),\\
 \ddot{z}&=(2X-N+2)\dot{z}+r^{2}(z^{2}-d^{2}-U^{p-1}).
 \end{aligned}
\end{equation}

\smallskip\noindent\emph{Step 4. Strict increase from the flux equation.}
For the flux and the centered primitive, respectively, we use the two differential expressions
\begin{equation}\label{pi:eq:BC}
 \mathscr{B} f=-M\left(\frac{f'}{M}\right)'+2zf,\qquad
 \mathscr{C} v=-\left(\frac{v'}{n}\right)' .
\end{equation}
For $f\in C_{c}^{\infty}(0,\infty)$ integration by parts gives
$$
 \int_{0}^{\infty}\frac{f\mathscr{B} f}{M}\dd r
 =\int_{0}^{\infty}\frac{(f')^{2}+2zf^{2}}{M}\dd r=:\mathfrak{e}(f).
$$
With $Z_{X}=MX'$ and $W=\mathcal{D}_{X}$ as above, recall that
\begin{equation}\label{pi:eq:zflux}
 (Mz')'=M(z^{2}-d^{2}-U^{p-1}).
\end{equation}
By~\eqref{eq:DX-system},
$$
 \frac{Z_{X}'}{M}
 =\frac{\ddot{X}+(N-2-2X)\dot{X}}{r^{2}}=2(z-c)+rz'.
$$
Consequently,
$$
 \frac{\mathscr{B} Z_{X}}{M}=2zX'-3z'-rz''.
$$
To compare this expression with $P$, substitute $H=zU$ and $U'/U=-X/r$ in~\eqref{eq:local-P}.
$$
 \frac{P}{M}=\frac{zX(X-N+2)}{r}+(\alpha-X)z'
    +r\bigg(\frac{z^{2}}{2}-cz+\frac{U^{p-1}}{p+1}+\frac{d^{2}}{2}\bigg).
$$
Now~\eqref{pi:eq:zflux} and~\eqref{eq:DX-system} give, respectively,
$$
 rz''=r(z^{2}-d^{2}-U^{p-1})-(N-1-2X)z',\qquad
 \frac{X(X-N+2)}{r}=X'-r(z-c).
$$
In particular,
\begin{align*}
 \frac{\mathscr{B} Z_{X}}{M}&=2zX'+(N-4-2X)z'+r(U^{p-1}+d^{2}-z^{2}),\\
 \frac{P}{M}&=zX'+(\alpha-X)z'
                   +r\bigg(\frac{d^{2}-z^{2}}{2}+\frac{U^{p-1}}{p+1}\bigg).
\end{align*}
Subtracting twice the second line from the first cancels both $zX'$ and the quadratic term in $z$. 
Since $N-4-2\alpha=-\tau_{p}$, we obtain
$$
 \frac{\mathscr{B} Z_{X}-2P}{M}=-\tau_{p} z'+(p-1)\frac{rU^{p-1}}{p+1}.
$$
To identify the last term, observe that $rn'=(N-1-(p+1)X)n$.
Since $rn$ vanishes at both ends by~\eqref{eq:power-decay-assumption},
$$
 \left(\frac{rn}{p+1}\right)'=n(\alpha-X)
 \quad\Longrightarrow\quad
 \overline{X}=\alpha,\qquad W=\mathcal{D}_{X}=\frac{rn}{p+1}.
$$
This proves the flux identity
\begin{equation}\label{pi:eq:key}
 \begin{aligned}
 \mathscr{B} Z_{X}&=(p-1)W+\mathcal{R}_{U},\\
 W&=\frac{rn}{p+1},\qquad \mathcal{R}_{U}=2P-\tau_{p} Mz'>0 .
 \end{aligned}
\end{equation}
The source is strictly positive. To check the boundary values
without dividing by $U$ at infinity, write
$$
 Z_{X}=r^{N-1}\big[-UU'-rUU''+r(U')^{2}\big]\longrightarrow0
 \quad\text{at both endpoints}.
$$
If $Z_{X}$ took a nonpositive value, it would have a nonpositive
minimum at some $r_{0}>0$. Since $Z_{X}'(r_{0})=0$, $Z_{X}''(r_{0})\ge0$
and $z(r_{0})>0$, we would have
$$
 0<\mathscr{B} Z_{X}(r_{0})=-Z_{X}''(r_{0})+2z(r_{0})Z_{X}(r_{0})\le0 .
$$
Thus $X'=Z_{X}/M>0$ on $(0,\infty)$.

\smallskip\noindent\emph{Step 5. Behavior at the endpoints.}
Since $(w-a_{0})U=V-a_{0}U$ decays exponentially, integrating
$-\Delta U=(w-a_{0})U$ gives
$$
 \int_{0}^{\infty} (w-a_{0})U\,r^{N-1}\dd r=-[r^{N-1}U']_{0}^{\infty}=0 .
$$
Thus $w-a_{0}$ takes both signs. Since $w'<0$, it changes sign
exactly once, from positive to negative. In particular $w(0)>a_{0}$.
At the origin smoothness and evenness give
$$
 U(r)=U(0)+\tfrac{1}{2} U''(0)r^{2}+O(r^{4}),\qquad
 U'(r)=U''(0)r+O(r^{3}).
$$
Using $\Delta U(0)=NU''(0)$ and the smooth even extension of $X$,
we obtain
\begin{equation}\label{eq:X-zero}
 \begin{aligned}
 NU''(0)&=-(w(0)-a_{0})U(0),\\
 X(r)&=\frac{w(0)-a_{0}}{N}r^{2}+O(r^{4}),\\
 \dot{X}(r)&=\frac{2(w(0)-a_{0})}{N}r^{2}+O(r^{4})
 \qquad\text{as }r\downarrow0.
 \end{aligned}
\end{equation}
At infinity, a bound $X\le C$ on $[R,\infty)$ would give
$$
 \log\frac{U(r)}{U(R)}
 =-\int_{R}^{r}\frac{X(s)}{s}\dd s\ge-C\log\frac{r}{R},
 \qquad U(r)\ge U(R)\left(\frac{R}{r}\right)^{C}
 \quad\forall r\ge R,
$$
contrary to~\eqref{eq:power-decay-assumption}. Thus $X$ is unbounded
and, by Step~4, increases to infinity.

\smallskip\noindent\emph{Step 6. A uniform lower bound for the remainder.}
By~\eqref{pi:eq:key} it remains to prove
\begin{equation}\label{pi:eq:eps}
 \varepsilon_{U}=\inf_{r>0}\frac{\mathcal{R}_{U}(r)}{W(r)}>0,\qquad
 \lim_{r\to\infty}\frac{\mathcal{R}_{U}(r)}{W(r)}=\infty .
\end{equation}
Since $P'=Mq(z)$ and $W=rn/(p+1)$, Step~2 gives
$$
 \frac{P(r)}{r^{N}}\longrightarrow\frac{U(0)^{2}q(z(0))}{N},\qquad
 \frac{P(r)}{W(r)}\longrightarrow\frac{(p+1)q(z(0))}{N U(0)^{p-1}}>0
 \quad(r\downarrow0).
$$
Fix $R$ beyond the sign change of $q(z)$. With the continuous
extension at zero if $d=0$,
$$
 C:=\min_{d\le s\le z(R)}\frac{-q(s)}{s}>0,\qquad
 \lim_{s\downarrow0}\frac{-q(s)}{s}=2c\quad\text{if }d=0 .
$$
Indeed, $q<0$ on $(d,z(R)]$. Since $d<z(s)\le z(R)$ for $s\ge R$ and
$Mz=r^{N-1}UH$, we obtain for $r\ge R$
$$
 P(r)=-\int_{r}^{\infty} M(s)q(z(s))\dd s
 \ge C\int_{r}^{r+1}s^{N-1}U(s)H(s)\dd s .
$$
Choose $0<\lambda_{-}<\sqrt{a_{0}}<\lambda_{+}$ so close to $\sqrt{a_{0}}$
that $2\lambda_{+}<(p+1)\lambda_{-}$. 
On increasing $R$ if necessary (this does not decrease $C$, since $z'<0$),
$$
 (-\Delta+a_{0}) e^{-\lambda_{+}r}
 =\left(a_{0}-\lambda_{+}^{2}+\frac{(N-1)\lambda_{+}}{r}\right)e^{-\lambda_{+}r}<0 .
$$
On $[R,\infty)$ each positive decaying radial supersolution $v$ of
$(-\Delta+a_{0}) v\ge0$ satisfies
$$
 v(r)\ge v(R)e^{-\lambda_{+}(r-R)} .
$$
Indeed, the difference vanishes at both ends and cannot have
a negative minimum. This bounds both $U$ and $H$ from below since
$$
 (-\Delta+a_{0}) U=V>0,\qquad
 \begin{cases}
 H\ge dU &\text{if }d>0,\\
 (-\Delta+a_{0}) H=U^{p}>0 &\text{if }d=0.
 \end{cases}
$$
Applying these bounds on $[r,r+1]$ and using
\eqref{eq:power-decay-assumption} with $\eta=\lambda_{-}$ for $W$,
we obtain, for some $C_{1},C_{2}>0$ and all large $r$,
$$
 P(r)\ge C_{1}r^{N-1}e^{-2\lambda_{+} r},\qquad
 W(r)\le C_{2}r^{N}e^{-(p+1)\lambda_{-}r} .
$$
Consequently
\begin{equation}\label{eq:remainder-tail}
 \frac{\mathcal{R}_{U}(r)}{W(r)}\ge\frac{2P(r)}{W(r)}
 \ge\frac{2C_{1}}{C_{2}r}e^{((p+1)\lambda_{-}-2\lambda_{+})r}
 \longrightarrow\infty .
\end{equation}
Since $\mathcal{R}_{U}>2P$, the limit at the origin gives
$\liminf_{r\downarrow0}\mathcal{R}_{U}(r)/W(r)>0$. The quotient has a
positive minimum on every compact subinterval of $(0,\infty)$,
which together with~\eqref{eq:remainder-tail} proves~\eqref{pi:eq:eps}.

The geometric conclusions now follow from $X'>0$ and
\begin{align*}
 \frac{\dd}{\dd t}\log U(e^{t})&=-X(e^{t})
 \quad\text{and}\quad
 \frac{\dd^{2}}{\dd t^{2}}\log U(e^{t})=-e^{t}X'(e^{t})<0\quad\forall t\in\R,\\
 \frac{\dd}{\dd r}\log\frac{U(\lambda r)}{U(r)}
 &=\frac{X(r)-X(\lambda r)}{r}<0
 \quad\forall r>0,\quad\forall\lambda>1 .\qedhere
\end{align*}
\end{proof}

\subsection{Two Picone identities on the constrained space}\label{sec:picone}
We now use the positive source in~\eqref{pi:eq:key} to estimate
the constrained Rayleigh quotient. For a variation $\phi=Uh$,
the difference of the two forms below depends only on $Mh'$,
whereas the constraint is encoded by $\mathcal{D}_{h}$. We first
allow these two quantities to vary independently. Minimization
in the second variable will recover the centered primitive.

As in Section~\ref{pa:sec:angular}, we omit the area of the unit
sphere in radial integrals. For $\phi\in H^{2}_{\rm rad}(\R^{N})$ set
$$
 \begin{aligned}
 Q_{\mathcal{A}}(\phi)&=\int_{0}^{\infty}
 \big((\Delta\phi)^{2}+2c(\phi')^{2}+a_{0}b_{0}\phi^{2}\big)\,r^{N-1}\dd r,\\
 J_{U}(\phi)&=\int_{0}^{\infty} U^{p-1}\phi^{2}\,r^{N-1}\dd r .
 \end{aligned}
$$
Denote the polarization of $Q_{\mathcal{A}}$ by
$Q_{\mathcal{A}}(\cdot,\cdot)$. Returning to the original variables gives
$$
 \begin{aligned}
 Q(\phi)&=\gamma|\mathbb{S}^{N-1}|Q_{\mathcal{A}}(\phi),\\
 \int_{\R^{N}}u^{p-1}\phi^{2}\dd x&=\gamma|\mathbb{S}^{N-1}|J_{U}(\phi).
 \end{aligned}
$$
Thus the constrained quotient has the same value in both
normalizations. We write
\begin{equation}\label{pi:eq:Lambda}
 \begin{aligned}
 \mathscr{E}_{\rm rad}&=\left\{\phi\in H^{2}_{\mathrm{rad}}(\R^{N}):
          \int_{0}^{\infty} U^{p}\phi\,r^{N-1}\dd r=0\right\},\\
 \Lambda&=\inf_{\phi\in\mathscr{E}_{\rm rad}\setminus\{0\}}
          \frac{Q_{\mathcal{A}}(\phi)}{J_{U}(\phi)} .
 \end{aligned}
\end{equation}
\smallskip\noindent\emph{Compactness and attainment.}
The embedding $H^{2}_{\rm rad}(\R^{N})\hookrightarrow L^{2}(U^{p-1}\,r^{N-1}\dd r)$
is compact. Indeed, if $\phi_{j}\rightharpoonup\phi$ in
$H^{2}_{\rm rad}(\R^{N})$, local Rellich compactness and the estimate
$$
 \sup_{j\ge1}\int_{R}^{\infty} U^{p-1}(\phi_{j}-\phi)^{2}\,r^{N-1}\dd r
 \le C\sup_{r\ge R}U(r)^{p-1}\to0\qquad\text{as }R\to\infty
$$
give $J_{U}(\phi_{j}-\phi)\to0$. Normalize a minimizing sequence by
$J_{U}(\phi_{j})=1$. Coercivity gives a weakly convergent subsequence
in the closed subspace $\mathscr{E}_{\rm rad}$. Its limit $\phi$
satisfies
$$
 J_{U}(\phi)=1,\qquad
 \Lambda\le Q_{\mathcal{A}}(\phi)\le\liminf_{j} Q_{\mathcal{A}}(\phi_{j})=\Lambda .
$$

\smallskip\noindent\emph{The energy in terms of the flux.}
For any $\phi=Uh\in H^{2}_{\rm rad}(\R^{N})$,
$$
 \int_{0}^{\infty} h^{2}\dd\mu=J_{U}(\phi)<\infty
 \quad\text{and}\quad
 \int_{0}^{\infty} h\dd\mu=\int_{0}^{\infty} U^{p}\phi\,r^{N-1}\dd r .
$$
Thus $\phi\in\mathscr{E}_{\rm rad}$ precisely when $\overline{h}=0$.
Write
$$
 f=Mh',\qquad v=\mathcal{D}_{h},\qquad
 v'=n(\overline{h}-h).
$$
First take $\phi\in C_{c}^{\infty}(\R^{N})$ radial. By the product rule,
$$
 \begin{aligned}
 (-\Delta+c)(Uh)&=Hh-U\left(h''+\left(\frac{N-1}{r}+2\frac{U'}{U}\right)h'\right)\\
 &=U\left(zh-\frac{f'}{M}\right).
 \end{aligned}
$$
Since $\mathcal{A}=(-\Delta+c)^{2}-d^{2}$, integration by parts gives
$$
 \begin{aligned}
 Q_{\mathcal{A}}(Uh)-J_{U}(Uh)
 &=\int_{0}^{\infty}\Big(\big((-\Delta+c)\phi\big)^{2}-(d^{2}+U^{p-1})\phi^{2}\Big)\,r^{N-1}\dd r\\
 &=\int_{0}^{\infty} M\bigg[\left(zh-\frac{f'}{M}\right)^{2}-(d^{2}+U^{p-1})h^{2}\bigg]\dd r .
 \end{aligned}
$$
The next formula is the radial form of the Picone identity for the biharmonic operator due to Dunninger~\cite{Dunninger} (see also~\cite[(1.1)]{Jaros}), with the contribution of $-2c\Delta$ included. 
On expanding the square, the equation for the flux~\eqref{pi:eq:zflux} gives
\begin{equation}\label{pi:eq:form}
 \begin{aligned}
 Q_{\mathcal{A}}(Uh)-J_{U}(Uh)
 &=\int_{0}^{\infty}\bigg(\frac{(f')^{2}}{M}-2zhf'+(Mz')'h^{2}\bigg)\dd r\\
 &=\int_{0}^{\infty}\frac{(f')^{2}+2zf^{2}}{M}\dd r=\mathfrak{e}(f).
 \end{aligned}
\end{equation}
Here $(Mz')'=M(z^{2}-d^{2}-U^{p-1})$ accounts for the coefficient of $h^{2}$.
The cancellation in the second line follows from
$$
 \begin{aligned}
 -2\int_{0}^{\infty} zhf'\dd r&=2\int_{0}^{\infty} z'hf\dd r+2\int_{0}^{\infty} \frac{zf^{2}}{M}\dd r,\\
 \int_{0}^{\infty} (Mz')'h^{2}\dd r&=-2\int_{0}^{\infty} z'hf\dd r .
 \end{aligned}
$$
Indeed, $z,h$ are bounded near zero and $f,Mz'=O(r^{N})$, so both boundary terms vanish there.

For a general radial $\phi=Uh\in H^{2}(\R^{N})$, choose radial $\phi_{j}=Uh_{j}\in C_{c}^{\infty}(\R^{N})$ converging to $\phi$ in $H^{2}(\R^{N})$.
Put $f_{j}=Mh_{j}'$.
Applying~\eqref{pi:eq:form} to differences gives
$$
 \mathfrak{e}(f_{i}-f_{j})
 =Q_{\mathcal{A}}(\phi_{i}-\phi_{j})-J_{U}(\phi_{i}-\phi_{j})\longrightarrow0 .
$$
Thus the pairs
$$
 \bigg(\frac{f_{j}'}{\sqrt{M}},\sqrt{\frac{2z}{M}}f_{j}\bigg)
 \quad\text{are Cauchy in }L^{2}((0,\infty),\dd r)^{2} .
$$
On each interval $(r,s)$ with $0<r<s<\infty$, $U$ is bounded away from zero and the radial measure is equivalent to Lebesgue measure. 
Consequently,
$$
 h_{j}\to h\ \text{in }H^{2}(r,s)\quad\text{and}\quad
 f_{j}\to f=Mh'\ \text{in }H^{1}(r,s).
$$
This identifies both global $L^{2}$ limits. 
Taking squared norms proves~\eqref{pi:eq:form} on the full radial form domain.

For later use, let $k$ be smooth, constant near zero, and zero for large radii. 
Then $Uk\in C_{c}^{\infty}(\R^{N})$ and $Mk'\in C_{c}^{\infty}(0,\infty)$, even if $k(0)\ne0$.
Polarizing~\eqref{pi:eq:form} gives
$$
 \begin{aligned}
 Q_{\mathcal{A}}(Uh,Uk)-\int_{0}^{\infty} nhk\dd r
 &=\int_{0}^{\infty} \left(\frac{f'(Mk')'}{M}+2zfk'\right)\dd r\\
 &=\langle\mathscr{B} f,k'\rangle .
 \end{aligned}
$$
The last pairing is distributional. 
In particular, if $\mathcal{A}(Uh)=U^{p}G$ weakly with $U^{p}G\in L^{2}_{\rm loc}(\R^{N})$, taking $k\in C_{c}^{\infty}(0,\infty)$ gives in $\mathcal{D}'(0,\infty)$
\begin{equation}\label{pi:eq:polar}
 -(\mathscr{B}(Mh'))'=r^{N-1}U\mathcal{A}(Uh)-nh=n(G-h).
\end{equation}
The first equality holds pointwise wherever $Uh$ is smooth at positive radii.

\smallskip\noindent\emph{The two weighted spaces.}
For the comparison we need only that $M,n$ be smooth positive integrable weights on $(0,\infty)$ and that $z$ be continuous and positive there. 
We retain the expressions $\mathscr{B},\mathscr{C}$ in~\eqref{pi:eq:BC} and treat $f,v$ as independent variables.
Let $\mathscr{V},\mathscr{W}$ be the completions of $C_{c}^{\infty}(0,\infty)$ for the respective squared norms
$$
 \mathfrak{e}(f)=\int_{0}^{\infty}\frac{(f')^{2}+2zf^{2}}{M}\dd r
 \quad\text{and}\quad
 \mathfrak{c}(v)=\int_{0}^{\infty}\frac{(v')^{2}}{n}\dd r.
$$
Both completions embed into $C_{0}(0,\infty)$ and
$H^{1}_{\rm loc}(0,\infty)$. In fact, integrating a test function
$q$ from either end and applying Cauchy--Schwarz with weight
$\nu=M$ or $n$ gives
$$
 |q(r)|^{2}\le\bigg(\int_{0}^{\infty}\frac{(q')^{2}}{\nu}\dd s\bigg)
 \min\left\{\int_{0}^{r}\nu(s)\dd s,\int_{r}^{\infty}\nu(s)\dd s\right\}
 \quad\forall r>0.
$$
On compact subintervals the weights are bounded above and away from zero. 
Local $H^{1}$ convergence therefore identifies the limits of the weighted derivatives and the integral norms on the completions.

\smallskip\noindent\emph{Weighted comparison principle.}
Suppose $Z,D\in C^{2}(0,\infty)$ are positive and satisfy, for some $\lambda>0$,
$$
 \mathscr{B} Z=\lambda D+R_{\lambda},\qquad
 R_{\lambda}\ge0,\qquad \mathscr{C} D=\frac{Z}{M} .
$$
We impose no boundary conditions on $Z,D$. 
For all $f\in\mathscr{V}$ and $v\in\mathscr{W}$ we have
\begin{equation}\label{pi:eq:P1}
 \mathfrak{e}(f)
 =\int_{0}^{\infty}\frac{Z^{2}}{M}\bigg|\left(\frac{f}{Z}\right)'\bigg|^{2}\dd r
   +\int_{0}^{\infty}\frac{\mathscr{B} Z}{MZ}f^{2}\dd r
\end{equation}
and
\begin{equation}\label{pi:eq:P2}
 \mathfrak{c}(v)
 =\int_{0}^{\infty}\frac{D^{2}}{n}\left|\left(\frac{v}{D}\right)'\right|^{2}\dd r
   +\int_{0}^{\infty}\frac{Z}{MD}v^{2}\dd r .
\end{equation}
In particular,
$$
 \mathfrak{e}(f)+\lambda\mathfrak{c}(v)\ge 2\lambda\int_{0}^{\infty}\frac{fv}{M}\dd r.
$$
Equality holds precisely when $f=tZ$, $v=tD$ and $tR_{\lambda}=0$ for some $t\in\R$.

\smallskip\noindent\emph{Proof of the comparison.}
For $f,v\in C_{c}^{\infty}(0,\infty)$ use
$$
 (f')^{2}=Z^{2}\bigg|\left(\frac{f}{Z}\right)'\bigg|^{2}
        +Z'\bigg(\frac{f^{2}}{Z}\bigg)'
$$
and the same identity with $(v,D)$ in place of $(f,Z)$. 
Divide by $M$ and $n$, respectively, and integrate by parts. By~\eqref{pi:eq:BC},
\begin{align*}
 \int_{0}^{\infty}\frac{Z'}{M}\bigg(\frac{f^{2}}{Z}\bigg)'\dd r
 &=\int_{0}^{\infty}\frac{\mathscr{B} Z-2zZ}{MZ}f^{2}\dd r,\\
 \int_{0}^{\infty}\frac{D'}{n}\bigg(\frac{v^{2}}{D}\bigg)'\dd r
 &=\int_{0}^{\infty}\frac{\mathscr{C} D}{D} v^{2}\dd r .
\end{align*}
Adding back the potential term $\int_{0}^{\infty} 2zf^{2}/M\dd r$ in the first identity yields~\eqref{pi:eq:P1}. 
The second gives \eqref{pi:eq:P2} since $\mathscr{C} D=Z/M$.

The full coefficients satisfy
$$
 \frac{\mathscr{B} Z}{MZ}=\lambda\frac{D}{MZ}+\frac{R_{\lambda}}{MZ}
 \ge\lambda\frac{D}{MZ}>0
 \quad\text{and}\quad
 \frac{\mathscr{C} D}{D}=\frac{Z}{MD}>0 .
$$
Thus each right-hand side in~\eqref{pi:eq:P1}--\eqref{pi:eq:P2} is a sum of squared $L^{2}(0,\infty)$ norms of linear expressions.
Applying the identities to differences of approximants makes each expression Cauchy in $L^{2}(0,\infty)$. 
Local $H^{1}$ convergence identifies the limits, proving both identities on the completions.
In particular,
$$
 \int_{0}^{\infty}\frac{|fv|}{M}\dd r
 \le\bigg(\int_{0}^{\infty}\frac{D f^{2}}{MZ}\dd r\bigg)^{1/2}
     \bigg(\int_{0}^{\infty}\frac{Z v^{2}}{MD}\dd r\bigg)^{1/2}
 \le\bigg(\frac{\mathfrak{e}(f)\mathfrak{c}(v)}{\lambda}\bigg)^{1/2}.
$$
The coupling is therefore continuous. 
As in Allegretto~\cite[(3)]{Allegretto86}, a third square appears when we combine the two identities using
$$
 \frac{\mathscr{B} Z}{MZ}f^{2}+\lambda\frac{Z}{MD}v^{2}-2\lambda\frac{fv}{M}
 =\lambda\frac{ZD}{M}\left(\frac{f}{Z}-\frac{v}{D}\right)^{2}
  +\frac{R_{\lambda}}{MZ}f^{2} .
$$

Equality forces $(f/Z)'=(v/D)'=0$ weakly on $(0,\infty)$.
The third square makes the two constants equal, and the remainder gives $tR_{\lambda}=0$. 
The converse is immediate.

\smallskip\noindent\emph{Application to radial variations.}
For the profile weights and $f=Mh'$, the coupled form is minimized in its second variable at $v=\mathcal{D}_{h}$. 
We construct the comparison pair from an increasing function $F$ in the same way.
\begin{proposition}[Radial remainder identity]\label{pi:pr:picone}
Let $F\in C^{3}(0,\infty)\cap L^{2}(\mu)$ satisfy $F'>0$. Set
$$
 Z=MF',\qquad D=\mathcal{D}_{F},\qquad
 R_{\lambda}=\mathscr{B} Z-\lambda D .
$$
For $\phi=Uh\in\mathscr{E}_{\rm rad}$ write $f=Mh'$ and $v=\mathcal{D}_{h}$. 
If $\lambda>0$ and $R_{\lambda}\ge0$ on $(0,\infty)$, then
\begin{equation}\label{pi:eq:four}
 \begin{aligned}
 Q_{\mathcal{A}}(\phi)-(1+\lambda)J_{U}(\phi)
 &=\int_{0}^{\infty}\frac{Z^{2}}{M}\bigg|\left(\frac{f}{Z}\right)'\bigg|^{2}\dd r
   +\lambda\int_{0}^{\infty}\frac{D^{2}}{n}\left|\left(\frac{v}{D}\right)'\right|^{2}\dd r\\
 &\quad+\lambda\int_{0}^{\infty}\frac{ZD}{M}\left(\frac{f}{Z}-\frac{v}{D}\right)^{2}\dd r
   +\int_{0}^{\infty}\frac{R_{\lambda}}{MZ}f^{2}\dd r .
 \end{aligned}
\end{equation}
Hence $\Lambda\ge1+\lambda$. If $R_{\lambda}$ is positive somewhere, then $\Lambda>1+\lambda$.
\end{proposition}
\begin{proof}
Since $\mu$ is finite, $F\in L^{1}(\mu)$. 
Expanding the mean in~\eqref{pi:eq:D} and using antisymmetry on $(0,r)^{2}$, we find
$$
 \begin{aligned}
 D(r)&=\frac{1}{\int_{0}^{\infty} n(t)\dd t}\int_{0}^{r}\!\!\int_{r}^{\infty}
 (F(t)-F(s))n(s)n(t)\dd t\dd s>0,\\
 \mathscr{C} D&=-(\overline{F}-F)'=\frac{Z}{M} .
 \end{aligned}
$$
Indeed $F(t)>F(s)$ for $s<r<t$, and $Z=MF'>0$.

\smallskip\noindent\emph{Admissibility of the flux.}
Choose radial $\phi_{j}=Uh_{j}\in C_{c}^{\infty}(\R^{N})$ converging to $\phi$ in $H^{2}(\R^{N})$. 
No centering of the approximants is needed.
By~\eqref{pi:eq:form},
$$
 f_{j}=Mh_{j}'=O_{j}(r^{N})\quad(r\downarrow0),\qquad
 \mathfrak{e}(f_{j}-f)=Q_{\mathcal{A}}(\phi_{j}-\phi)-J_{U}(\phi_{j}-\phi)\to0 .
$$
Take a smooth cutoff $\chi_{\delta}$ equal to zero on $(0,\delta)$ and one on $(2\delta,\infty)$, with $0\le\chi_{\delta}\le1$ and $|\chi_{\delta}'|\le C/\delta$. 
Since $M(r)\sim U(0)^{2}r^{N-1}$,
$$
 \begin{aligned}
 \mathfrak{e}(f_{j}-\chi_{\delta} f_{j})
 &\le 2\int_{0}^{2\delta}\frac{(f_{j}')^{2}+2zf_{j}^{2}}{M}\dd r
   +\frac{C}{\delta^{2}}\int_{\delta}^{2\delta}\frac{f_{j}^{2}}{M}\dd r\\
 &\le o(1)+\frac{C_{j}}{\delta^{2}}\int_{\delta}^{2\delta}r^{N+1}\dd r
 =o(1)+O_{j}(\delta^{N})\longrightarrow0
 \end{aligned}
$$
as $\delta\downarrow0$ for fixed $j$. Thus $f_{j}\in\mathscr{V}$, and passing to the limit in $j$ gives $f\in\mathscr{V}$.

\smallskip\noindent\emph{The centered primitive.}
Use the mass coordinate
$$
 t=\int_{0}^{r} n(s)\dd s,\qquad m=\int_{0}^{\infty} n\dd s,\qquad
 \frac{\dd v}{\dd t}=\frac{v'}{n}=-h .
$$
The change of variables maps $C_{c}^{\infty}(0,\infty)$ onto $C_{c}^{\infty}(0,m)$ and identifies $\mathscr{W}$ with $H^{1}_{0}(0,m)$ in the derivative norm. 
Since $\overline{h}=0$, the primitive $v$ vanishes at both ends and
$$
 \mathfrak{c}(v)=\int_{0}^{m}\left|\frac{\dd v}{\dd t}\right|^{2}\dd t
 =\int_{0}^{\infty} nh^{2}\dd r=J_{U}(\phi).
$$
Hence $v\in\mathscr{W}$. For any $q\in C_{c}^{\infty}(0,\infty)$,
$$
 \int_{0}^{\infty}\frac{fq}{M}\dd r=-\int_{0}^{\infty} hq'\dd r,\qquad
 \left|\int_{0}^{\infty} hq'\dd r\right|\le J_{U}(\phi)^{1/2}\mathfrak{c}(q)^{1/2}.
$$
By the coupling estimate and this bound, the identity extends to $\mathscr{W}$. Since $v'=-nh$,
$$
 \int_{0}^{\infty}\frac{fq}{M}\dd r=-\int_{0}^{\infty} hq'\dd r
 =\int_{0}^{\infty}\frac{v'q'}{n}\dd r
 \qquad\forall q\in\mathscr{W}.
$$
Completing the square using~\eqref{pi:eq:form} and $\mathfrak{c}(v)=J_{U}(\phi)$ gives
$$
 \begin{aligned}
 &\mathfrak{e}(f)+\lambda\mathfrak{c}(q)-2\lambda\int_{0}^{\infty}\frac{fq}{M}\dd r\\
 &\qquad=Q_{\mathcal{A}}(\phi)-(1+\lambda)J_{U}(\phi)
                +\lambda\mathfrak{c}(q-v).
 \end{aligned}
$$
The unique minimum is attained at $q=v$. At this value, \eqref{pi:eq:P1}, \eqref{pi:eq:P2}, and the third square give \eqref{pi:eq:four}. In particular $\Lambda\ge1+\lambda$.

\smallskip\noindent\emph{Strictness.}
Suppose $R_{\lambda}$ is positive somewhere and $\Lambda=1+\lambda$.
At a minimizer $\phi=Uh$ of~\eqref{pi:eq:Lambda} with $J_{U}(\phi)=1$, the first and last terms in~\eqref{pi:eq:four} vanish.
Since $f/Z\in H^{1}_{\rm loc}(0,\infty)$, for some $t\in\R$ we have
$$
 \left(\frac{f}{Z}\right)'=0,\qquad
 f=tZ,\qquad
 0=\frac{R_{\lambda}}{MZ}f^{2}=t^{2}\frac{R_{\lambda} Z}{M}\quad\text{a.e.}
$$
By continuity $R_{\lambda}>0$ on an interval, forcing $t=0$.
Thus $h$ is constant and $\overline{h}=0$, contrary to $J_{U}(\phi)=1$.
\end{proof}

\smallskip\noindent\emph{The radial gap.}
By Lemma~\ref{lem:log-radius} and~\eqref{eq:X-integrable}, $F=X$
is admissible in Proposition~\ref{pi:pr:picone}. Equations
\eqref{pi:eq:key} and~\eqref{pi:eq:eps} give
$$
 \lambda=p-1+\varepsilon_{U},\qquad
 R_{\lambda}=\mathcal{R}_{U}-\varepsilon_{U} W\ge0 .
$$
By~\eqref{eq:remainder-tail}, $R_{\lambda}>0$ for large $r$. Hence
\begin{equation}\label{pi:eq:gap}
 \Lambda>p+\varepsilon_{U},\qquad
  1-\frac{p}{\Lambda}>\frac{\varepsilon_{U}}{p+\varepsilon_{U}}>0 .
\end{equation}
This gives the radial gap needed for uniqueness at every centered
positive solution. We have used neither minimality of the profile
nor any information on the zeros of a minimizing direction.

\subsection{The extremals and the exact remainder}\label{sec:extremals}
We have proved the gap without knowing the shape of an extremal.
To determine it, we replace $h'$ by $|h'|$. This preserves the
energy $\mathfrak{e}(Mh')$ and increases the variance strictly if
$h'$ changes sign. Related variations appear
in~\cite[Lemma~4.2, (4.6)]{FanLiZhang} and
\cite[Lemma~5.3, Step~4]{ChenWang}. Here we must first show that
the new flux comes from a centered variation in the form domain.

\begin{lemma}[Simplicity and monotonicity]\label{pi:lem:g}
Every minimizer in \eqref{pi:eq:Lambda} is a multiple of $Ug$, where $\overline{g}=0$ and $g'(r)>0$ for $r>0$.
\end{lemma}
\begin{proof}
\emph{The Euler equation.}
Let $Uh$ attain $\Lambda$. Recall that $\Lambda-1>0$.
We first show that
\begin{equation}\label{pi:eq:EL}
 \mathcal{A}(Uh)=\Lambda U^{p} h .
\end{equation}
The multiplier rule gives, for every $\psi\in H^{2}_{\rm rad}(\R^{N})$,
$$
 Q_{\mathcal{A}}(Uh,\psi)=\Lambda\int_{0}^{\infty} U^{p} h\psi\,r^{N-1}\dd r
            +\xi\int_{0}^{\infty} U^{p}\psi\,r^{N-1}\dd r .
$$
Testing with $U$ and using $\mathcal{A}U=U^{p}$ and $\overline{h}=0$,
we find
$$
 \xi\int_{0}^{\infty} n\dd r
 =Q_{\mathcal{A}}(Uh,U)-\Lambda\int_{0}^{\infty} nh\dd r
 =(1-\Lambda)\int_{0}^{\infty} nh\dd r=0 .
$$
Thus $\xi=0$, and spherical averaging gives~\eqref{pi:eq:EL} for
arbitrary tests. Since $U^{p-1}$ is bounded,
$$
 \mathcal{A}(Uh)=\Lambda U^{p-1}(Uh)\in L^{2}(\R^{N})
 \quad\Longrightarrow\quad Uh\in H^{4}(\R^{N}).
$$
Local elliptic regularity and $U>0$ now give smoothness of $h$.

\smallskip\noindent\emph{Energy and variance.}
By~\eqref{pi:eq:form} and Proposition~\ref{pi:pr:picone} the flux map satisfies
$$
 \mathscr{E}_{\rm rad}\longrightarrow\mathscr{V},\quad
 Uh\longmapsto Mh',\qquad
 \mathfrak{e}(Mh')=Q_{\mathcal{A}}(Uh)-J_{U}(Uh).
$$
Its range is closed, since $\Lambda>1$ and
$$
 (1-\Lambda^{-1})Q_{\mathcal{A}}(\phi)
 \le Q_{\mathcal{A}}(\phi)-J_{U}(\phi)\le Q_{\mathcal{A}}(\phi)
 \quad\forall\phi\in\mathscr{E}_{\rm rad}.
$$
For $q\in C_{c}^{\infty}(0,\infty)$, subtract the $\mu$-mean from
$$
 r\longmapsto\int_{0}^{r}\frac{q(s)}{M(s)}\dd s .
$$
The resulting function is constant near each end and has mean zero.
Its product with $U$ therefore belongs to $\mathscr{E}_{\rm rad}$
and has flux $q$. The map is onto by density.

Let $f=Mh'$ and choose $q_{j}\in C_{c}^{\infty}(0,\infty)$ with
$q_{j}\to f$ in $\mathscr{V}$. Interior mollification gives
$|q_{j}|\in\mathscr{V}$. By the Sobolev chain rule and the endpoint
estimate of Section~\ref{sec:picone},
$$
 \mathfrak{e}(|q_{j}|)=\mathfrak{e}(q_{j}),\qquad
 \||q_{j}|-|f|\|_{\infty}^{2}\le\mathfrak{e}(q_{j}-f)\int_{0}^{\infty} M\dd r\longrightarrow0 .
$$
Weak compactness in $\mathscr{V}$ and uniform convergence give
$|f|\in\mathscr{V}$. Since $f'=0$ a.e.\ on $\{f=0\}$,
$$
 \big|(|f|)'\big|=|f'|\quad\text{a.e.},\qquad
 \mathfrak{e}(|f|)=\mathfrak{e}(f).
$$
Choose $Uk\in\mathscr{E}_{\rm rad}$ with $Mk'=|f|$. By minimality,
$$
 (\Lambda-1)\int_{0}^{\infty} nk^{2}\dd r
 \le\mathfrak{e}(|f|)=\mathfrak{e}(f)
 =(\Lambda-1)\int_{0}^{\infty} nh^{2}\dd r .
$$

The reverse inequality follows from $k'=|h'|$. Indeed, for
$m=\mu((0,\infty))$ and any $q\in L^{2}(\mu)$,
$$
 \iint_{r<s}(q(s)-q(r))^{2}\dd\mu(r)\dd\mu(s)
 =m\int_{0}^{\infty} q^{2}\dd\mu-\left(\int_{0}^{\infty} q\dd\mu\right)^{2} .
$$
For $r<s$ write $I_{\pm}(r,s)=\int_{r}^{s}(h')_{\pm}\dd t$, with
$(h')_{\pm}=\max\{\pm h',0\}$. Then
$$
 k(s)-k(r)=I_{+}+I_{-}\quad\text{and}\quad h(s)-h(r)=I_{+}-I_{-} .
$$
Since both functions are centered, we obtain
$$
 \begin{aligned}
 m\int_{0}^{\infty} n(k^{2}-h^{2})\dd r
 &=\iint_{r<s}\big[(k(s)-k(r))^{2}-(h(s)-h(r))^{2}\big]\dd\mu(r)\dd\mu(s)\\
 &=4\iint_{r<s} I_{+}(r,s)I_{-}(r,s)\dd\mu(r)\dd\mu(s)\ge0 .
 \end{aligned}
$$
If $h'$ took both signs, we could choose $r<s$ so that $(r,s)$
contains an interval of each sign. Then $I_{+}I_{-}>0$ on a neighborhood
of $(r,s)$. Since $\mu$ has full support, this would give
$$
 (\Lambda-1)\int_{0}^{\infty} h^{2}\dd\mu
 <(\Lambda-1)\int_{0}^{\infty} k^{2}\dd\mu
 \le\mathfrak{e}(f)=(\Lambda-1)\int_{0}^{\infty} h^{2}\dd\mu .
$$
Changing the sign of $h$ if necessary, we have $h'\ge0$.

\smallskip\noindent\emph{Strict increase and simplicity.}
By~\eqref{pi:eq:polar} and~\eqref{pi:eq:EL}, for $f=Mh'$,
$$
 (\mathscr{B} f)'=-(\Lambda-1)nh=(\Lambda-1)\mathcal{D}_{h}'.
$$
To determine the integration constant, note that $f=O(r^{N})$
at zero and that
$$
 \frac{f'}{M}=h''+(N-1)\frac{h'}{r}+2\frac{U'}{U} h'
$$
extends smoothly and evenly across zero. 
Consequently,
$$
 \mathscr{B} f=-M\left(\frac{f'}{M}\right)'+2zf=O(r^{N})
 \quad\text{as }r\downarrow0,\qquad \mathcal{D}_{h}(0)=0 .
$$
Integrating from zero and using the formula for the centered
primitive in Proposition~\ref{pi:pr:picone}, we obtain for every $r>0$
$$
 \mathscr{B} f(r)=(\Lambda-1)\mathcal{D}_{h}(r)
 =\frac{\Lambda-1}{m}
 \int_{0}^{r}\!\!\int_{r}^{\infty}(h(t)-h(s))n(t)n(s)\dd t\dd s>0 .
$$
Indeed, $h$ is nondecreasing. For each $r>0$ there is a pair
$s<r<t$ with $h(s)<h(t)$, for otherwise $h$ would be constant.
By continuity this strict inequality holds on a rectangle
of positive product measure.

If $f=Mh'\ge0$ vanished at $r_{0}>0$, we would have $f'(r_{0})=0$ and
$f''(r_{0})\ge0$, whence
$$
 0<\mathscr{B} f(r_{0})=-f''(r_{0})+2z(r_{0})f(r_{0})\le0 .
$$
It follows that $h'>0$ on $(0,\infty)$.

Fix one such minimizer $Ug$ with $g'>0$.
Since $\mathscr{B}(Mg')=(\Lambda-1)\mathcal{D}_{g}$, the comparison
with $F=g$ and $\lambda=\Lambda-1$ is exact. For any other
minimizer $Uh$, the first square in~\eqref{pi:eq:four} gives
$$
 0=Q_{\mathcal{A}}(Uh)-\Lambda J_{U}(Uh)
 \ge\int_{0}^{\infty} M(g')^{2}\bigg|\left(\frac{h'}{g'}\right)'\bigg|^{2}\dd r .
$$
Hence, for some $t\in\R$,
\[
 h'=tg'\quad\Longrightarrow\quad
 h-tg=\overline{h}-t\overline{g}=0 .\qedhere
\]
\end{proof}

\smallskip\noindent\emph{The sharp remainder.}
The identity $\mathscr{B}(Mg')=(\Lambda-1)\mathcal{D}_{g}$ eliminates
the last term in~\eqref{pi:eq:four}. For $\phi=Uh\in\mathscr{E}_{\rm rad}$
we take $F=g$, $f=Mh'$ and $v=\mathcal{D}_{h}$. Since $g'>0$ and
$\mathcal{D}_{g}>0$ on $(0,\infty)$, cancellation of $M$ gives
\begin{equation}\label{pi:eq:sharp}
 \begin{aligned}
 Q_{\mathcal{A}}(\phi)-\Lambda J_{U}(\phi)
 &=\int_{0}^{\infty} M(g')^{2}\bigg|\left(\frac{h'}{g'}\right)'\bigg|^{2}\dd r\\
 &\quad+(\Lambda-1)\int_{0}^{\infty}\frac{\mathcal{D}_{g}^{2}}{n}
          \bigg|\bigg(\frac{\mathcal{D}_{h}}{\mathcal{D}_{g}}\bigg)'\bigg|^{2}\dd r\\
 &\quad+(\Lambda-1)\int_{0}^{\infty} g'\mathcal{D}_{g}
              \bigg(\frac{h'}{g'}-\frac{\mathcal{D}_{h}}{\mathcal{D}_{g}}\bigg)^{2}\dd r .
 \end{aligned}
\end{equation}
The first square alone forces $h=tg$ in the equality case, by
centering. Conversely, for $h=tg$ all three squares vanish.

\smallskip\noindent\emph{A formula of Barta type.}
The choices $X$ and $g$ illustrate a general variational principle.
In this version of Barta's formula~\cite{Barta} the denominator
is the centered primitive of the test function. Let
$$
 \mathcal{F}_{*}=\{F\in C^{3}(0,\infty)\cap L^{2}(\mu): F'>0\}.
$$
Then
\begin{equation}\label{pi:eq:barta}
 \Lambda-1=\max_{F\in\mathcal{F}_{*}}
       \inf_{r>0}\frac{\mathscr{B}(MF')(r)}{\mathcal{D}_{F}(r)} .
\end{equation}
The denominator also occurs in the one-dimensional spectral gap
bound of Chen and Wang~\cite[(1.2), (2.4)]{ChenWangGap}.
In the notation of the present paper, with energy
$\int_{0}^{\infty} M(h')^{2}\dd r$ and reference measure $n\dd r$,
their quotient for a centered test function $F$ with $F'>0$
is $MF'/\mathcal{D}_{F}$.
See also Germain and Swan~\cite[Theorem~3.1]{GermainSwan} for the
weighted Poincar\'e formulation. In the fourth-order problem
the numerator becomes $\mathscr{B}(MF')$.

The quotient in~\eqref{pi:eq:barta} is finite for every $r>0$ since $\mathcal{D}_{F}(r)>0$,
but the infimum can be $-\infty$. For example, $F(r)=r^{3}$ belongs
to $\mathcal{F}_{*}$ by~\eqref{eq:power-decay-assumption}. With
$Z=MF'$ and $U'(r)=O(r)$ as $r\downarrow0$,
$$
 \frac{Z'}{M}=3(N+1)r+6r^{2}\frac{U'}{U},\qquad
 \frac{\mathscr{B} Z}{M}=-3(N+1)+O(r^{2}).
$$
Since $\mathcal{D}_{F}(r)\sim\overline{F} U(0)^{p+1}r^{N}/N$, this gives
$$
 \frac{\mathscr{B} Z(r)}{\mathcal{D}_{F}(r)}
 \sim-\frac{3N(N+1)}{\overline{F} U(0)^{p-1}r}\longrightarrow-\infty .
$$
If the infimum is positive, we may take it as $\lambda$ in
Proposition~\ref{pi:pr:picone}, so it is at most $\Lambda-1$.
For nonpositive infima the bound follows from~\eqref{pi:eq:gap}.
The choice $F=g$ attains $\Lambda-1$.

Conversely, let $F$ be any maximizer. Taking $h=g$ and
$\lambda=\Lambda-1$ in~\eqref{pi:eq:four} gives
$$
 0\ge\int_{0}^{\infty} M(F')^{2}\bigg|\left(\frac{g'}{F'}\right)'\bigg|^{2}\dd r
 \quad\Longrightarrow\quad
 F=sg+t\quad\text{for some }s>0,\ t\in\R .
$$
Every such $F$ gives equality since $\mathcal{D}_{F}=s\mathcal{D}_{g}$
and $F'=sg'$.

\subsection{Coercivity and the kernel of the linearization}\label{sec:coercive}

The constraint against $u^{p}$ involves only the spherical average.
Orthogonality to the translations removes the kernel in degree one.
By Proposition~\ref{nd:prop:angular}, the least quotient among the
remaining degrees $\ell\ge2$ is attained in degree two.

\Needspace{12\baselineskip}
  \begin{theorem}[Gap, nondegeneracy and coercivity]\label{nd:thm:radial-gap}
  Assume~\eqref{eq:parameter-range}. Let $u\in H^{2}(\R^{N})$ be a positive solution
  of~\eqref{pa:eq:profile} centered at the origin, and let
  $U=\gamma^{-\frac{1}{p-1}}u$ be the normalized profile
  in~\eqref{pa:eq:factorization}. Let $Ug$ be a minimizer
  as in Lemma~\ref{pi:lem:g} and set $\mu_{0}=1-p/\Lambda$.
  \begin{enumerate}[label=\textup{(\roman*)},leftmargin=*]
  \item On the radial form domain $H^{2}_{\rm rad}(\R^{N})$, the weak
  kernel of $L_{p}$ is trivial and the negative index is one. With the radial form pairing taken with respect
  to $r^{N-1}\dd r$, the optimal bound is
  \begin{equation}\label{eq:radial-coercivity}
   \min_{\substack{\phi\in H^{2}_{\rm rad}(\R^{N})\setminus\{0\}\\
                    \int_{0}^{\infty} U^{p}\phi\,r^{N-1}\dd r=0}}
   \frac{\langle L_{p}\phi,\phi\rangle_{\mathcal{H}}}
        {\|\mathcal{A}^{\frac{1}{2}}\phi\|_{\mathcal{H}}^{2}}
   =\mu_{0}>0 .
  \end{equation}
  The minimizers are precisely the nonzero multiples of $Ug$.
  \item The full kernel is
  \begin{equation}\label{eq:power-kernel-index}
   \ker_{H^{2}(\R^{N})}(L_{p})=\spanop\{\partial_{1}U,\ldots,\partial_{N}U\}
   .
  \end{equation}
  The Morse index of $L_{p}$ is one; that is, the maximal dimension
  of a subspace of $H^{2}(\R^{N})$ on which its quadratic form is negative
  definite is one.
  \item The radial coercivity estimate is
  \begin{equation}\label{eq:radial-coercivity-original}
   \langle L_{+}\phi,\phi\rangle\ge\mu_{0}Q(\phi)
   \quad\forall\phi\in H^{2}_{\rm rad}(\R^{N})
   \text{ with }\int_{\R^{N}}u^{p}\phi\dd x=0 .
  \end{equation}
  There also exists $c_{u}>0$ such that
  \begin{equation}\label{eq:full-coercivity}
   \langle L_{+}\phi,\phi\rangle\ge c_{u}\|\phi\|_{H^{2}(\R^{N})}^{2}
   \qquad\forall\phi\in\mathscr{E} ,
  \end{equation}
  where
  $$
   \mathscr{E}=\left\{\phi\in H^{2}(\R^{N})\ \middle|\,
   \int_{\R^{N}}u^{p}\phi\dd x=0,\ \phi\perp_{L^{2}}\partial_{j} u\ (1\le j\le N)\right\}.
  $$
  With $\mu_{1},\mu_{2}$ from Proposition~\ref{nd:prop:angular}, we have
  \begin{equation}\label{eq:full-optimal-energy}
   \min_{\phi\in\mathscr{E}\setminus\{0\}}
       \frac{\langle L_{+}\phi,\phi\rangle}{Q(\phi)}
    =\min\left\{1-\frac{p}{\Lambda},\mu_{1},\mu_{2}\right\}>0 .
  \end{equation}
  Every minimizer has components only in the degrees among
  $0,1,2$ that attain the minimum on the right.
  \end{enumerate}
  \end{theorem}

\Needspace{5\baselineskip}
\begin{proof}
\emph{Step 1. The radial estimate and its equality case.}

By~\eqref{pi:eq:gap}, $\mu_{0}=1-p/\Lambda>0$. For $\phi\in\mathscr{E}_{\rm rad}$,
$$
 \begin{aligned}
 \langle L_{p}\phi,\phi\rangle_{\mathcal{H}}-\mu_{0} Q_{\mathcal{A}}(\phi)
 &=(1-\mu_{0})Q_{\mathcal{A}}(\phi)-pJ_{U}(\phi)\\
 &=\frac{p}{\Lambda}\big(Q_{\mathcal{A}}(\phi)-\Lambda J_{U}(\phi)\big)\ge0.
 \end{aligned}
$$
By~\eqref{pi:eq:sharp}, $Q_{\mathcal{A}}(\phi)-\Lambda J_{U}(\phi)$
is a sum of three squares and vanishes precisely on $\spanop\{Ug\}$.
This proves~\eqref{eq:radial-coercivity} and its equality case.

\smallskip\noindent\emph{The radial index and kernel.}
To distinguish the negative direction from the direction of
equality, decompose any $\phi\in H^{2}_{\rm rad}(\R^{N})$ as follows.
$$
 t=\frac{\int_{0}^{\infty} U^{p}\phi\,r^{N-1}\dd r}{\int_{0}^{\infty} \dd\mu},
 \qquad
 s=\frac{\int_{0}^{\infty} U^{p}g\phi\,r^{N-1}\dd r}{\int_{0}^{\infty} g^{2}\dd\mu},
 \qquad \rho=\phi-tU-sUg .
$$
Since $\overline{g}=0$, the remainder satisfies
$$
 \int_{0}^{\infty} U^{p}\rho\,r^{N-1}\dd r
 =\int_{0}^{\infty} U^{p}g\rho\,r^{N-1}\dd r=0 .
$$
These orthogonality relations and the equations
$$
 L_{p}U=(1-p)U^{p}\quad\text{and}\quad
 L_{p}(Ug)=(\Lambda-p)U^{p}g
$$
make $U$, $Ug$, and $\rho$ pairwise orthogonal for the bilinear
form of $L_{p}$. Thus
$$
 \begin{aligned}
 \langle L_{p}\phi,\phi\rangle_{\mathcal{H}}
 &=-(p-1)t^{2}\int_{0}^{\infty} \dd\mu
    +(\Lambda-p)s^{2}\int_{0}^{\infty} g^{2}\dd\mu\\
 &\quad+\mu_{0}Q_{\mathcal{A}}(\rho)
    +\frac{p}{\Lambda}\bigl(Q_{\mathcal{A}}(\rho)-\Lambda J_{U}(\rho)\bigr).
 \end{aligned}
$$
The last difference vanishes only for $\rho=0$, by~\eqref{pi:eq:sharp}
and orthogonality to $U^{p}g$. The form is negative on $U$ and positive
on the codimension-one subspace $t=0$, so its radial index is one.

If $\phi$ lies in the radial weak kernel, testing against $U$ gives
$$
 0=\langle \phi,L_{p} U\rangle_{\mathcal{H}}
   =(1-p)\int_{0}^{\infty} U^{p}\phi\,r^{N-1}\dd r .
$$
Consequently
$$
 0=\langle L_{p}\phi,\phi\rangle_{\mathcal{H}}
 \ge\mu_{0} Q_{\mathcal{A}}(\phi)
 \ge\mu_{0} a_{0}b_{0}\|\phi\|_{\mathcal{H}}^{2} ,
$$
so $\phi=0$.

\smallskip\noindent\emph{Step 2. Return to the original variables.}
Since $u=\gamma^{\frac{1}{p-1}}U$ and $L_{+}=\gamma L_{p}$, for
$\phi\in H^{2}_{\rm rad}(\R^{N})$ we have
$$
 \begin{aligned}
 \int_{\R^{N}}u^{p}\phi\dd x
 &=\gamma^{\frac{p}{p-1}}|\mathbb{S}^{N-1}|\int_{0}^{\infty} U^{p}\phi\,r^{N-1}\dd r,\\
 \langle L_{+}\phi,\phi\rangle
 &=\gamma|\mathbb{S}^{N-1}|\langle L_{p}\phi,\phi\rangle_{\mathcal{H}},\\
 Q(\phi)&=\gamma|\mathbb{S}^{N-1}|Q_{\mathcal{A}}(\phi).
 \end{aligned}
$$
Thus both the constraint and the quotient are unchanged. For
$\phi=Uh\in\mathscr{E}_{\rm rad}$, Step~1 gives
\begin{equation}\label{eq:deficit-u}
 \langle L_{+}\phi,\phi\rangle-\mu_{0}Q(\phi)
 =\frac{p\gamma}{\Lambda}|\mathbb{S}^{N-1}|
    \big(Q_{\mathcal{A}}(\phi)-\Lambda J_{U}(\phi)\big).
\end{equation}
Together with~\eqref{pi:eq:sharp}, this proves
\eqref{eq:radial-coercivity-original} and expresses the deficit
as a sum of three weighted squares.

\par\Needspace{7\baselineskip}
\noindent\emph{Step 3. The minimum under the full constraints.}
For $\phi\in H^{2}(\R^{N})$ let $\phi_{0}$ be its spherical average and
$f_{\ell m}$ its spherical harmonic coefficients for $\ell\ge1$.
Since the degree-one harmonics span the restrictions of linear functions to the sphere,
the constraints on $\phi\in\mathscr{E}$ read
$$
 \begin{aligned}
 \int_{\R^{N}}u^{p}\phi_{0}\dd x&=\int_{\R^{N}}u^{p}\phi\dd x=0,\\
 \langle f_{1m},u'\rangle_{\mathcal{H}}
 &=\int_{\R^{N}}\phi(x)u'(|x|)Y_{1m}(x/|x|)\dd x=0
 \quad\forall m\in\{1,\ldots,m_{1}\}.
 \end{aligned}
$$
Conversely, these conditions imply $\phi\in\mathscr{E}$, since
$\partial_{j} u(x)=u'(|x|)x_{j}/|x|$ and the coordinate functions span
the degree-one harmonics. There are no restrictions on the other
coefficients. Set
$$
 \mathcal{E}_{0}=Q(\phi_{0}),\qquad
 \mathcal{E}_{\ell}=\sum_{m=1}^{m_{\ell}}Q_{\ell}[f_{\ell m}]\quad\forall\ell\ge1 .
$$
Let $b_{*}=\min\{\mu_{0},\mu_{1},\mu_{2}\}$. By the orthogonal decomposition
of Section~\ref{pa:sec:angular}, the radial estimate of Step~2 above,
and Proposition~\ref{nd:prop:angular}, we have
$$
 \begin{aligned}
 Q(\phi)&=\sum_{\ell=0}^{\infty} \mathcal{E}_{\ell},\\
 \langle L_{+}\phi,\phi\rangle
 &=\langle L_{+}\phi_{0},\phi_{0}\rangle+
    \sum_{\ell=1}^{\infty}\sum_{m=1}^{m_{\ell}}\big(Q_{\ell}[f_{\ell m}]-J_{+}[f_{\ell m}]\big)\\
 &\ge\mu_{0}\mathcal{E}_{0}+\mu_{1}\mathcal{E}_{1}+\mu_{2}\sum_{\ell=2}^{\infty} \mathcal{E}_{\ell}
 \ge b_{*}Q(\phi).
 \end{aligned}
$$
Conversely, take minimizers $f_{1},f_{2}$ for $\mu_{1},\mu_{2}$ in
Proposition~\ref{nd:prop:angular}. Then
$$
 Ug,\qquad f_{1}Y_{11},\qquad f_{2}Y_{21}
$$
belong to $\mathscr{E}\setminus\{0\}$ and their Rayleigh quotients
in~\eqref{eq:full-optimal-energy} are $\mu_{0}$, $\mu_{1}$ and $\mu_{2}$,
respectively. This proves the claimed minimum.

To include the possibility that several degrees attain $b_{*}$, put
$$
 \begin{aligned}
 d_{0}&=\langle L_{+}\phi_{0},\phi_{0}\rangle-\mu_{0} Q(\phi_{0}),\\
 d_{\ell}&=\sum_{m=1}^{m_{\ell}}
   \big((1-\mu_{\ell})Q_{\ell}[f_{\ell m}]-J_{+}[f_{\ell m}]\big)
   \quad\text{for }\ell=1,2 .
 \end{aligned}
$$
The full deficit is a sum of nonnegative terms,
$$
 \begin{aligned}
 \langle L_{+}\phi,\phi\rangle-b_{*}Q(\phi)
 &=\sum_{\ell=0}^{2}\big[d_{\ell}+(\mu_{\ell}-b_{*})\mathcal{E}_{\ell}\big]\\
 &\quad+\sum_{\ell=3}^{\infty}\sum_{m=1}^{m_{\ell}}
 \big((1-b_{*})Q_{\ell}[f_{\ell m}]-J_{+}[f_{\ell m}]\big).
 \end{aligned}
$$
By Proposition~\ref{nd:prop:angular}\textup{(ii)}, each nonzero
coefficient of degree $\ell>2$ contributes strictly to the last
sum. Thus equality holds precisely when all these coefficients
vanish and
$$
 d_{\ell}=0\quad\text{and}\quad
 (\mu_{\ell}-b_{*})\mathcal{E}_{\ell}=0\qquad\forall\ell\in\{0,1,2\}.
$$
Finally, by~\eqref{eq:weak-inverse},
$$
 \langle L_{+}\phi,\phi\rangle\ge b_{*}Q(\phi)
 \ge c_{Q} b_{*}\|\phi\|_{H^{2}(\R^{N})}^{2}
 \qquad\forall\phi\in\mathscr{E} .
$$
Thus $c_{u}=c_{Q} b_{*}$ is admissible in~\eqref{eq:full-coercivity}.

\par\Needspace{7\baselineskip}
\noindent\emph{Step 4. The kernel and the negative direction.}
We now remove the constraints. For arbitrary $\phi\in H^{2}(\R^{N})$,
let $\phi_{\rm tr}$ be its $L^{2}$-orthogonal projection onto the span of the translation derivatives, and set
$$
 t=\frac{\int_{\R^{N}}u^{p}\phi\dd x}{Q(u)},\qquad
 \psi=\phi-tu-\phi_{\rm tr} .
$$
Both $u$ and $u^{p}$ are orthogonal to the translation derivatives by radial symmetry.
Since $Q(u)=\int_{\R^{N}}u^{p+1}\dd x$, it follows that
$$
 \int_{\R^{N}}u^{p}\psi\dd x=0\quad\text{and}\quad
 \langle\psi,\partial_{j} u\rangle_{L^{2}(\R^{N})}=0
 \quad\forall j\in\{1,\ldots,N\}.
$$
Thus $\psi\in\mathscr{E}$. The profile equation and its derivatives give
$$
 \begin{aligned}
 L_{+}\phi_{\rm tr}&=0,\qquad L_{+}u=(1-p)u^{p},\\
 \langle L_{+}u,\psi\rangle&=(1-p)\int_{\R^{N}}u^{p}\psi\dd x=0 .
 \end{aligned}
$$
Expanding the form on $\phi=tu+\phi_{\rm tr}+\psi$ and applying
Step~3 to $\psi$, we obtain
$$
 \begin{aligned}
 \langle L_{+}\phi,\phi\rangle
 &=-(p-1)t^{2}Q(u)+\langle L_{+}\psi,\psi\rangle\\
 &\ge -(p-1)\frac{\left(\int_{\R^{N}}u^{p}\phi\dd x\right)^{2}}
                       {\int_{\R^{N}}u^{p+1}\dd x}
       +b_{*}Q(\psi).
 \end{aligned}
$$
On the hyperplane $t=0$ the form is nonnegative and vanishes precisely on the span of the translation derivatives. 
Since it is negative on $u$, the index is one. 
If $\phi$ belongs to the weak kernel, testing first against $u$ and then against $\phi$ gives
$$
 0=\langle L_{+}\phi,u\rangle=-(p-1)tQ(u),\qquad
 0=\langle L_{+}\phi,\phi\rangle\ge b_{*}Q(\psi).
$$
Here the first identity gives $t=0$, so the second forces
$\psi=0$. Hence $\phi=\phi_{\rm tr}$. Conversely, each
translation derivative belongs to the kernel, and these derivatives
are independent since $U'<0$ on $(0,\infty)$ and
$$
 \sum_{j=1}^{N} \xi_{j}\partial_{j} U(x)=U'(|x|)\frac{\xi\cdot x}{|x|}
 \qquad\forall x\ne0,\quad\forall \xi\in\R^{N} .
$$
As $L_{+}=\gamma L_{p}$ and $u=\gamma^{\frac{1}{p-1}}U$, this proves~\eqref{eq:power-kernel-index}.

\smallskip\noindent\emph{The negative eigenvalue.}
Since $pU^{p-1}$ is real and bounded, $L_{p}=\mathcal{A}-pU^{p-1}$ is self-adjoint in $L^{2}(\R^{N})$ with operator domain $H^{4}(\R^{N})$ and form domain $H^{2}(\R^{N})$.
By~\eqref{eq:intro-factorization}, the Fourier symbol of $\mathcal{A}$ gives
$$
 \sigma_{\rm ess}(\mathcal{A})=\sigma(\mathcal{A})
 =\{(|\xi|^{2}+a_{0})(|\xi|^{2}+b_{0})\mid \xi\in\R^{N}\}=[a_{0}b_{0},\infty).
$$
Since $(\mathcal{A}+I)^{-1}$ maps $L^{2}(\R^{N})$ boundedly into
$H^{4}(\R^{N})$, local Rellich compactness and
$$
 \|\mathbf{1}_{B_{R}^{c}}pU^{p-1}(\mathcal{A}+I)^{-1}\|_{2\to2}
 \le\frac{p\|U^{p-1}\|_{L^{\infty}(B_{R}^{c})}}{1+a_{0}b_{0}}\to0
 \qquad\text{as }R\to\infty
$$
give relative compactness of multiplication by $pU^{p-1}$. Thus, by Weyl's theorem
and the lower form bound,
$$
 \sigma_{\rm ess}(L_{p})=[a_{0}b_{0},\infty),\qquad L_{p}\ge(a_{0}b_{0}-p\|U\|_{\infty}^{p-1})I .
$$
The negative spectral projection $\mathbf{1}_{(-\infty,0)}(L_{p})$ has
range in the form domain. The form is strictly negative on this
range away from zero and nonnegative on its orthogonal complement.
Thus the projection is injective on every negative subspace $E$ and
$$
 \dim E\le\dim\operatorname{Ran}\mathbf{1}_{(-\infty,0)}(L_{p})\le 1 .
$$
Taking $E=\spanop\{U\}$ gives equality. Since $a_{0}b_{0}>0$, the negative
spectrum consists of a single simple eigenvalue.
\end{proof}

\begin{proof}[Proof of Theorem~\ref{nd:thm:full-range}\,\textup{(ii)--(iii)}]
Center $u$ at the origin. The bounded real potential $pu^{p-1}$ makes $L_{+}$ self-adjoint in $L^{2}(\R^{N})$ with domain $H^{4}(\R^{N})$. 
By Theorem~\ref{nd:thm:radial-gap} and its proof, $L_{+}=\gamma L_{p}$ has one simple negative eigenvalue and
$$
 \ker_{H^{2}(\R^{N})}(L_{+})=\spanop\{\partial_{1}u,\ldots,\partial_{N}u\}.
$$
Since $u\in H^{5}(\R^{N})$, the right-hand side lies in the operator
domain. This proves~\eqref{nd:eq:full-range-kernel} and \textup{(ii)}.

For \textup{(iii)}, the normalization in Section~\ref{sec:picone} gives
$$
 \frac{Q(\phi)}{\int_{\R^{N}}u^{p-1}\phi^{2}\dd x}
 =\frac{Q_{\mathcal{A}}(\phi)}{J_{U}(\phi)}
 \quad\forall\phi\in\mathscr{E}_{\rm rad}\setminus\{0\}.
$$
Hence~\eqref{pi:eq:gap} gives $\Lambda>p$.
Lemma~\ref{pi:lem:g} and identities~\eqref{pi:eq:sharp}
and~\eqref{eq:deficit-u} give~\eqref{eq:intro-optimal-quotient},
its equality case, and the three squares in the deficit.
Finally, \eqref{eq:full-optimal-energy} and~\eqref{eq:weak-inverse}
yield
\[
 \langle L_{+}\phi,\phi\rangle
 \ge\min\left\{1-\frac{p}{\Lambda},\mu_{1},\mu_{2}\right\}Q(\phi)
 \ge c_{u}\|\phi\|_{H^{2}(\R^{N})}^{2}\qquad\forall\phi\in\mathscr{E} .\qedhere
\]
\end{proof}

\section{Global uniqueness and least-action solutions}\label{sec:uniqueness}

Fix the parameters in~\eqref{eq:parameter-range}. We use
\eqref{eq:radial-coercivity-original} at \emph{every} centered
positive solution, before any least-action property is known.
The coercivity constant may depend on the solution.

The key is to use the primitive $\frac{1}{p+1}s|s|^{p}$ on the
whole real line. Its derivative $|s|^{p}$ is nonnegative, so
positivity of the Green kernel forces every nontrivial critical
point to be positive. Monotonicity of the primitive
allows us to join any point of the Nehari manifold to a fixed
positive solution, even if the initial function changes sign.
We shall prove that the basins of attraction of the critical
points form a disjoint open cover of this connected manifold.

\subsection{The signed Nehari manifold}
Write $H^{2}_{\rm rad}$ for the real space $H^{2}_{\rm rad}(\R^{N})$.
We use the inner product
$\langle\cdot,\cdot\rangle_{P}$ induced by $Q$ and the corresponding norm
$\|v\|_{P}=Q(v)^{\frac{1}{2}}$. For $v\in H^{2}_{\rm rad}$ define
\begin{equation}\label{eq:functional}
 \begin{gathered}
  C_{p}(v)=\int_{\R^{N}}v|v|^{p}\dd x,\\
  I_{p}(v)=\frac{1}{2}Q(v)-\frac{1}{p+1}C_{p}(v),
  \quad \text{and}\quad F_{p}(v)=Q(v)-C_{p}(v).
 \end{gathered}
\end{equation}
Since $I_{p}'(v)[v]=F_{p}(v)$, we consider the signed Nehari manifold
\begin{equation}\label{eq:polynomial-nehari}
 \Neh=\{v\in H^{2}_{\rm rad}\setminus\{0\}\mid F_{p}(v)=0\}.
\end{equation}
By~\eqref{eq:weak-inverse}, $|v|^{p}\in H^{-2}(\R^{N})$ for $v\in H^{2}_{\rm rad}$.
As $\mathcal{P}^{-1}$ commutes with rotations, the nonlinear Green
map $\mathcal{G}\colon H^{2}_{\rm rad}\to H^{2}_{\rm rad}$ is well defined by
\begin{equation}\label{eq:nonlinear-green-map}
 \mathcal{G}(v)=\mathcal{P}^{-1}(|v|^{p})\qquad\forall v\in H^{2}_{\rm rad}.
\end{equation}
We write $\nabla_{P}$ for the gradient in the energy inner product
and $\nabla_{\Neh}$ for the gradient of a restriction to $\Neh$
in the induced metric. We reserve $\nabla$ for spatial derivatives.

\Needspace{7\baselineskip}
\begin{proposition}[The signed Nehari manifold]\label{prop:PS}
Assume~\eqref{eq:parameter-range}.
\begin{enumerate}[leftmargin=2em,label=\textup{(\roman*)}]
\item The embedding $H^{2}_{\rm rad}\hookrightarrow L^{p+1}(\R^{N})$ is compact.
Both $I_{p}$ and $F_{p}$ belong to $C^{2}(H^{2}_{\rm rad})$. For every $v,\phi,\psi\in H^{2}_{\rm rad}$,
the first and second derivatives of $I_{p}$ are given by
\begin{equation}\label{eq:signed-derivatives}
 \begin{aligned}
  I_{p}'(v)[\phi]
   &=\langle\mathcal{P}v,\phi\rangle-\int_{\R^{N}}|v|^{p}\phi\dd x,\\
  I_{p}''(v)[\phi,\psi]
   &=\langle\mathcal{P}\phi,\psi\rangle
     -p\int_{\R^{N}}|v|^{p-2}v\phi\psi\dd x,
 \end{aligned}
\end{equation}
where $|v|^{p-2}v$ is taken to be zero wherever $v=0$.
\item The set $\Neh$ is bounded away from zero and closed in $H^{2}_{\rm rad}$.
It is a $C^{2}$ Hilbert submanifold of $H^{2}_{\rm rad}$. On this manifold, the action satisfies
\begin{equation}\label{eq:polynomial-nehari-energy}
 I_{p}(v)=\frac{p-1}{2(p+1)}Q(v)>0\qquad\forall v\in\Neh.
\end{equation}
The critical points of $I_{p}|_{\Neh}$ are exactly the nonzero radial
weak solutions of $\mathcal{P}v=|v|^{p}$ in $\R^{N}$, and every such solution
is strictly positive.
\item Equation~\eqref{pa:eq:profile} has a positive radial solution $u_{0}\in H^{2}_{\rm rad}$.
The manifold $\Neh$ is path connected and complete for the
length distance induced by $\langle\cdot,\cdot\rangle_{P}$.
\item The restriction $I_{p}|_{\Neh}$ satisfies the Palais--Smale condition.
Every sequence $(v_{n})$ in $\Neh$ with $I_{p}(v_{n})$ bounded and
$\|\nabla_{\Neh} I_{p}(v_{n})\|_{P}\to0$ has a subsequence converging
in $H^{2}_{\rm rad}$ to a point of $\Neh$.
\end{enumerate}
\end{proposition}

\Needspace{5\baselineskip}
\begin{proof}\leavevmode
\begin{enumerate}[leftmargin=2em,label=\textup{(\roman*)}]
\item \emph{Compactness and differentiability.}
Set $q=p+1$. For all sufficiently large $r$ and $R$, uniformly
in $v\in H^{2}_{\rm rad}$,
the radial lemma of Strauss~\cite[Radial Lemma 1, p.~155]{Strauss}
and~\eqref{eq:weak-inverse} give
$$
 \begin{aligned}
 |v(r)|&\le C r^{-\frac{N-1}{2}}\|v\|_{H^{1}(\R^{N})},\\
 \int_{|x|>R}|v|^{q}\dd x
 &\le\bigg(\sup_{r>R}|v(r)|\bigg)^{q-2}\|v\|_{2}^{2}
 \le C R^{-\frac{(N-1)(q-2)}{2}}\|v\|_{P}^{q} .
 \end{aligned}
$$
Let $v_{n}\rightharpoonup v$ in $H^{2}_{\rm rad}$. By Rellich compactness
\cite[Theorem~9.16]{Brezis} and the subcritical Sobolev embedding
\cite[Corollary~9.13]{Brezis}, $v_{n}\to v$ in $L^{q}(B_{R})$ for every
$R>0$: interpolate local $L^{2}$ convergence with the uniform bound
in a slightly higher Lebesgue exponent. The tail bound then gives,
for all large $R$,
$$
 \limsup_{n\to\infty}\|v_{n}-v\|_{q}^{q}
 \le C R^{-\frac{(N-1)(q-2)}{2}}\sup_{n\ge1}\|v_{n}-v\|_{P}^{q}
 \longrightarrow0\quad\text{as }R\to\infty ,
$$
since $N\ge2$ and $q>2$.

\smallskip\noindent\emph{Differentiability of superposition operators.}
For use also in Corollary~\ref{cor:profiles} and
Section~\ref{sec:threshold}, let $E=\R$ or $\mathbb{C}$, viewed
as a real space, and allow any $p<q<\infty$. Suppose
$J\in C^{1}(E,E)$ satisfies
$$
 J(0)=0\quad\text{and}\quad \|DJ(z)\|\le C|z|^{p-1}
 \qquad\forall z\in E .
$$
Then $|J(z)|\le\frac{C}{p}|z|^{p}$ and the induced map
$$
 L^{q}(\R^{N};E)\longrightarrow L^{\frac{q}{p}}(\R^{N};E),
 \qquad v\longmapsto J(v)
$$
is $C^{1}$ over $\R$, with derivative $h\mapsto DJ(v)h$.

Indeed, if $v_{n}\to v$ in $L^{q}(\R^{N};E)$,
every subsequence has a further subsequence such that
$$
 \sum_{j=1}^{\infty}\|v_{n_{j}}-v\|_{q}<\infty,\qquad
 |v|+\sum_{j=1}^{\infty}|v_{n_{j}}-v|\in L^{q}(\R^{N}).
$$
Thus $v_{n_{j}}\to v$ almost everywhere, and
$\|DJ(v_{n_{j}})-DJ(v)\|^{\frac{q}{p-1}}$ is bounded by a constant times the
$q$th power of this majorant. By dominated convergence, the
subsequence criterion, and H\"older's inequality,
$$
 \sup_{\|h\|_{q}\le1}\|(DJ(v_{n})-DJ(v))h\|_{\frac{q}{p}}
 \le\|DJ(v_{n})-DJ(v)\|_{\frac{q}{p-1}}\longrightarrow0 .
$$
Integration along the segment from $v$ to $v+h$ gives
$$
 \begin{aligned}
 \|J(v+h)-J(v)-DJ(v)h\|_{\frac{q}{p}}
 &\le\|h\|_{q}\sup_{0\le t\le1}\|DJ(v+th)-DJ(v)\|_{\frac{q}{p-1}}\\
 &=o(\|h\|_{q}).
 \end{aligned}
$$

On $\R$, take $J(v)=|v|^{p}$, so that $DJ(v)=p|v|^{p-2}v$
for $v\ne0$ and $DJ(0)=0$.
For $1<p<2$, subadditivity for equal signs and concavity for
opposite signs give $p^{-1}|DJ(v)-DJ(w)|\le 2^{2-p}|v-w|^{p-1}$.
Using the mean value theorem for $p>2$ and H\"older's inequality, we get
$$
 \frac{1}{p}\|DJ(v)-DJ(w)\|_{\frac{q}{p-1}}\le
 \begin{cases}
  2^{2-p}\|v-w\|_{q}^{p-1}&\text{if }1<p<2,\\
  \|v-w\|_{q}&\text{if }p=2,\\
  (p-1)(\|v\|_{q}+\|w\|_{q})^{p-2}\|v-w\|_{q}&\text{if }p>2.
 \end{cases}
$$
In particular the remainder is $O(\|h\|_{q}^{p})$ for $1<p<2$.

Return to $q=p+1$. Since $\frac{q}{p}=q'$ and $DJ(v)v=p|v|^{p}$,
differentiating $C_{p}(v)=\langle |v|^{p},v\rangle$ gives
$$
 \begin{aligned}
 C_{p}'(v)[\phi]&=q\int_{\R^{N}}|v|^{p}\phi\dd x,\\
 C_{p}''(v)[\phi,\psi]&=q\int_{\R^{N}}DJ(v)\phi\psi\dd x .
 \end{aligned}
$$
Since $C_{p}'(v)=qJ(v)$ in the dual, $C_{p}\in C^{2}(L^{q}(\R^{N}))$.
Now~\eqref{eq:functional} gives $I_{p},F_{p}\in C^{2}(H^{2}_{\rm rad})$
and~\eqref{eq:signed-derivatives}.
By~\eqref{eq:nonlinear-green-map},
$$
 \langle\mathcal{G}(v),\phi\rangle_{P}=\int_{\R^{N}}|v|^{p}\phi\dd x
 \qquad\forall v,\phi\in H^{2}_{\rm rad} .
$$
It follows that
$$
 \nabla_{P} I_{p}(v)=v-\mathcal{G}(v)
 \quad\text{and}\quad
 \nabla_{P} F_{p}(v)=2v-(p+1)\mathcal{G}(v).
$$
The map $\mathcal{G}$ is compact and $C^{1}$. Indeed, it factors as
$$
 H^{2}_{\rm rad}\hookrightarrow L^{q}(\R^{N})
 \xrightarrow{\ v\mapsto |v|^{p}\ } L^{q'}(\R^{N})
 \hookrightarrow H^{-2}(\R^{N})
 \xrightarrow{\ \mathcal{P}^{-1}\ }H^{2}(\R^{N}).
$$
The first embedding is compact and the second follows by duality
from $H^{2}(\R^{N})\hookrightarrow L^{q}(\R^{N})$. By~\eqref{eq:weak-inverse},
$$
 D\mathcal{G}(v)[h]=\mathcal{P}^{-1}\big(DJ(v)h\big),\qquad
 \|D\mathcal{G}(v)[h]\|_{P}\le Cp\|v\|_{q}^{p-1}\|h\|_{q} .
$$
\item \emph{The manifold and its critical points.}
For $v\in\Neh$, substituting $C_{p}(v)=Q(v)$ into~\eqref{eq:functional}
gives~\eqref{eq:polynomial-nehari-energy}. Moreover,
$$
 0<\|v\|_{P}^{2}=C_{p}(v)\le\|v\|_{q}^{q}\le C\|v\|_{P}^{p+1}
 \quad\Longrightarrow\quad
 \|v\|_{P}\ge C^{-\frac{1}{p-1}}>0 .
$$
Hence $\Neh$ is closed. Since
$$
 F_{p}'(v)[v]=2Q(v)-(p+1)C_{p}(v)=(1-p)Q(v)<0 ,
$$
the implicit function theorem gives a $C^{2}$ submanifold with
$$
 T_{v}\Neh=\ker F_{p}'(v)
 \quad\text{and}\quad
 H^{2}_{\rm rad}=T_{v}\Neh\oplus\spanop\{v\}.
$$
At a constrained critical point we therefore have
$$
 I_{p}'(v)|_{T_{v}\Neh}=0,\qquad I_{p}'(v)[v]=F_{p}(v)=0
 \quad\Longrightarrow\quad I_{p}'(v)=0\ \text{on }H^{2}_{\rm rad} .
$$

For arbitrary $\phi\in H^{2}(\R^{N})$, extend the derivative by the same formula and take the rotational average:
$$
 I_{p}'(v)[\phi]=\langle\mathcal{P}v,\phi\rangle-\int_{\R^{N}}|v|^{p}\phi\dd x,
 \qquad
 \phi_{0}=\int_{O(N)}\phi\circ R\dd\nu(R) ,
$$
where $\nu$ is normalized Haar measure, as in~\cite[Section~5, p.~28]{PalaisSym}. 
The action of $O(N)$ on $H^{2}(\R^{N})$ is continuous by density of $C_{c}^{\infty}(\R^{N})$ and rotation invariance of the graph norm of $\Delta$. 
Thus the average exists in $H^{2}(\R^{N})$ and belongs to $H^{2}_{\rm rad}$.
By~\eqref{eq:weak-inverse}, $I_{p}'(v)\in H^{-2}(\R^{N})$, and radiality of $v$ gives $I_{p}'(v)[\phi\circ R]=I_{p}'(v)[\phi]$. 
Consequently,
$$
 I_{p}'(v)[\phi]=\int_{O(N)}I_{p}'(v)[\phi\circ R]\dd\nu(R)
 =I_{p}'(v)[\phi_{0}]=0 .
$$
Conversely, a nonzero radial weak solution of $\mathcal{P}v=|v|^{p}$ satisfies $I_{p}'(v)=0$ and $F_{p}(v)=0$, hence is a constrained critical point. Lemma~\ref{pa:lem:kernels}\textup{(ii)} gives $v>0$.
\item \emph{Existence, path connectedness and completeness.}
We first find a positive solution $u_{0}$ to which every point of $\Neh$ can be joined. 
Consider
$$
 m=\inf\{Q(v)\mid v\in H^{2}_{\rm rad},\ C_{p}(v)=1\}.
$$
Normalizing a nonzero, nonnegative radial test function gives
$m<\infty$, while $1=C_{p}(v)\le C Q(v)^{\frac{p+1}{2}}$ gives
$m>0$. By \textup{(i)}, a minimizing sequence has a subsequence with
$$
 v_{n}\rightharpoonup v\quad\text{in }H^{2}_{\rm rad}
 \quad\text{and}\quad
 v_{n}\to v\quad\text{in }L^{p+1}(\R^{N}).
$$
By continuity of $C_{p}$ and weak lower semicontinuity of $Q$,
$$
 C_{p}(v)=1,\qquad m\le Q(v)\le\liminf_{n\to\infty}Q(v_{n})=m .
$$
Since $C_{p}'(v)[v]=p+1$, the multiplier rule gives
$$
 2\langle v,\phi\rangle_{P}
 =\lambda(p+1)\int_{\R^{N}}|v|^{p}\phi\dd x
 \qquad\forall\phi\in H^{2}_{\rm rad} .
$$
Testing with $v$ gives $\lambda(p+1)=2m$. 
Averaging as in \textup{(ii)} and rescaling, we obtain
$$
 \mathcal{P}v=m|v|^{p},\qquad
 u_{0}=m^{\frac{1}{p-1}}v,\qquad
 \mathcal{P}u_{0}=m^{\frac{p}{p-1}}|v|^{p}=|u_{0}|^{p} .
$$
By \textup{(ii)}, $u_{0}\in\Neh$ and $u_{0}>0$.

Now fix any $v\in\Neh$, possibly sign-changing. Along the segment
$$
 w_{t}=(1-t)v+tu_{0},\qquad 0\le t\le1 ,
$$
we have $w_{t}\ge(1-t)v$. Since $s\mapsto s|s|^{p}$ is increasing
on the whole real line,
$$
 \begin{aligned}
 w_{t}|w_{t}|^{p}&\ge (1-t)^{p+1}v|v|^{p}\quad\text{a.e. in }\R^{N},\\
 C_{p}(w_{t})&\ge (1-t)^{p+1}Q(v)>0\qquad\text{for }0\le t<1 .
 \end{aligned}
$$
Also $C_{p}(w_{1})=Q(u_{0})>0$. 
Hence the entire segment can be projected back onto $\Neh$ along positive rays. 
Put
$$
 \sigma_{t}=\bigg(\frac{Q(w_{t})}{C_{p}(w_{t})}\bigg)^{\frac{1}{p-1}}.
$$
By homogeneity,
$$
 F_{p}(\sigma_{t} w_{t})=\sigma_{t}^{2}\big(Q(w_{t})-\sigma_{t}^{p-1}C_{p}(w_{t})\big)=0
 \qquad\forall t\in[0,1].
$$
Since $\sigma_{0}=\sigma_{1}=1$, the map $t\mapsto\sigma_{t} w_{t}$
is a $C^{2}$ path in $\Neh$ from $v$ to $u_{0}$.

Joining two such paths at $u_{0}$ gives a piecewise $C^{1}$ path between any $v,w\in\Neh$. 
Thus the induced length distance satisfies
$$
 \|v-w\|_{P}\le d_{\Neh}(v,w)
 =\inf_{\xi:v\to w}\int_{0}^{1}\|\dot{\xi}(t)\|_{P}\dd t<\infty .
$$
A $d_{\Neh}$-Cauchy sequence $(v_{n})$ therefore converges in $H^{2}_{\rm rad}$ to some $v\in\Neh$ by closedness. 
In a chart $\Xi_{v}$ centered at $v$, the coordinates $y_{n}=\Xi_{v}^{-1}(v_{n})$ tend to zero. 
The derivative of $\Xi_{v}$ is bounded near zero, so the paths $t\mapsto\Xi_{v}(ty_{n})$ give
$$
 d_{\Neh}(v_{n},v)\le\int_{0}^{1}\|D\Xi_{v}(ty_{n})y_{n}\|_{P}\dd t
 \le C\|y_{n}\|\longrightarrow0 .
$$
This proves completeness and identifies the metric topology with
the subspace topology.

\item \emph{The Palais--Smale condition.}
Let $(v_{n})$ be as in~\textup{(iv)}. By \textup{(ii)}
and~\eqref{eq:polynomial-nehari-energy},
$$
 0<\inf_{v\in\Neh} Q(v)\le Q(v_{n})
 =\frac{2(p+1)}{p-1}I_{p}(v_{n})\le C .
$$
The splitting in \textup{(ii)} need not be orthogonal. Here we
use the normal space
$$
 (T_{v_{n}}\Neh)^{\perp_{P}}=\spanop\{\nabla_{P} F_{p}(v_{n})\}.
$$
Since $\nabla_{P} F_{p}(v_{n})\ne0$, for a unique $\lambda_{n}\in\R$ we have
$$
 \begin{aligned}
 \nabla_{P} I_{p}(v_{n})&=r_{n}+\lambda_{n}\nabla_{P} F_{p}(v_{n}),\\
 r_{n}&=\nabla_{\Neh} I_{p}(v_{n})\longrightarrow0\quad\text{in }H^{2}_{\rm rad} .
 \end{aligned}
$$
Pairing with $v_{n}$ and using $I_{p}'(v_{n})[v_{n}]=F_{p}(v_{n})=0$ yields
$$
 \begin{aligned}
 \langle r_{n},v_{n}\rangle_{P}
 &=-\lambda_{n} F_{p}'(v_{n})[v_{n}]=\lambda_{n}(p-1)Q(v_{n}),\\
 |\lambda_{n}|&\le\frac{\|r_{n}\|_{P}}{(p-1)\|v_{n}\|_{P}}
 \longrightarrow0 .
 \end{aligned}
$$
By \textup{(i)} and the boundedness of $(v_{n})$,
$$
 \begin{aligned}
 \|\nabla_{P} F_{p}(v_{n})\|_{P}
 &\le 2\|v_{n}\|_{P}+(p+1)\|\mathcal{G}(v_{n})\|_{P}=O(1),\\
 \|v_{n}-\mathcal{G}(v_{n})\|_{P}
 &\le\|r_{n}\|_{P}+|\lambda_{n}|\,\|\nabla_{P} F_{p}(v_{n})\|_{P}\to0 .
 \end{aligned}
$$
By compactness we may assume that $\mathcal{G}(v_{n})\to w$ in $H^{2}_{\rm rad}$. 
Hence $v_{n}\to w$ in $H^{2}_{\rm rad}$ and $w\in\Neh$ by closedness. Part~\textup{(iii)} gives convergence in $d_{\Neh}$ as well.\qedhere
\end{enumerate}
\end{proof}

\subsection{Uniqueness by the constrained gradient flow}
We use the negative gradient flow on all of $\Neh$. There is
no need to show that the flow preserves positivity. Energy
dissipation produces a Palais--Smale sequence on each orbit.
Coercivity at a limit point of this sequence then forces the
entire orbit to converge to that point.

For related deformation arguments on Hilbert manifolds see
\cite[Sections~9--10 and Section~15, Theorem~(3)]{Palais}.
For a $C^{1}$ functional on a real Banach space satisfying the
Palais--Smale condition, the mountain pass theorem of Pucci and
Serrin~\cite{PucciSerrin} gives a third critical point whenever
there are two distinct local minima.
For the Choquard equation, Xia, Zhang, and
Zhang~\cite[Lemma~7.1 and Section~7.2]{XZZ} use a minimax argument
along nonnegative Nehari paths to prove uniqueness of positive radial solutions
in the range of their Theorem~1.2.

We give the argument on a Hilbert manifold. A Riemannian metric
$g$ is \emph{strong} if its norm on each tangent space induces
the given Hilbert topology. We denote the corresponding gradient
by $\nabla_{g} f$. At a critical point the second differential
$D^{2}f$ is independent of the choice of chart.

\begin{lemma}[{Uniqueness by gradient flow}]\label{lem:global}
Let $\mathcal{M}$ be a connected $C^{2}$ Hilbert manifold without
boundary, equipped with a strong $C^{1}$ Riemannian metric $g$ whose
induced length distance $d_{g}$ is complete. Let $f\in C^{2}(\mathcal{M})$
be bounded below and satisfy the Palais--Smale condition, that is, every
sequence $(z_{n})_{n=1}^{\infty}$ in $\mathcal{M}$ with $f(z_{n})$ bounded
and $\|\nabla_{g} f(z_{n})\|_{g}\to0$ has a subsequence converging in $\mathcal{M}$.
Suppose that for each critical point $z_{*}$ of $f$ there is a constant
$c_{*}>0$ such that
$$
 D^{2}f(z_{*})[v,v]\ge c_{*}\|v\|_{g}^{2}
 \qquad\forall v\in T_{z_{*}}\mathcal{M}.
$$
Then $f$ has at most one critical point.
\end{lemma}

\begin{proof}
\emph{Step 1. Global existence of the flow.}
Given $z_{0}\in\mathcal{M}$, consider
$$
 \dot{z}(t)=-\nabla_{g} f(z(t)),\qquad z(0)=z_{0} .
$$
In a chart $z=\Xi(y)$ modeled on a Hilbert space $H$, the strong metric defines a $C^{1}$ family of isomorphisms $G(y)\colon H\to H^{*}$ by
$$
 (G(y)v)[w]=g_{\Xi(y)}(D\Xi(y)v,D\Xi(y)w)
 \qquad\forall v,w\in H .
$$
Testing against $D\Xi(y)w$ for $w\in H$ gives
$$
 G(y)\dot{y}=-D(f\circ\Xi)(y)
 \quad\Longrightarrow\quad
 \dot{y}=-G(y)^{-1}D(f\circ\Xi)(y).
$$
The vector field is $C^{1}$ by smoothness of inversion. 
The local existence theorem in Banach spaces gives a unique maximal solution on $[0,T)$ with continuous dependence on the initial point.
Along this solution,
\begin{equation}\label{eq:energy-flow}
 \frac{\dd}{\dd t}f(z(t))
 =-\|\nabla_{g} f(z(t))\|_{g}^{2}=-\|\dot{z}(t)\|_{g}^{2}
 \qquad\forall t\in(0,T).
\end{equation}
For $0\le s<t<T$ we obtain
$$
 \begin{aligned}
 \int_{s}^{t}\|\dot{z}(\tau)\|_{g}^{2}\dd\tau
 &=f(z(s))-f(z(t))\le f(z_{0})-\inf_{\mathcal{M}} f,\\
 d_{g}(z(s),z(t))
 &\le\int_{s}^{t}\|\dot{z}(\tau)\|_{g}\dd\tau
 \le\sqrt{(t-s)\big(f(z_{0})-\inf_{\mathcal{M}}f\big)}.
 \end{aligned}
$$
If $T<\infty$, completeness yields
$$
 \lim_{s,t\uparrow T}d_{g}(z(s),z(t))=0
 \quad\Longrightarrow\quad
 z(t)\xrightarrow[t\uparrow T]{d_{g}}z_{T}\in\mathcal{M} .
$$

To continue the flow we need convergence in a chart.
Fix a local parametrization $\Xi$ near $0$ in $H$. 
Since $g$ is strong and continuous in operator norm, there are $r>0$ and $0<m\le M$ such that
$$
 m\|v\|\le\|D\Xi(y)v\|_{g}\le M\|v\|
 \qquad\forall y\in B_{r}(0),\quad\forall v\in H .
$$
For $0<\rho<r$ it follows that
$$
 B_{d_{g}}(\Xi(0),m\rho)\subset\Xi(B_{\rho}(0))\subset B_{d_{g}}(\Xi(0),M\rho).
$$
For the second inclusion, coordinate segments give
$$
 d_{g}(\Xi(0),\Xi(y))\le\int_{0}^{1}\|D\Xi(ty)y\|_{g}\dd t
 \le M\|y\|\qquad\forall y\in B_{\rho}(0).
$$
For the first, let $\tau$ be the first time a piecewise $C^{1}$ path $\xi$ starting at $\Xi(0)$ leaves $\Xi(B_{\rho}(0))$. 
Its coordinates $y=\Xi^{-1}\circ\xi$ satisfy
$$
 m\|y(t)-y(s)\|
 \le\int_{s}^{t}\|\dot{\xi}(\sigma)\|_{g}\dd\sigma
 \qquad\forall\,0\le s<t<\tau .
$$
Thus $y(t)$ is Cauchy as $t\uparrow\tau$ and extends continuously to $\tau$, with $y(\tau)\in\overline{B_{\rho}(0)}\subset B_{r}(0)$.
Continuity and the first exit condition give
$$
 \xi(\tau)=\Xi(y(\tau)),\qquad
 \|y(\tau)\|=\rho,\qquad
 m\rho\le\int_{0}^{\tau}\|\dot{\xi}(\sigma)\|_{g}\dd\sigma .
$$
This proves the first inclusion by taking the infimum over paths.

Apply the first inclusion in a chart centered at $z_{T}$.
Then $z(t)\to z_{T}$ in that chart. 
For $s<T$ close to $T$ the coordinate equation extends by continuity to
$$
 \Xi^{-1}(z_{T})=y(s)-\int_{s}^{T}
 G(y(\tau))^{-1}D(f\circ\Xi)(y(\tau))\dd\tau .
$$
Local existence at $z_{T}$ extends the solution past $T$, a contradiction. 
Thus $T=\infty$. 
For each $t>0$, continuous dependence in finitely many successive charts along the orbit gives continuity of the time map $z_{0}\mapsto z(t;z_{0})$ on $\mathcal{M}$. 
At $t=0$ this map is the identity.

\smallskip\noindent\emph{Step 2. A critical limit along a subsequence.}
By~\eqref{eq:energy-flow},
$$
 \inf_{\mathcal{M}}f\le f(z(t))\le f(z_{0})
 \quad\text{and}\quad
 \int_{0}^{\infty}\|\dot{z}(t)\|_{g}^{2}\dd t\le f(z_{0})-\inf_{\mathcal{M}} f .
$$
For each integer $n\ge1$ let $t_{n}$ minimize the speed on $[n,n+1]$.
Then
$$
 \begin{aligned}
 \|\nabla_{g} f(z(t_{n}))\|_{g}^{2}
 &=\min_{n\le t\le n+1}\|\dot{z}(t)\|_{g}^{2}\\
 &\le\int_{n}^{n+1}\|\dot{z}(t)\|_{g}^{2}\dd t
 =f(z(n))-f(z(n+1))\longrightarrow0 .
 \end{aligned}
$$
The Palais--Smale condition and continuity of the gradient therefore give, along a subsequence,
$$
 z(t_{n})\longrightarrow z_{*}\in\mathcal{M}
 \quad\text{and}\quad \nabla_{g} f(z_{*})=0 .
$$

\smallskip\noindent\emph{Step 3. Attraction near a critical point.}
At any critical point $z_{*}=\Xi(0)$ set $F=f\circ\Xi$ and use $m,M$ as in Step~1. Since $DF(0)=0$,
$$
 \begin{aligned}
 D^{2}F(0)[v,v]
 &=D^{2}f(z_{*})[D\Xi(0)v,D\Xi(0)v]\\
 &\ge c_{*}\|D\Xi(0)v\|_{g}^{2}\ge c_{*}m^{2}\|v\|^{2} .
 \end{aligned}
$$
By continuity in operator norm, after shrinking $r$ we have, with $a=\frac{1}{2}c_{*}m^{2}$ and some $b>0$,
$$
 D^{2}F(y)[v,v]\ge a\|v\|^{2}
 \quad\text{and}\quad \|D^{2}F(y)\|\le b
 \qquad\forall y\in B_{r}(0),\quad\forall v\in H .
$$
Integration along the segment from $0$ to $y$ gives
$$
 \begin{aligned}
 F(y)-F(0)&=\int_{0}^{1}(1-s)D^{2}F(sy)[y,y]\dd s,\\
 DF(y)[v]&=\int_{0}^{1}D^{2}F(sy)[y,v]\dd s\qquad\forall v\in H .
 \end{aligned}
$$
In particular,
$$
 \begin{gathered}
 \frac{a}{2}\|y\|^{2}\le F(y)-F(0)\le\frac{b}{2}\|y\|^{2},\\
 DF(y)[y]\ge a\|y\|^{2}
 \quad\text{and}\quad \|DF(y)\|_{H^{*}}\le b\|y\| .
 \end{gathered}
$$
For $y\ne0$, duality gives
$$
 \begin{aligned}
 \frac{a}{M}\|y\|
 &\le\frac{DF(y)[y]}{\|D\Xi(y)y\|_{g}}
 \le\|\nabla_{g} f(\Xi(y))\|_{g}\\
 &=\sup_{v\in H\setminus\{0\}}
      \frac{|DF(y)[v]|}{\|D\Xi(y)v\|_{g}}
 \le\frac{b}{m}\|y\| .
 \end{aligned}
$$
With $c=\min\{\frac{a}{2},\frac{a}{M}\}$ and $C=\max\{\frac{b}{2},\frac{b}{m}\}$, we obtain for all $y\in B_{r}(0)$
\begin{equation}\label{eq:local-flow-estimates}
 \begin{gathered}
 c\|y\|^{2}\le F(y)-F(0)\le C\|y\|^{2},\\
 c\|y\|\le\|\nabla_{g} f(\Xi(y))\|_{g}\le C\|y\|.
 \end{gathered}
\end{equation}

Fix $0<\rho<r$ and consider the open neighborhood
$$
 U_{*}=\Xi\big(\{y\in B_{\rho}(0)\mid F(y)<F(0)+c\rho^{2}\}\big).
$$
Suppose $z(t_{0})\in U_{*}$. If the orbit first left $\Xi(B_{\rho}(0))$ at a finite time $T_{1}>t_{0}$, its coordinates $y=\Xi^{-1}\circ z$ would satisfy, for every $t_{0}\le s<t<T_{1}$,
$$
 m\|y(t)-y(s)\|\le\int_{s}^{t}\|\dot{z}(\tau)\|_{g}\dd\tau
 \le\sqrt{(t-s)\big(f(z_{0})-\inf_{\mathcal{M}}f\big)}.
$$
As in Step~1, $y$ extends continuously to $T_{1}$, with $z(T_{1})=\Xi(y(T_{1}))$ and $\|y(T_{1})\|=\rho$.
This contradicts~\eqref{eq:energy-flow}, since
$$
 F(0)+c\rho^{2}\le F(y(T_{1}))=f(z(T_{1}))
 \le f(z(t_{0}))<F(0)+c\rho^{2} .
$$
Thus $U_{*}$ is positively invariant. 
By~\eqref{eq:local-flow-estimates}, the energy satisfies, for $t\ge t_{0}$,
$$
 \begin{aligned}
 c\|y(t)\|^{2}&\le \big(f(z(t))-f(z_{*})\big)\le C\|y(t)\|^{2},\\
 \frac{\dd}{\dd t}f(z(t))&=-\|\nabla_{g} f(z(t))\|_{g}^{2}
       \le-c^{2}\|y(t)\|^{2}\le-\frac{c^{2}}{C}\big(f(z(t))-f(z_{*})\big).
 \end{aligned}
$$
Integration on $[t_{0},t]$ gives
$$
 \begin{aligned}
 0\le \big(f(z(t))-f(z_{*})\big)&\le \big(f(z(t_{0}))-f(z_{*})\big)e^{-\frac{c^{2}}{C}(t-t_{0})},\\
 d_{g}(z(t),z_{*})&\le M\|y(t)\|
 \le M\sqrt{\frac{\big(f(z(t_{0}))-f(z_{*})\big)}{c}}\,e^{-\frac{c^{2}}{2C}(t-t_{0})}
 \longrightarrow0 .
 \end{aligned}
$$

\smallskip\noindent\emph{Step 4. The basins of attraction.}
By Step~3 an orbit converges to $z_{*}$ precisely when it enters $U_{*}$. 
Thus the basin of $z_{*}$ is
$$
 \{z_{0}\in\mathcal{M}\mid z(t;z_{0})\to z_{*}\text{ as }t\to\infty\}
 =\bigcup_{t\ge0}\{z_{0}\in\mathcal{M}\mid z(t;z_{0})\in U_{*}\},
$$
an open set by continuity of the time maps. 
For each $z_{0}$, Step~2 gives $t_{n}\to\infty$ and a critical point $z_{*}$ with $z(t_{n};z_{0})\to z_{*}$. Since $U_{*}$ is a neighborhood of $z_{*}$, the orbit enters $U_{*}$ and hence converges to $z_{*}$.

Each basin contains its stationary point, and distinct basins are disjoint by uniqueness of limits. 
The basins therefore form a disjoint open cover of $\mathcal{M}$. 
Each has open complement, so connectedness leaves at most one.
\end{proof}

\begin{proof}[Proof of Theorem~\ref{nd:thm:full-range}(i)]
\emph{Step 1. The Hessian on the constraint.}
Let $f=I_{p}|_{\Neh}$. 
The induced metric $g$ is strong since each tangent space carries the ambient norm. 
It is $C^{1}$ since the inclusion is $C^{2}$. In a chart $\Xi$,
$$
 \begin{aligned}
 g_{\Xi(y)}(D\Xi(y)v,D\Xi(y)w)
 &=\langle D\Xi(y)v,D\Xi(y)w\rangle_{P},\\
 \nabla_{g} f(u)&=\nabla_{\Neh} I_{p}(u)
 =\operatorname{proj}^{P}_{T_{u}\Neh}\nabla_{P} I_{p}(u).
 \end{aligned}
$$
By Proposition~\ref{prop:PS}, $\Neh$ is connected and complete, $f$ is positive and of class $C^{2}$, and the Palais--Smale condition holds.
For any critical point $u$, Proposition~\ref{prop:PS}\textup{(ii)} gives
$$
 I_{p}'(u)=0\ \text{on }H^{2}_{\rm rad},\qquad
 \mathcal{P}u=u^{p},\qquad u>0 .
$$
By Proposition~\ref{prop:symmetry-N} and~\eqref{pa:eq:factorization}, $u$ attains its maximum at a unique point, necessarily the origin by radial symmetry. 
Testing against $\phi\in H^{2}_{\rm rad}$ gives
$$
 \begin{aligned}
 F_{p}'(u)[\phi]
 &=2\langle u,\phi\rangle_{P}-(p+1)\int_{\R^{N}}u^{p}\phi\dd x\\
 &=-(p-1)\int_{\R^{N}}u^{p}\phi\dd x=-(p-1)\langle u,\phi\rangle_{P} .
 \end{aligned}
$$
Thus $\nabla_{P} F_{p}(u)=-(p-1)u$. With $U=\gamma^{-\frac{1}{p-1}}u$, we recover exactly the constraint in~\eqref{pi:eq:Lambda},
$$
 T_{u}\Neh=\left\{\phi\in H^{2}_{\rm rad}\ \middle|\
              \int_{\R^{N}}u^{p}\phi\dd x=0\right\}
 =\mathscr{E}_{\rm rad}=\{u\}^{\perp_{P}}.
$$

Write $\phi=D\Xi_{u}(0)\xi$ in a chart with $\Xi_{u}(0)=u$.
Since $I_{p}'(u)=0$ on the ambient space, the chain rule gives
$$
 \begin{aligned}
 D^{2}f(u)[\phi,\phi]
 &=D^{2}(I_{p}\circ\Xi_{u})(0)[\xi,\xi]\\
 &=I_{p}''(u)[\phi,\phi]+I_{p}'(u)[D^{2}\Xi_{u}(0)[\xi,\xi]]\\
 &=I_{p}''(u)[\phi,\phi].
 \end{aligned}
$$
With $\Lambda$ denoting the radial minimum for the fixed profile $u$, we obtain from~\eqref{eq:signed-derivatives} and~\eqref{eq:radial-coercivity-original}
$$
 \begin{aligned}
 D^{2}f(u)[\phi,\phi]
 &=Q(\phi)-p\int_{\R^{N}}u^{p-1}\phi^{2}\dd x\\
 &\ge\left(1-\frac{p}{\Lambda}\right)\|\phi\|_{g}^{2}
 \qquad\forall\phi\in T_{u}\Neh ,
 \end{aligned}
$$
since $\|\phi\|_{g}^{2}=Q(\phi)$. 
Equality holds for any minimizer $\phi$ in~\eqref{pi:eq:Lambda}. 
Indeed, by Lemma~\ref{pi:lem:g} and Theorem~\ref{nd:thm:radial-gap}\textup{(i)},
$$
 \frac{D^{2}f(u)[\phi,\phi]}{\|\phi\|_{g}^{2}}
 =1-p\frac{J_{U}(\phi)}{Q_{\mathcal{A}}(\phi)}
 =1-\frac{p}{\Lambda}>0 .
$$

\smallskip\noindent\emph{Step 2. Uniqueness up to translations.}
By~\eqref{pi:eq:gap}, the bound $1-p/\Lambda$ is positive at every critical point.
Lemma~\ref{lem:global} allows this bound to depend on $u$.
Proposition~\ref{prop:PS}\textup{(ii)--(iii)} supplies a critical point $u_{0}$; the lemma shows that it is the only one.

Let $0\ne v\in H^{2}(\R^{N};\R)$ solve $\mathcal{P}v=|v|^{p}$.
By Lemma~\ref{pa:lem:kernels} and Proposition~\ref{prop:symmetry-N}, $v$ is smooth, positive, and radial about its unique maximum $x_{0}$, with strictly negative radial derivative for $r>0$.
By translation invariance, $v(\cdot+x_{0})\in H^{2}_{\rm rad}\setminus\{0\}$ solves the same equation. 
Hence by Proposition~\ref{prop:PS}\textup{(ii)}, including when $a_{0}=b_{0}$, the translated profile is a critical point of $f$, so $v=u_{0}(\cdot-x_{0})$.

For $U=\gamma^{-\frac{1}{p-1}}u_{0}$, estimate~\eqref{eq:derivative-decay} gives the asserted decay through order five after translation and rescaling, for every $0<\eta<\sqrt{a_{0}}$. 
Finally,
$$
 \log u_{0}(e^{t})=\log U(e^{t})+\frac{\log\gamma}{p-1},
 \qquad X(r)=-\frac{ru_{0}'(r)}{u_{0}(r)}=-\frac{rU'(r)}{U(r)} .
$$
Lemma~\ref{lem:log-radius} therefore gives
\[
 X'(r)>0\quad\forall r>0
 \quad\text{and}\quad
 \frac{\dd^{2}}{\dd t^{2}}\log u_{0}(e^{t})=-e^{t}X'(e^{t})<0
 \quad\forall t\in\R .\qedhere
\]
\end{proof}

\subsection{Least action and the complex linearization}
We return to the action $\mathcal{S}_{\omega}$. 
To apply uniqueness to a complex minimizer, we first prove that it has constant phase.
We do this by comparing its real and imaginary parts, since taking the modulus need not preserve $H^{2}(\R^{N};\mathbb{C})$.

\begin{proof}[Proof of Corollary~\ref{cor:profiles}]
\emph{Step 1. The real and complex quotients.}
Set $q=p+1$. 
Coercivity in~\eqref{eq:weak-inverse} and Sobolev embedding give
$$
 S:=\inf_{v\in H^{2}(\R^{N};\R)\setminus\{0\}}
              \frac{Q(v)}{\|v\|_{q}^{2}}>0 .
$$
For attainment on the full real space we apply Bonheure and
Nascimento~\cite[Theorem~1.1, (4)--(6) and Section~3]{BN} with mass coefficient $\frac{\omega}{\gamma}>0$, second-order coefficient $\frac{\beta}{\gamma}\ge2\sqrt{\frac{\omega}{\gamma}}$ and power parameter $\frac{q-2}{2}$.
The exponent $q$ is subcritical by~\eqref{eq:parameter-range}.
Their normalization gives
$$
 \begin{aligned}
 \int_{\R^{N}}\big(|\Delta v|^{2}+\frac{\beta}{\gamma}|\nabla v|^{2}+
       \frac{\omega}{\gamma}v^{2}\big)\dd x&=\gamma^{-1}Q(v),\\
 S&=\min_{\substack{v\in H^{2}(\R^{N};\R)\\\|v\|_{q}=1}}Q(v).
 \end{aligned}
$$

Following~\cite[Lemma~4.1]{BN}, we take the absolute value after applying a second-order operator. 
With $c,d$ as in Section~\ref{sec:log-radius}, recall that
$$
 c=\frac{a_{0}+b_{0}}{2}=\frac{\beta}{2\gamma},\qquad
 d=\frac{b_{0}-a_{0}}{2},\qquad S_{c}=(-\Delta+c)^{-1} .
$$
Since $\mathcal{P}=\gamma((-\Delta+c)^{2}-d^{2} I)$,
$$
 Q(v)=\gamma\big(\|(-\Delta+c) v\|_{2}^{2}-d^{2}\|v\|_{2}^{2}\big)
 \qquad\forall v\in H^{2}(\R^{N};\R).
$$
For any real minimizer $v$, put $f=(-\Delta+c) v$ and $v^{\sharp}=S_{c}|f|\in H^{2}(\R^{N};\R)$. 
With $f_{\pm}=\max\{\pm f,0\}$,
$$
 v=S_{c}f_{+}-S_{c}f_{-},
 \qquad v^{\sharp}=S_{c}f_{+}+S_{c}f_{-} .
$$
The kernel of $S_{c}$ is positive by~\eqref{pa:eq:G}. 
Thus $v^{\sharp}\ge|v|$ almost everywhere.
If both $f_{+}$ and $f_{-}$ were nonzero, we would have
$$
 (v^{\sharp})^{2}-v^{2}
 =4(S_{c}f_{+})(S_{c}f_{-})>0
 \quad\text{a.e. in }\R^{N} .
$$
Hence $\|v^{\sharp}\|_{q}>\|v\|_{q}$. Since
$\|(-\Delta+c) v^{\sharp}\|_{2}=\|f\|_{2}=\|(-\Delta+c) v\|_{2}$,
$$
 Q(v^{\sharp})-Q(v)=-\gamma d^{2}
 \big(\|v^{\sharp}\|_{2}^{2}-\|v\|_{2}^{2}\big)\le0 .
$$
This contradicts minimality, for
$$
 S\le\frac{Q(v^{\sharp})}{\|v^{\sharp}\|_{q}^{2}}
 \le\frac{Q(v)}{\|v^{\sharp}\|_{q}^{2}}<\frac{Q(v)}{\|v\|_{q}^{2}}=S .
$$
The strict inequality comes from the denominator and persists at the double root $d=0$. 
Hence $f$ has constant sign, and so does $v=S_{c}f$.

Choose a nonnegative minimizer $v$ with $\|v\|_{q}=1$.
The first variation of $Q-S\|\cdot\|_{q}^{2}$ at $v$ gives
$$
 \langle\mathcal{P}v,\phi\rangle
 =S\int_{\R^{N}}v^{q-1}\phi\dd x
 \qquad\forall\phi\in H^{2}(\R^{N};\R).
$$
Thus $w=S^{\frac{1}{q-2}}v$ satisfies
$$
 \mathcal{P}w=w^{p}
 \quad\text{and}\quad
 \frac{Q(w)}{\|w\|_{q}^{2}}=S .
$$
By Lemma~\ref{pa:lem:kernels}\textup{(ii)}, $w>0$.

For $z=a+ib\in H^{2}(\R^{N};\mathbb{C})$ with $a,b$ real, Minkowski's
inequality in $L^{\frac{q}{2}}(\R^{N})$ gives
$$
 \begin{aligned}
 \|z\|_{q}^{2}=\|a^{2}+b^{2}\|_{\frac{q}{2}}
 &\le\|a\|_{q}^{2}+\|b\|_{q}^{2}\\
 &\le S^{-1}\big(Q(a)+Q(b)\big)=S^{-1}Q(z).
 \end{aligned}
$$
Since $w$ attains equality, the real and complex infima coincide.

\smallskip\noindent\emph{Step 2. The equality case and the phase.}
Let $z$ be a nonzero complex solution. 
Since $\||z|^{p-1}z\|_{q'}=\|z\|_{q}^{p}$, the weak equation extends by density to every $\psi\in H^{2}(\R^{N};\mathbb{C})$,
$$
 \int_{\R^{N}}\big(\gamma\Delta z\,\overline{\Delta\psi}
 +\beta\nabla z\cdot\overline{\nabla\psi}+\omega z\overline{\psi}\big)\dd x
 =\int_{\R^{N}}|z|^{p-1}z\overline{\psi}\dd x .
$$
Taking $\psi=z$ gives
$$
 Q(z)=\|z\|_{q}^{q}
 \quad\text{and hence}\quad
 \frac{Q(z)}{\|z\|_{q}^{2}}=\|z\|_{q}^{q-2}.
$$
Thus
$$
 \begin{aligned}
 \mathcal{S}_{\omega}(z)
 &=\left(\frac{1}{2}-\frac{1}{q}\right)\|z\|_{q}^{q}
 =\left(\frac{1}{2}-\frac{1}{q}\right)
     \bigg(\frac{Q(z)}{\|z\|_{q}^{2}}\bigg)^{\frac{q}{q-2}}\\
 &\ge\left(\frac{1}{2}-\frac{1}{q}\right)S^{\frac{q}{q-2}}
 =\mathcal{S}_{\omega}(w) .
 \end{aligned}
$$
Thus $w$ has least action. 
Since $q>2$, a nonzero solution has least action precisely when it attains $S$.

Now let $z=a+ib$ be any minimizer of the complex quotient.
Both inequalities in Step~1 are equalities, so
$$
 \|z\|_{q}^{2}=\|a^{2}+b^{2}\|_{\frac{q}{2}}
 =\|a\|_{q}^{2}+\|b\|_{q}^{2}=S^{-1}Q(z).
$$
In particular,
$$
 \big(Q(a)-S\|a\|_{q}^{2}\big)+\big(Q(b)-S\|b\|_{q}^{2}\big)=0 .
$$
Each term is nonnegative and hence zero. 
Each nonzero component is a real minimizer of constant sign. If one component vanishes, the phase is already constant.

If both components are nonzero, strict convexity of $L^{\frac{q}{2}}(\R^{N})$ gives
$$
 \|a^{2}+b^{2}\|_{\frac{q}{2}}=\|a^{2}\|_{\frac{q}{2}}+\|b^{2}\|_{\frac{q}{2}}
 \quad\Longrightarrow\quad
 \frac{a^{2}}{\|a\|_{q}^{2}}=\frac{b^{2}}{\|b\|_{q}^{2}}\quad\text{a.e.}
$$
Taking square roots and using $\|a\|_{q}^{2}+\|b\|_{q}^{2}=\|z\|_{q}^{2}$ gives
$$
 \frac{|a|}{\|a\|_{q}}=\frac{|b|}{\|b\|_{q}}=\frac{|z|}{\|z\|_{q}}
 \quad\text{a.e.}
$$
Since $a$ and $b$ have constant sign, both $\frac{a}{|z|}$ and $\frac{b}{|z|}$ are constant almost everywhere on $\{|z|>0\}$. 
Thus in either case $z=e^{i\tau}|z|$ almost everywhere, and in particular
$$
 |z|=e^{-i\tau}z\in H^{2}(\R^{N};\R)
 \quad\text{for some }\tau\in\R .
$$

If $z$ is a least-action solution, then
$$
 \mathcal{P}|z|=e^{-i\tau}\mathcal{P}z=|z|^{p}
 \quad\Longrightarrow\quad |z|=u(\cdot-y)
 \quad\text{for some }y\in\R^{N}
$$
by Lemma~\ref{pa:lem:kernels} and Theorem~\ref{nd:thm:full-range}\textup{(i)}.
Conversely, $w$ is a translate of $u$, so invariance under translations and constant phases gives least action for every $e^{i\tau}u(\cdot-y)$.

If $\|z\|_{q}=1$, then $|z|$ is a normalized real minimizer. 
By Step~1 and uniqueness, for some $y\in\R^{N}$,
$$
 \mathcal{P}|z|=S|z|^{q-1}
 \quad\Longrightarrow\quad S^{\frac{1}{q-2}}|z|=u(\cdot-y).
$$
Taking $L^{q}$ norms gives
$$
 S^{\frac{1}{q-2}}=\|u\|_{q}
 \quad\text{and}\quad
 z=e^{i\tau}\frac{u(\cdot-y)}{\|u\|_{q}}.
$$
Conversely, each such function has unit $L^{q}$ norm and attains
$S$ by homogeneity.

\smallskip\noindent\emph{Step 3. The complex kernel.}
We differentiate $J(z)=|z|^{p-1}z$ over $\R$.
For $z\in\mathbb{C}\setminus\{0\}$ and $h\in\mathbb{C}$,
$$
 \begin{aligned}
 DJ(z)h&=|z|^{p-1}h+(p-1)|z|^{p-3}z\operatorname{Re}(\bar{z}h),\\
 |DJ(z)h|&\le |z|^{p-1}|h|+(p-1)|z|^{p-2}|\operatorname{Re}(\bar{z}h)|
 \le p|z|^{p-1}|h|.
 \end{aligned}
$$
Thus $DJ$ is continuous at zero with $DJ(0)=0$ even for $1<p<2$.
For $N>8$, \eqref{eq:parameter-range} gives
$$
 2p<\frac{2(N+4)}{N-4}<\frac{2N}{N-8}.
$$
Hence in all dimensions under consideration, Sobolev embedding and the superposition argument in the proof of Proposition~\ref{prop:PS}\textup{(i)} with $E=\mathbb{C}$ and exponent $2p$ give a real $C^{1}$ map
$$
 H^{4}(\R^{N};\mathbb{C})\hookrightarrow L^{2p}(\R^{N};\mathbb{C})
 \xrightarrow{\ J\ } L^{2}(\R^{N};\mathbb{C}).
$$
At the positive real profile $u$,
$$
 DJ(u)[a+ib]=u^{p-1}(a+ib)+(p-1)u^{p-1}a
             =u^{p-1}(pa+ib).
$$
The linearized operator is therefore
$$
 \begin{aligned}
 \mathscr{L}(a+ib)
 &=\mathcal{P}a-pu^{p-1}a+i(\mathcal{P}b-u^{p-1}b)\\
 &=L_{+}a+iL_{-}b.
 \end{aligned}
$$
Finally, if $a+ib\in H^{2}(\R^{N};\mathbb{C})$ lies in the weak kernel, boundedness of $u$ gives
$$
 \mathcal{P}(a+ib)=u^{p-1}(pa+ib)\in L^{2}(\R^{N};\mathbb{C}).
$$
Since $\gamma|\xi|^{4}+\beta|\xi|^{2}+\omega\ge C^{-1}(1+|\xi|^{2})^{2}$ for some $C>0$, Plancherel gives
$$
 \|a+ib\|_{H^{4}}\le C\|u^{p-1}(pa+ib)\|_{2}
 \le C\|u\|_{\infty}^{p-1}(p\|a\|_{2}+\|b\|_{2}).
$$
Thus the weak and operator kernels coincide.
As $\mathscr{L}(a+ib)=0$ is equivalent to $L_{+}a=L_{-}b=0$, Theorem~\ref{nd:thm:full-range}\textup{(ii)} and Corollary~\ref{cor:Lminus} yield
\[
 \ker\mathscr{L}=\ker L_{+}\oplus i\ker L_{-}
 =\spanop_{\R}\{iu,\partial_{1}u,\ldots,\partial_{N}u\}.\qedhere
\]
\end{proof}

\section{Quantitative bounds for the radial gap}\label{sec:quant}

Uniqueness required only the sign of $1-p/\Lambda$ at each profile.
To estimate its size, we solve one linear equation with data determined by $X=-rU'/U$. 
The solution gives a second comparison function $Y=p\mathcal{T} X$. Comparing the centered primitives of $X$ and $Y$ strictly improves both the Pohozaev bound~\eqref{pi:eq:gap} and the bound obtained from $Y'/X'$.

We retain the notation of Section~\ref{sec:radial}. 
In particular, $u$ is centered, $U=\gamma^{-\frac{1}{p-1}}u$ and $\dd\mu=r^{N-1}U^{p+1}\dd r$.
The two factors of $\mathcal{A}$ have masses $a_{0}$ and $b_{0}$.

\subsection{The normalized Green operator}\label{pa:sec:green}

For $s>0$ let $S_{s}=(-\Delta+s)^{-1}$. 
The inverse of $\mathcal{A}$ and its convolution kernel are
$$
 \mathcal{A}^{-1}=S_{a_{0}}S_{b_{0}}=S_{b_{0}}S_{a_{0}},\qquad
 \Gamma=\gamma G_{\mathcal{P}}=\Phi_{a_{0}}*\Phi_{b_{0}} .
$$
For $k\in L^{2}(\mu)$ define
$$
 \mathcal{T} k=\frac{\mathcal{A}^{-1}(U^{p} k)}{U}.
$$
Since $\|U^{p}k\|_{L^{2}(r^{N-1}\dd r)}\le \|U\|_{\infty}^{\frac{p-1}{2}}\|k\|_{L^{2}(\mu)}$, we have a bounded map $k\mapsto U\mathcal{T} k$ into $H^{4}_{\rm rad}(\R^{N})$.
The factorization
$$
 L^{2}(\mu)\xrightarrow{\,k\mapsto U\mathcal{T} k\,} H^{2}_{\rm rad}(\R^{N})
 \lhook\joinrel\longrightarrow L^{2}(U^{p-1}\,r^{N-1}\dd r)
 \xrightarrow{\,v\mapsto v/U\,} L^{2}(\mu)
$$
shows that $\mathcal{T}$ is compact. 
Indeed, the embedding is compact by the argument following~\eqref{pi:eq:Lambda}, and division by $U$ is an isometry. For $j,k\in L^{2}(\mu)$,
$$
 \int_{0}^{\infty} j\,\mathcal{T} k\dd\mu
 =Q_{\mathcal{A}}(U\mathcal{T} j,U\mathcal{T} k)=\int_{0}^{\infty} k\,\mathcal{T} j\dd\mu .
$$
Thus $\mathcal{T}$ is nonnegative and self-adjoint. It fixes $1$ and hence preserves means. 
The identity $\mathcal{A}(U\mathcal{T} k)=U^{p}k$ gives injectivity. 
Since $U\mathcal{T} k\in H^{4}_{\rm loc}(0,\infty)$ in the radial variable, $\mathcal{T} k$ has a $C^{3}$ representative there.

Since $\mathcal{P}^{-1}=\gamma^{-1}\mathcal{A}^{-1}$, for all $j,k\in L^{2}(\mu)$ we have
$$
 \frac{\mathcal{P}^{-1}(u^{p}k)}{u}=\mathcal{T} k
 \quad\text{and}\quad
 \int_{\R^{N}}jk\,u^{p+1}\dd x
 =\gamma^{(p+1)/(p-1)}|\mathbb{S}^{N-1}|\int_{0}^{\infty} jk\dd\mu.
$$

\smallskip\noindent\emph{The radial gap in spectral form.}
For $k$ in the invariant subspace
$L^{2}_{0}(\mu)=\{k\in L^{2}(\mu)\mid\overline{k}=0\}$, we have
$$
 \int_{0}^{\infty} r^{N-1}U^{p+1}\mathcal{T} k\dd r
 =\int_{0}^{\infty}\mathcal{T} k\dd\mu=0,\qquad
 J_{U}(U\mathcal{T} k)=\|\mathcal{T} k\|_{L^{2}(\mu)}^{2} .
$$
Thus $U\mathcal{T} k\in\mathscr{E}_{\rm rad}$. Completing the square gives
$$
 \begin{aligned}
 Q_{\mathcal{A}}(U\mathcal{T} k)&=\langle k,\mathcal{T} k\rangle_{L^{2}(\mu)},\\
 \|k\|_{L^{2}(\mu)}^{2}-\Lambda^{2}\|\mathcal{T} k\|_{L^{2}(\mu)}^{2}
 &=\|k-\Lambda\mathcal{T} k\|_{L^{2}(\mu)}^{2}\\
 &\quad+2\Lambda\big(Q_{\mathcal{A}}(U\mathcal{T} k)-\Lambda J_{U}(U\mathcal{T} k)\big).
 \end{aligned}
$$
By~\eqref{pi:eq:sharp} the last difference is a sum of three nonnegative integrals and vanishes precisely when $\mathcal{T} k\in\spanop\{g\}$.
Hence
$$
 \|\mathcal{T} k\|_{L^{2}(\mu)}\le\frac{1}{\Lambda}\|k\|_{L^{2}(\mu)},
 \qquad
 \text{with equality if and only if } k\in\spanop\{g\}.
$$
Indeed, equality forces $k=\Lambda\mathcal{T} k$, while \eqref{pi:eq:EL} gives $\mathcal{T} g=g/\Lambda$.
Using $L^{2}(\mu)=\spanop\{1\}\oplus L^{2}_{0}(\mu)$ and~\eqref{pi:eq:gap}, we obtain
$$
 \|\mathcal{T}|_{L^{2}_{0}(\mu)}\|=\frac{1}{\Lambda}<\frac{1}{p},
 \qquad
 \|\mathcal{T}\|=1,\qquad
 \ker(\mathcal{T}-I)=\spanop\{1\}.
$$
In particular, $\frac{1}{\Lambda}$ is a simple eigenvalue with eigenfunction $g$.

\smallskip\noindent\emph{Order on the half-line.}
We shall apply $\mathcal{T}$ both to $X$ and to indicators of balls.
The strict derivative inequality below holds even for data with jumps.

\begin{lemma}[Order and radial flux]\label{lem:order}
For $k\in L^{2}(\mu)$ let $F=\mathcal{T} k$ and $Z=MF'$. Then
$$
 \mathscr{B} Z=\mathcal{D}_{k}-\mathcal{D}_{F},\qquad
 Z(0+)=Z(+\infty)=0 .
$$
If $k$ has a nondecreasing representative and is not constant almost everywhere, then
\begin{equation}\label{eq:monotone-green}
 (\mathcal{T} k)'(r)>0\qquad\forall r>0 .
\end{equation}
\end{lemma}

\begin{proof}
Recall that $F\in C^{3}(0,\infty)$. 
Hence $Z\in C^{2}(0,\infty)$ and $\mathscr{B} Z$ is continuous.
Given $\psi\in C_{c}^{\infty}(0,\infty)$, take
$$
 \eta(r)=-\int_{r}^{\infty}\psi(s)\dd s,\qquad \eta'=\psi .
$$
As $\eta$ is constant near zero, $U\eta\in C_{c}^{\infty}(\R^{N})$
even if $\eta(0)\ne0$. Polarizing~\eqref{pi:eq:form} with $UF$
and $U\eta$ gives
$$
 \begin{aligned}
 \int_{0}^{\infty}(\mathscr{B} Z)\psi\dd r
 &=\int_{0}^{\infty}\left(\frac{Z'(M\psi)'}{M}+2zZ\psi\right)\dd r\\
 &=Q_{\mathcal{A}}(UF,U\eta)-\int_{0}^{\infty} F\eta\dd\mu\\
 &=\int_{0}^{\infty}(k-F)\eta\dd\mu
 =\int_{0}^{\infty}(\mathcal{D}_{k}-\mathcal{D}_{F})\psi\dd r .
 \end{aligned}
$$
In the last step we used $\overline{F}=\overline{k}$ and
$$
 (\mathcal{D}_{k}-\mathcal{D}_{F})'=n(F-k)\quad\text{a.e.},\qquad
 (\mathcal{D}_{k}-\mathcal{D}_{F})(0)=0 .
$$
Thus no integration constant arises. By continuity,
$\mathscr{B} Z=\mathcal{D}_{k}-\mathcal{D}_{F}$ on $(0,\infty)$.

Since $U(F-\overline{F})\in\mathscr{E}_{\rm rad}$,
the domain argument in Proposition~\ref{pi:pr:picone} gives
$Z=M(F-\overline{F})'\in\mathscr{V}$. In particular,
$$
 |Z(r)|^{2}\le\mathfrak{e}(Z)
 \min\left\{\int_{0}^{r} M\dd s,\int_{r}^{\infty} M\dd s\right\},
 \qquad Z(0+)=Z(\infty)=0 .
$$

Fix $r>0$ and a nondecreasing representative of $k$.
By positivity of the kernel on the ball and its complement,
and since $\mathcal{T}$ preserves means,
$$
 \chi=\mathbf{1}_{(0,r)},\qquad
 0<\mathcal{T}\chi<\mathcal{T}1=1\quad\text{a.e.},\qquad
 \int_{0}^{\infty}(\mathcal{T}\chi-\chi)\dd\mu=0 .
$$
By~\eqref{pi:eq:D} and self-adjointness,
$$
 \begin{aligned}
 \mathscr{B} Z(r)
 &=\langle F-k,\chi\rangle_{L^{2}(\mu)}
 =\langle k,\mathcal{T}\chi-\chi\rangle_{L^{2}(\mu)}\\
 &=\int_{0}^{\infty} (k(s)-k(r))\big(\mathcal{T}\chi(s)-\chi(s)\big)\dd\mu(s).
 \end{aligned}
$$
After subtraction of $k(r)$ both factors are a.e.\ nonpositive
for $s<r$ and nonnegative for $s>r$. The second is nonzero a.e., so the product
is positive on a set of positive measure unless $k$ is essentially
constant. In the nonconstant case a nonpositive interior minimum
would give
$$
 0<\mathscr{B} Z=-Z''+\frac{M'}{M} Z'+2zZ\le0 .
$$
Since $Z$ vanishes at both ends, $Z>0$ on $(0,\infty)$.
This proves~\eqref{eq:monotone-green}.
\end{proof}

\subsection{A strict improvement of both bounds}\label{sec:increment-gap}

For the comparison recall that
$$
 \begin{aligned}
 X&=-\frac{rU'}{U}, & \overline{X}&=\alpha=\frac{N}{p+1},
   & Y&=p\mathcal{T} X,\\
 M&=r^{N-1}U^{2}, & n&=MU^{p-1},
   & W&=\mathcal{D}_{X}=\frac{rn}{p+1}.
 \end{aligned}
$$
Here $\mathcal{D}_{F}(r)=\int_{0}^{r}(\overline{F}-F)\dd\mu$
and $\varepsilon_{U}=\inf_{r>0}\mathcal{R}_{U}(r)/W(r)$.
By~\eqref{eq:X-integrable}, $X\in L^{2}(\mu)$, so $Y\in L^{2}(\mu)$
and $UY=\mathcal{A}^{-1}(pU^{p}X)\in H^{4}_{\rm rad}(\R^{N})$.
Equivalently, $uY$ is the unique solution of
$$
 \mathcal{P}(uY)=pu^{p}X,\qquad uY\in H^{4}_{\rm rad}(\R^{N}).
$$
Here $u^{p}X\in L^{2}(\R^{N})$ by the estimate in
Section~\ref{pa:sec:green}. Uniqueness follows from the positive
symbol of $\mathcal{P}$, and $Y$ is smooth by local elliptic regularity.

\Needspace{13\baselineskip}
\begin{proposition}[Strict bounds in terms of the profile]\label{prop:increment-gap}
For the functions $X,Y$ above one has
\begin{equation}\label{eq:Y-comparison}
 Y=X+4-2\Psi,\qquad 0<Y'(r)<X'(r)\quad\forall r>0 .
\end{equation}
With the subscript indicating the comparison function $X$, set
$$
 B_{X}=\sup_{r>0}\frac{\mathcal{D}_{Y}(r)}{W(r)},\qquad
 A_{X}=\sup_{r>0}\frac{Y'(r)}{X'(r)} .
$$
Then
\begin{equation}\label{eq:metric-bound}
 0<\frac{p}{\Lambda}<B_{X}
 <\min\left\{A_{X},\frac{p}{p+\varepsilon_{U}}\right\}<1 .
\end{equation}
Moreover,
$$
 A_{X}=\sup_{0<r<s}
 \frac{Y(s)-Y(r)}{X(s)-X(r)}
 =1-2\inf_{r>0}\frac{\Psi'(r)}{X'(r)}<1 .
$$
\end{proposition}

\begin{proof}
Steps~1--6 give $0<Y'<X'$ and control $Y'/X'$ at both endpoints.
For the strict bounds in~\eqref{eq:metric-bound} we average increments
across each radius in Step~7 and use duality with indicators of balls
in Step~8.

\emph{Step 1. Dilation of the fourth-order profile.}
By~\eqref{eq:power-decay-assumption},
$UX=-x\cdot\nabla U\in H^{4}_{\rm rad}(\R^{N})$. Applying
\eqref{pi:eq:polar} to $X$ and using~\eqref{pi:eq:key},
$W'=n(\alpha-X)$ and~\eqref{pi:eq:R-derivative} gives
$$
 \begin{aligned}
 r^{N-1}U\mathcal{A}(UX)
 &=nX-\big(\mathscr{B}(MX')\big)'\\
 &=nX-(p-1)n(\alpha-X)-\tau_{p} n+4M(cz-d^{2})\\
 &=(pX-4)n+4M(cz-d^{2}) ,
 \end{aligned}
$$
where $(p-1)\alpha+\tau_{p}=4$. Since $H=zU=(-\Delta+c)U$,
$c+d=b_{0}$ and $c-d=a_{0}$,
$$
 \begin{aligned}
 2(cz-d^{2})U&=a_{0}(H+dU)+b_{0}(H-dU)\\
 &=a_{0}(-\Delta+b_{0})U+b_{0}(-\Delta+a_{0})U .
 \end{aligned}
$$
Thus
$$
 \mathcal{A}(UX)=pU^{p}X-4U^{p}
       +2a_{0}(-\Delta+b_{0})U+2b_{0}(-\Delta+a_{0})U .
$$
Apply $\mathcal{A}^{-1}=S_{a_{0}}S_{b_{0}}$ in $L^{2}(\R^{N})$. Cancelling
the corresponding factors and using $\mathcal{A}^{-1}U^{p}=U$
and $\mathcal{A}^{-1}(pU^{p}X)=UY$ gives
$$
 UX=UY-4U+2(a_{0}S_{a_{0}}+b_{0}S_{b_{0}})U,\qquad Y=X+4-2\Psi .
$$

\par\Needspace{6\baselineskip}
\smallskip\noindent\emph{Step 2. Monotonicity and flux.}
By Lemma~\ref{lem:log-radius}, $X'>0$. Hence~\eqref{eq:monotone-green}
and~\eqref{eq:resolvent-slope} give
$$
 Y'=p(\mathcal{T} X)'>0,\qquad X'-Y'=2\Psi'>0
 \quad\forall r>0 .
$$
This proves~\eqref{eq:Y-comparison}. Lemma~\ref{lem:order} with
datum $pX$ also gives
$$
 \overline{Y}=p\alpha,\qquad
 \mathscr{B} (MY')=pW-\mathcal{D}_{Y} .
$$

\smallskip\noindent\emph{Step 3. The quotient at the origin.}
Since $X-Y=2\Psi-4$, it suffices to compare the second derivatives
of $X$ and $\Psi$ at zero. The heat kernel bounds in the proof of
Lemma~\ref{nd:lem:flux} justify differentiation under the integral
at zero. Since $\partial_{rr}\mathcal{Q}(\theta,0)>0$ for every
$\theta>0$, we have
$$
 \begin{aligned}
 \eta_{s}''(0)&=\int_{0}^{\infty} e^{-s\theta}
                \partial_{rr}\mathcal{Q}(\theta,0)\dd\theta>0
                         &&\forall s\in\{a_{0},b_{0}\},\\
 \Psi''(0)&=a_{0}\eta_{a_{0}}''(0)+b_{0}\eta_{b_{0}}''(0)>0 .
 \end{aligned}
$$
By evenness and~\eqref{eq:X-zero},
$$
 X'(0)=\Psi'(0)=0,\qquad X''(0)=\frac{2(w(0)-a_{0})}{N}>0 ,
$$
where $w(0)>a_{0}$ by Step~5 of Lemma~\ref{lem:log-radius}.
Consequently,
\begin{equation}\label{eq:ratio-origin}
 \lim_{r\downarrow0}\frac{Y'(r)}{X'(r)}
 =1-\frac{2\Psi''(0)}{X''(0)}
 =1-\frac{N\Psi''(0)}{w(0)-a_{0}}<1 .
\end{equation}

\smallskip\noindent\emph{Step 4. Boundedness of $Y$.}
To compare $S_{a_{0}}(pU^{p}X)$ with $S_{a_{0}}U^{p}$, choose
$$
 \frac{\sqrt{a_{0}}}{p}<\eta<\sqrt{a_{0}}
 \quad\text{and}\quad \sqrt{a_{0}}<\lambda<p\eta .
$$
By~\eqref{eq:power-decay-assumption} and $U'<0$,
$$
 0\le pU^{p} X=-prU^{p-1}U'
 \le C r e^{-p\eta r}\le C' e^{-\lambda r}
 \qquad\forall r>0 .
$$
Fix $R\ge 2(N-1)\lambda/(\lambda^{2}-a_{0})$. For $r\ge R$ we have
$$
 (-\Delta+a_{0})(-e^{-\lambda r})
 =\left(\lambda^{2}-a_{0}-\frac{(N-1)\lambda}{r}\right)e^{-\lambda r}
 \ge\frac{\lambda^{2}-a_{0}}{2}e^{-\lambda r}.
$$
Put $C_{1}=2C'/(\lambda^{2}-a_{0})$. By continuity and strict positivity
of $S_{a_{0}}U^{p}$ we can choose $C_{2}>0$ so that
$$
 W_{1}=C_{2} S_{a_{0}} U^{p}-C_{1}e^{-\lambda r}-S_{a_{0}}(pU^{p} X)\ge0
 \qquad\forall r\in[0,R] .
$$
Since $\Phi_{a_{0}}\in L^{1}(\R^{N})$ and both $pU^{p} X$ and $U^{p}$ vanish at
infinity, $W_{1}(r)\to0$ as $r\to\infty$. On the exterior interval,
$$
 (-\Delta+a_{0})W_{1}\ge C_{2}U^{p}+
 \bigg(C_{1}\frac{\lambda^{2}-a_{0}}{2}-C'\bigg)e^{-\lambda r}
 =C_{2} U^{p}>0\qquad\forall r>R .
$$
A negative minimum on $[R,\infty)$ would be interior, which
is impossible. Thus $0\le S_{a_{0}}(pU^{p} X)\le C_{2} S_{a_{0}}U^{p}$. Positivity of $S_{b_{0}}$
now gives
$$
 0\le UY=S_{b_{0}} S_{a_{0}}(pU^{p} X)\le C_{2} S_{b_{0}} S_{a_{0}} U^{p}=C_{2} U ,
 \qquad 0\le Y\le C_{2} .
$$

\par\Needspace{13\baselineskip}
\smallskip\noindent\emph{Step 5. A lower bound for $X'$ at infinity.}
We average the potential after removing the radial first derivative.
Set
$$
 v=r^{\frac{N-1}{2}}U=\sqrt{M},\qquad h=-\frac{v'}{v},
 \qquad b_{N}=\frac{(N-1)(N-3)}{4} .
$$
Since $U''+\frac{N-1}{r}U'=(a_{0}-w)U$, we have
$$
 v''=V_{\infty} v,\qquad V_{\infty}=a_{0}-w+\frac{b_{N}}{r^{2}},
 \qquad h=-\frac{U'}{U}-\frac{N-1}{2r} .
$$
In particular,
\begin{equation}\label{eq:L-slope}
 X=\frac{N-1}{2}+rh,\qquad X'=h+rh'.
\end{equation}
By Step~5 of Lemma~\ref{lem:log-radius}, $w$ decreases and is
eventually strictly below $a_{0}$. Hence $a_{0}-w$ is bounded away from
zero on a tail. Since $\frac{b_{N}}{r^{2}}\to0$, we can choose a possibly larger $R>0$ and
$\ell_{0},B>0$ such that
$$
 \ell_{0}^{2}\le V_{\infty}(r)\le B\qquad\forall r\ge R .
$$
By~\eqref{eq:power-decay-assumption}, $v,v'\to0$ at infinity.
Thus $v''>0$ implies $v'<0$ on $[R,\infty)$. For each
$r\ge R$ define a probability measure on $[r,\infty)$ by
$$
 \dd\rho_{r}(s)=-\frac{M'(s)}{M(r)}\dd s .
$$
Integrating $((v')^{2})'=V_{\infty} M'$ gives
$$
 \begin{aligned}
 (v'(r))^{2}&=-\int_{r}^{\infty} V_{\infty}(s)M'(s)\dd s,\\
 h(r)^{2}&=\int_{r}^{\infty} V_{\infty}(s)\dd\rho_{r}(s),
 \qquad \ell_{0}\le h(r)\le\sqrt{B} .
 \end{aligned}
$$
Integrating $h\ge\ell_{0}$ and using Tonelli's theorem gives
$$
 \begin{aligned}
 \rho_{r}([s,\infty))&=\frac{M(s)}{M(r)}
 =\exp\left(-2\int_{r}^{s} h(t)\dd t\right)\le e^{-2\ell_{0}(s-r)}\quad\forall s\ge r, \\
 \int_{r}^{\infty}(s-r)\dd\rho_{r}(s)
 &=\int_{r}^{\infty}\rho_{r}([t,\infty))\dd t\le\frac{1}{2\ell_{0}}.
 \end{aligned}
$$
Since $w$ decreases, writing $b_{N}^{+}=\max\{b_{N},0\}$ we have
$$
 V_{\infty}(s)-V_{\infty}(r)
 \ge-2b_{N}^{+}\int_{r}^{s} t^{-3}\dd t
 \ge-\frac{2b_{N}^{+}}{r^{3}}(s-r)\qquad\forall s\ge r .
$$
Averaging this inequality in the Riccati equation yields
$$
 h'(r)=h(r)^{2}-V_{\infty}(r)
 =\int_{r}^{\infty}\big(V_{\infty}(s)-V_{\infty}(r)\big)\dd\rho_{r}(s)
 \ge-\frac{b_{N}^{+}}{\ell_{0}r^{3}}.
$$
By~\eqref{eq:L-slope} we conclude that
\begin{equation}\label{eq:lower-X-tail}
 X'(r)\ge \ell_{0}-\frac{b_{N}^{+}}{\ell_{0}r^{2}}\ge\frac{\ell_{0}}{2}
 \qquad\forall r\ge\!\!\begin{array}[t]{l}\max\left\{R,\frac{\sqrt{2b_{N}^{+}}}{\ell_{0}}\right\} \end{array}.
\end{equation}

\par\Needspace{7\baselineskip}
\smallskip\noindent\emph{Step 6. The quotient at infinity.}
By Steps~2 and~4, $Y$ increases to a finite limit.
For $r\ge R$, $(-\Delta+a_{0})U=wU$ and Step~5 give
$$
 \begin{aligned}
 0\le\frac{S_{b_{0}}(pU^{p} X)}{U}&=\frac{(-\Delta+a_{0})(UY)}{U}
 =-Y''+2hY'+wY,\\
 Y''&\le 2\sqrt{B}\,Y'+w(0)C_{2} .
 \end{aligned}
$$
Since $Y$ has a finite limit, $Y(r)-Y(r-1)\to0$.
For $r\ge R+1$ and $0<\delta\le1$, the mean value theorem
followed by integration gives $s\in(r-\delta,r)$ with
$$
 \begin{aligned}
 Y'(s)&=\frac{Y(r)-Y(r-\delta)}{\delta}
      \le\frac{Y(r)-Y(r-1)}{\delta},\\
 0<Y'(r)&\le Y'(s)+2\sqrt{B}\,\big(Y(r)-Y(s)\big)+w(0)C_{2}(r-s)\\
 &\le\left(\frac{1}{\delta}+2\sqrt{B}\right)\big(Y(r)-Y(r-1)\big)
        +w(0)C_{2}\delta .
 \end{aligned}
$$
For large $r$ take $\delta=\sqrt{Y(r)-Y(r-1)}$. Then
$$
 0<Y'(r)\le(1+w(0)C_{2})\delta+2\sqrt{B}\,\delta^{2}\longrightarrow0 .
$$
By~\eqref{eq:lower-X-tail},
\begin{equation}\label{eq:ratio-infty}
 \lim_{r\to\infty}\frac{Y'(r)}{X'(r)}=0 .
\end{equation}
By~\eqref{eq:ratio-origin} and~\eqref{eq:ratio-infty}, $Y'/X'$ extends
continuously to both ends with values below one. Thus~\eqref{eq:Y-comparison}
gives
$$
 0<A_{X}=\sup_{r>0}\frac{Y'(r)}{X'(r)}
 =1-2\inf_{r>0}\frac{\Psi'(r)}{X'(r)}<1 .
$$
Cauchy's mean value theorem gives, for each $0<r<s$ and some $t\in(r,s)$,
$$
 \frac{Y(s)-Y(r)}{X(s)-X(r)}
 =\frac{Y'(t)}{X'(t)}\le A_{X},\qquad
 \lim_{s\downarrow r}\frac{Y(s)-Y(r)}{X(s)-X(r)}
 =\frac{Y'(r)}{X'(r)} .
$$
Thus the supremum over increments is also $A_{X}$.
The distance $|X(s)-X(r)|$ is the half-line analogue of the path
metric induced by an increasing coordinate on a finite chain
in Salez~\cite{Salez}.

\smallskip\noindent\emph{Step 7. From derivatives to centered primitives.}
By definition $A_{X} X-Y$ is nondecreasing.
By~\eqref{eq:ratio-infty} there exists $R>0$ such that
$$
 (A_{X} X-Y)'(t)=X'(t)\left(A_{X}-\frac{Y'(t)}{X'(t)}\right)
 \ge\frac{A_{X}}{2}X'(t)>0\qquad\forall t>R.
$$
For $f\in L^{1}(\mu)$, antisymmetry on $(0,r)^{2}$ gives, as in
Proposition~\ref{pi:pr:picone},
$$
 \mathcal{D}_{f}(r)=
 \frac{\displaystyle\int_{0}^{r}\!\!\int_{r}^{\infty}
             \big(f(t)-f(s)\big)\dd\mu(t)\dd\mu(s)}
      {\displaystyle\int_{0}^{\infty}\dd\mu}
 \qquad\forall r>0 .
$$
For $A_{X} X-Y$ the integrand is nonnegative and is positive
when $0<s<r$ and $t>\max\{r,R\}$. For $Y$ it is positive throughout. Since $\mathcal{D}$ is linear and $\mathcal{D}_{X}=W$, we obtain
$$
 \mathcal{D}_{Y}(r)>0,\qquad
 A_{X} W(r)-\mathcal{D}_{Y}(r)>0
 \quad\forall r>0 .
$$

To pass to the supremum we estimate $(A_{X} W-\mathcal{D}_{Y})/W$ at
both ends. Since $W=rn/(p+1)$, for every $f\in L^{2}(\mu)$ continuous at zero,
$$
 \lim_{r\downarrow0}\frac{\mathcal{D}_{f}(r)}{r^{N}}
 =\frac{U(0)^{p+1}}{N}\big(\overline{f}-f(0)\big),\qquad
 \lim_{r\downarrow0}\frac{\mathcal{D}_{f}(r)}{W(r)}
 =\frac{\overline{f}-f(0)}{\alpha} .
$$
In particular,
$$
 \lim_{r\downarrow0}\frac{A_{X} W(r)-\mathcal{D}_{Y}(r)}{W(r)}
 =\frac{A_{X}(\alpha-X(0))-(\overline{Y}-Y(0))}{\alpha}>0
$$
by the strict increase of $A_{X} X-Y$ on $(R,\infty)$.

At infinity, $Y$ increases to a finite limit strictly greater than
$\overline{Y}$, whereas $X\to\infty$ by~\eqref{eq:lower-X-tail}.
Thus for each $\epsilon>0$ and all sufficiently large $s$,
$$
 0\le Y(s)-\overline{Y}\le \epsilon\big(X(s)-\alpha\big).
$$
By~\eqref{pi:eq:D}, for all large $r$,
$$
 0<\frac{\mathcal{D}_{Y}(r)}{W(r)}
 =\frac{\int_{r}^{\infty} (Y-\overline{Y})\dd\mu}
        {\int_{r}^{\infty} (X-\alpha)\dd\mu}\le\epsilon .
$$
It follows that
$$
 \lim_{r\to\infty}\frac{\mathcal{D}_{Y}(r)}{W(r)}=0,\qquad
 \lim_{r\to\infty}\frac{A_{X} W(r)-\mathcal{D}_{Y}(r)}{W(r)}=A_{X}>0 .
$$
Since the latter quotient has a positive minimum on each compact
interior interval,
$$
 A_{X}-B_{X}
 =\inf_{r>0}\frac{A_{X} W(r)-\mathcal{D}_{Y}(r)}{W(r)}>0 ,
 \qquad 0<B_{X}<A_{X}<1 .
$$

Since $Y\in C^{3}(0,\infty)\cap L^{2}(\mu)$ and $Y'>0$, we may
apply~\eqref{pi:eq:four} to $Y$ with $\lambda=\frac{p}{B_{X}}-1>0$.
Indeed, the flux identity of Step~2 gives
$$
 \begin{aligned}
 \mathscr{B}(MY')-\left(\frac{p}{B_{X}}-1\right)\mathcal{D}_{Y}
 &=pW-\frac{p}{B_{X}}\mathcal{D}_{Y}\\
 &=pW\left(1-\frac{\mathcal{D}_{Y}}{B_{X}\,W}\right)\ge0 .
 \end{aligned}
$$
Since $\mathcal{D}_{Y}/W\to0$, the remainder is positive on a tail.
Proposition~\ref{pi:pr:picone} yields
\begin{equation}\label{pi:eq:trial-Y}
 \Lambda>\frac{p}{B_{X}},
 \qquad \frac{p}{\Lambda}<B_{X}.
\end{equation}
We next compare~\eqref{pi:eq:trial-Y} with~\eqref{pi:eq:gap}.

\par\Needspace{10\baselineskip}
\smallskip\noindent\emph{Step 8. Duality with indicators of balls.}
By~\eqref{pi:eq:eps} and~\eqref{eq:remainder-tail},
$\mathcal{R}_{U}-\varepsilon_{U} W\ge0$ and
$\mathcal{R}_{U}/W-\varepsilon_{U}\to\infty$ at infinity.
We shall integrate the nonnegative difference against a strictly positive weight. For each $R>0$ set
$$
 \theta_{R}=\mathcal{T}\mathbf{1}_{(0,R)},\qquad
 U\theta_{R}=\mathcal{A}^{-1}(U^{p}\mathbf{1}_{B_{R}}) .
$$
Since $\Gamma>0$ is integrable and $U^{p}$ bounded, convolution
on the ball and its complement gives continuous, strictly positive
functions with sum $U$. Thus $0<\theta_{R}<1$. By~\eqref{eq:monotone-green},
$$
 -\theta_{R}'(s)=(\mathcal{T}\mathbf{1}_{[R,\infty)})'(s)>0
 \quad\forall s>0,\qquad \int_{0}^{\infty}|\theta_{R}'(s)|\dd s\le1 .
$$
For $f\in L^{2}(\mu)$, preservation of means and self-adjointness
of $\mathcal{T}$ yield
$$
 \begin{aligned}
 \mathcal{D}_{\mathcal{T} f}(R)
 &=\int_{0}^{\infty} \mathbf{1}_{(0,R)}\mathcal{T}(\overline{f}-f)\dd\mu\\
 &=\int_{0}^{\infty}\theta_{R}(s)\mathcal{D}_{f}'(s)\dd s
 =\int_{0}^{\infty}\mathcal{D}_{f}(s)|\theta_{R}'(s)|\dd s .
 \end{aligned}
$$
Integration by parts is valid since $\mu$ is finite,
$\mathcal{D}_{f}'=n(\overline{f}-f)\in L^{1}(0,\infty)$ and
$\mathcal{D}_{f}$ vanishes at both ends. Taking $f=pX$ gives
$$
 \mathcal{D}_{Y}(R)=p\int_{0}^{\infty} W(s)|\theta_{R}'(s)|\dd s .
$$

For $W$ we center the dilation mode. By Step~1 and~\eqref{pi:eq:key},
$$
 U(X-\alpha)\in H^{4}_{\rm rad}(\R^{N}),\qquad
 pW+\mathcal{R}_{U}=W+\mathscr{B}(MX') .
$$
Applying~\eqref{pi:eq:polar} to $X$ and using $W'=n(\alpha-X)$, we
obtain for $s>0$
$$
 \begin{aligned}
 -(pW+\mathcal{R}_{U})'&=-W'-\big(\mathscr{B}(MX')\big)'\\
    &=n(X-\alpha)+s^{N-1}U\mathcal{A}(UX)-nX\\
    &=s^{N-1}U\big(\mathcal{A}(UX)-\alpha U^{p}\big)
     =s^{N-1}U\mathcal{A}\big(U(X-\alpha)\big) .
 \end{aligned}
$$
Both $W$ and $\mathcal{R}_{U}$ vanish at the endpoints. Moreover,
$$
 \int_{0}^{\infty} |(pW+\mathcal{R}_{U})'(s)|\dd s
 \le\frac{1}{|\mathbb{S}^{N-1}|}\|U\|_{L^{2}(\R^{N})}
                       \|\mathcal{A}\big(U(X-\alpha)\big)\|_{L^{2}(\R^{N})}<\infty .
$$
Since $U\theta_{R}\in H^{4}_{\rm rad}(\R^{N})$ and
$\mathcal{A}(U\theta_{R})=U^{p}\mathbf{1}_{B_{R}}$, self-adjointness of
$\mathcal{A}$ followed by integration by parts gives
$$
 \begin{aligned}
 W(R)&=-\frac{1}{|\mathbb{S}^{N-1}|}\int_{B_{R}} U^{p+1}(X-\alpha)\dd x
 =-\frac{1}{|\mathbb{S}^{N-1}|}\int_{\R^{N}} U\theta_{R}\,\mathcal{A}\big(U(X-\alpha)\big)\dd x\\
 &=\int_{0}^{\infty} (pW+\mathcal{R}_{U})'(s)\theta_{R}(s)\dd s
 =\int_{0}^{\infty}\big(pW(s)+\mathcal{R}_{U}(s)\big)|\theta_{R}'(s)|\dd s .
 \end{aligned}
$$
The two formulas have the same weight $|\theta_{R}'|$. Subtraction gives
$$
 W(R)-\frac{p+\varepsilon_{U}}{p}\mathcal{D}_{Y}(R)
 =\int_{0}^{\infty} \big(\mathcal{R}_{U}(s)-\varepsilon_{U} W(s)\big)|\theta_{R}'(s)|\dd s>0
 \qquad\forall R>0 .
$$
Indeed, $\mathcal{R}_{U}-\varepsilon_{U} W$ is positive on a tail and $|\theta_{R}'|$ is positive
everywhere on $(0,\infty)$.

To retain strictness after division by $W(R)$ we need a lower
bound of order $R^{N}$ near zero. Since $\mathcal{A}\Gamma=\delta_{0}$,
$\Gamma$ is smooth away from zero. For fixed $s>0$ and any unit
vector $e$, taking $R<s/2$ gives
$$
 \lim_{R\downarrow0}\frac{\theta_{R}(s)}{R^{N}}
 =\lim_{R\downarrow0}
 \frac{\int_{B_{R}}\Gamma(se-y)U(y)^{p}\dd y}{R^{N}U(s)}
 =|B_{1}|U(0)^{p}\frac{\Gamma(s)}{U(s)} .
$$
The limit shows that $\Gamma/U$ is nonincreasing. Constancy on
any nontrivial interval would imply $\Gamma=c_{*}U$ with $c_{*}>0$
on an open annulus, where
$$
 0=\mathcal{A}\Gamma=c_{*}\mathcal{A}U=c_{*}U^{p}>0 .
$$
Hence $\Gamma/U$ is strictly decreasing.

Fix $0<s_{1}<s_{2}$ in the tail where $\mathcal{R}_{U}-\varepsilon_{U} W>0$ and set
$e_{*}=\min_{[s_{1},s_{2}]}(\mathcal{R}_{U}-\varepsilon_{U} W)>0$. Integrating on this fixed interval
before passing to the limit gives
$$
 \begin{aligned}
 W(R)-\frac{p+\varepsilon_{U}}{p}\mathcal{D}_{Y}(R)
 &\ge e_{*}\int_{s_{1}}^{s_{2}}|\theta_{R}'(s)|\dd s\\
 &=e_{*}\big(\theta_{R}(s_{1})-\theta_{R}(s_{2})\big).
 \end{aligned}
$$
Only the two pointwise limits at $s_{1},s_{2}$ are now needed.
Since $W(R)/R^{N}\to U(0)^{p+1}/(p+1)$, we obtain
$$
 \begin{aligned}
 &\liminf_{R\downarrow0}
 \left(1-\frac{p+\varepsilon_{U}}{p}\frac{\mathcal{D}_{Y}(R)}{W(R)}\right)\\
 &\qquad\ge\frac{(p+1)e_{*}|B_{1}|}{U(0)}
 \left(\frac{\Gamma(s_{1})}{U(s_{1})}-\frac{\Gamma(s_{2})}{U(s_{2})}\right)>0 .
 \end{aligned}
$$
By Step~7 the normalized difference tends to one at infinity.
Continuity and strict positivity on compact interior intervals now give
$$
 1-\frac{p+\varepsilon_{U}}{p}B_{X}
 =\inf_{R>0}\left(1-\frac{p+\varepsilon_{U}}{p}\frac{\mathcal{D}_{Y}(R)}{W(R)}\right)>0 .
$$
Thus $B_{X}<p/(p+\varepsilon_{U})$, completing the proof
of~\eqref{eq:metric-bound}.
\end{proof}

For the sharp constant in~\eqref{eq:intro-optimal-quotient},
Proposition~\ref{prop:increment-gap} thus gives
\begin{equation}\label{eq:quantitative-bound}
 \begin{aligned}
 1-\frac{p}{\Lambda}
 &>1-B_{X}
   >\max\left\{1-A_{X},\frac{\varepsilon_{U}}{p+\varepsilon_{U}}\right\},\\
 1-A_{X}&=2\inf_{r>0}\frac{\Psi'(r)}{X'(r)}>0 .
 \end{aligned}
\end{equation}

For $N\ge5$, $1-B_{X}\to0$ as $p\uparrow p_{S}(N)$.
Indeed, Step~7 and~\eqref{eq:Y-comparison} give
$$
 \lim_{r\downarrow0}\frac{\mathcal{D}_{Y}(r)}{W(r)}
 =\frac{p\alpha-Y(0)}{\alpha}
 =\frac{p\alpha-4+2\Psi(0)}{\alpha} .
$$
Since $\tau_{p}=4-(p-1)\alpha$ and $\Psi(0)>0$,
$$
 0<1-B_{X}\le\frac{\tau_{p}-2\Psi(0)}{\alpha}
 <\frac{\tau_{p}}{\alpha}\longrightarrow0 ,
$$
as $\alpha\to(N-4)/2>0$ and $\tau_{p}=4-N+2\alpha\to0$.
This estimate leaves the limit of the sharp constant undetermined.

\smallskip\noindent\emph{A variational formula for the sharp radial constant.}
For $F$ in the class $\mathcal{F}_{*}$ of~\eqref{pi:eq:barta} put
$G=\mathcal{T} F=u^{-1}\mathcal{P}^{-1}(u^{p}F)$. Then
$$
 \frac{p}{\Lambda}
 \le B_{F}:=\sup_{r>0}\frac{p\mathcal{D}_{G}(r)}{\mathcal{D}_{F}(r)}
 \le A_{F}:=\sup_{r>0}\frac{pG'(r)}{F'(r)} ,
$$
allowing infinite suprema. Indeed, Lemma~\ref{lem:order} gives
$$
 G\in\mathcal{F}_{*},\qquad \mathscr{B}(MG')=\mathcal{D}_{F}-\mathcal{D}_{G} .
$$
Barta's formula~\eqref{pi:eq:barta} gives
$$
 \Lambda\ge 1+\inf_{r>0}\frac{\mathscr{B}(MG')(r)}{\mathcal{D}_{G}(r)}
 =\inf_{r>0}\frac{\mathcal{D}_{F}(r)}{\mathcal{D}_{G}(r)}
 =\frac{p}{B_{F}},\qquad p/\infty:=0 .
$$
If $A_{F}<\infty$, then $A_{F} F-pG$ is nondecreasing. The double
integral in Step~7 gives
$$
 p\mathcal{D}_{G}(r)\le A_{F}\mathcal{D}_{F}(r)\quad\forall r>0,\qquad
 B_{F}\le A_{F} .
$$
Since $Y=p\mathcal{T} X$ and $\mathcal{D}_{X}=W$, taking $F=X$
recovers $B_{X}$ and $A_{X}$ in Proposition~\ref{prop:increment-gap}.
For $F=g$, the identity $\mathcal{T} g=\frac{g}{\Lambda}$ gives
$B_{g}=A_{g}=\frac{p}{\Lambda}$.
It follows that
$$
 1-\frac{p}{\Lambda}
 =1-\min_{F\in\mathcal{F}_{*}} B_{F}
 =\max_{F\in\mathcal{F}_{*}}\inf_{r>0}
     \frac{(F-p\mathcal{T} F)'(r)}{F'(r)} .
$$
Equality $A_{F}=p/\Lambda$ implies $B_{F}=p/\Lambda$, which in turn
forces $G$ to maximize~\eqref{pi:eq:barta}. Hence $G=sg+t$ with
$s>0$, $t\in\R$. By injectivity,
$$
 \mathcal{T} F=sg+t=\mathcal{T}(\Lambda sg+t)
 \quad\Longrightarrow\quad F=\Lambda sg+t .
$$
Conversely, every positive multiple of $g$ plus a constant attains
both extrema.

For related quotients see Djellout and Wu~\cite[(1.6), Remark~2.2]{DjelloutWu}
for one-dimensional diffusions and Salez~\cite[preprint, Theorem~1]{Salez}
for finite monotone chains. Replacing $F$ by $F-\overline{F}$
leaves both quotients unchanged. Thus $A_{F}$ is a Collatz--Wielandt
bound for $p\mathcal{T}$ on $L^{2}_{0}(\mu)$ ordered by the cone
of nondecreasing functions
(cf.~\cite[Corollary~7.7]{GlueckMironchenko}).

\subsection{A contraction criterion}\label{sec:contraction}

The dilation identity also gives a direct proof of $\Lambda>p$.
It suffices to control the increments of the iterates by a
telescoping sum. This argument requires no endpoint estimates
for $Y'/X'$.

\begin{lemma}\label{lem:contraction}
Let $\mu$ be a finite measure with positive density on $(0,\infty)$.
Suppose that a compact self-adjoint operator $K$ on real
$L^{2}(\mu)$ preserves both the mean-zero subspace $L^{2}_{0}(\mu)$
and the cone of nondecreasing functions. If some nondecreasing
$F\in L^{2}(\mu)$ satisfies
$$
 Z=F-K F\in C^{1}(0,\infty)
 \quad\text{and}\quad Z'(r)>0\quad\forall r>0 ,
$$
then $\|K|_{L^{2}_{0}(\mu)}\|<1$.
\end{lemma}

\begin{proof}
Normalize $\mu$ to have mass one for this proof. For a related
variance argument see Ollivier~\cite[preprint, proof of Proposition~29]{Ollivier}.
Given $h\in C_{c}^{\infty}(0,\infty)$ put $f=h-\overline{h}$.
Since $Z'>0$ and $h'$ has compact support,
$$
 A=1+\sup_{r>0}\frac{|h'(r)|}{Z'(r)}<\infty,\qquad
 (AZ\pm f)'=AZ'\pm h'\ge0 .
$$
Choose nondecreasing representatives of $K^{j}(AZ\pm f)$ and $K^{j}F$ for all integers $j\ge0$. Outside a single null set the countably many identities
$$
 K^{j}(AZ\pm f)=AK^{j} Z\pm K^{j} f,\qquad
 K^{j} Z=K^{j} F-K^{j+1}F
$$
hold simultaneously. For $0<r<s$ outside this set write $\delta v=v(s)-v(r)$. 
Using both signs and telescoping gives, for every integer $m\ge0$,
$$
 \begin{aligned}
 |\delta(K^{j} f)|
 &\le A\delta(K^{j} Z)\qquad\forall j\ge0 ,\\
 \sum_{j=0}^{m}|\delta(K^{j} f)|
 &\le A\sum_{j=0}^{m}\delta(K^{j} Z)
 =A\delta(F-K^{m+1}F)\le A\delta F .
 \end{aligned}
$$
The last inequality uses $\delta(K^{m+1}F)\ge0$.
By symmetry, for every $v\in L^{2}(\mu)$,
$$
 \int_{0<r<s}|v(s)-v(r)|^{2}\dd\mu(r)\dd\mu(s)
 =\|v\|_{2}^{2}-\overline{v}^{\,2}=\|v-\overline{v}\|_{2}^{2} .
$$
As $K^{j} f\in L^{2}_{0}(\mu)$ for all $j\ge0$, it follows that
$$
 \sum_{j=0}^{m}\|K^{j} f\|_{2}^{2}
 \le\int_{0<r<s}\bigg(\sum_{j=0}^{m}|\delta(K^{j} f)|\bigg)^{2}
 \dd\mu(r)\dd\mu(s)\le A^{2}\|F-\overline{F}\|_{2}^{2} .
$$
If the restricted norm were at least one, compact self-adjointness would give
$$
 v\in L^{2}_{0}(\mu),\qquad \|v\|_{2}=1,\qquad
 K v=\lambda v,\qquad |\lambda|\ge1 .
$$
Yet for every $h\in C_{c}^{\infty}(0,\infty)$,
$$
 |\langle h,v\rangle|=|\langle f,v\rangle|
 \le|\lambda|^{j}|\langle f,v\rangle|
 =|\langle K^{j} f,v\rangle|
 \le\|K^{j} f\|_{2}\longrightarrow0 .
$$
Density gives $v=0$, a contradiction.
\end{proof}

Return to $\dd\mu=r^{N-1}U^{p+1}\dd r$ and take $K=p\mathcal{T}$.
It is compact and self-adjoint and preserves the cone by Lemma~\ref{lem:order} and $\mathcal{T}1=1$, which covers constant data. 
Since $\mathcal{T}$ preserves means,
$$
 \overline{K h}=p\overline{h}\quad\forall h\in L^{2}(\mu),
 \qquad K\big(L^{2}_{0}(\mu)\big)\subset L^{2}_{0}(\mu) .
$$
Take $F=X$ by Lemma~\ref{lem:log-radius} and~\eqref{eq:X-integrable}.
Step~1 of Proposition~\ref{prop:increment-gap} and~\eqref{nd:eq:flux-signs} give
$$
 X-p\mathcal{T} X=2\Psi-4,\qquad (X-p\mathcal{T} X)'=2\Psi'>0 .
$$
Hence $p\|\mathcal{T}|_{L^{2}_{0}(\mu)}\|<1$ by Lemma~\ref{lem:contraction}.

For $\phi=Uh\in\mathscr{E}_{\rm rad}\setminus\{0\}$ we have
$h\in L^{2}_{0}(\mu)$ and
$$
 Q_{\mathcal{A}}(\phi,U\mathcal{T} h)=\int_{0}^{\infty} r^{N-1}U^{p} h\phi\dd r
 =\|h\|_{L^{2}(\mu)}^{2}=J_{U}(\phi) .
$$
Cauchy--Schwarz for the energy form gives
$$
 \begin{aligned}
 J_{U}(\phi)^{2}=Q_{\mathcal{A}}(\phi,U\mathcal{T} h)^{2}
 &\le Q_{\mathcal{A}}(\phi)\langle h,\mathcal{T} h\rangle_{L^{2}(\mu)}\\
 &\le Q_{\mathcal{A}}(\phi)\|\mathcal{T}|_{L^{2}_{0}(\mu)}\|J_{U}(\phi).
 \end{aligned}
$$
Taking the supremum of $J_{U}(\phi)/Q_{\mathcal{A}}(\phi)$ yields
$$
 \frac{1}{\Lambda}\le\|\mathcal{T}|_{L^{2}_{0}(\mu)}\|<\frac{1}{p} .
$$
This proves the gap independently of the spectral formula in Section~\ref{pa:sec:green}.

\section{The positive branch and the sharp frequency threshold}\label{sec:threshold}

Fix $\gamma,\beta>0$ and set $\omega_{*}=\beta^{2}/(4\gamma)$. 
For $\omega>0$, the condition $\beta\ge2\sqrt{\gamma\omega}$ in~\eqref{eq:parameter-range} is equivalent to $\omega\le\omega_{*}$, so the results of Sections~\ref{pa:sec:prelim}--\ref{sec:quant} apply for every $\omega\in(0,\omega_{*}]$. 
At the double root $\omega=\omega_{*}$ the positive branch ends, although the radial linearization remains invertible.
The branch therefore continues locally as a family of real standing waves. 
We show that above $\omega_{*}$ every nonzero radial solution oscillates at infinity.
The same argument applied to spherical means rules out solutions of one sign without any symmetry assumption.

\subsection{The centered branch and its derivative}
\begin{corollary}[Frequency branch]\label{cor:global-branch}
Fix $N\ge2$, $1<p<p_{S}(N)$ and $\gamma,\beta>0$. 
Set $\omega_{*}=\frac{\beta^{2}}{4\gamma}$. 
For $\omega>0$, set $\mathcal{P}_{\omega}=\gamma\Delta^{2}-\beta\Delta+\omega I$.
For each $\omega\in(0,\omega_{*}]$, let $u_{\omega}$ be the positive profile of~\eqref{pa:eq:profile} centered at the origin. 
With $L_{+,\omega}=\mathcal{P}_{\omega}-pu_{\omega}^{p-1}$, the map
$$
 (0,\omega_{*}]\ni\omega\longmapsto u_{\omega}\in H^{4}_{\rm rad}(\R^{N})
$$
is $C^{1}$ and satisfies
$$
 L_{+,\omega}\partial_{\omega} u_{\omega}=-u_{\omega}\quad\text{in }\R^{N}
 \qquad\forall\omega\in(0,\omega_{*}].
$$
The derivative at $\omega_{*}$ is taken from the left.
\end{corollary}

\begin{proof}
\emph{Step 1. Differentiability of the equation.}
We use the even extension for positivity and the odd extension for continuation.  Write $H^{4}_{\rm rad}$ for the real space $H^{4}_{\rm rad}(\R^{N})$ and set
$$
 \begin{aligned}
 G_{\rm e}(t)&=|t|^{p},\qquad G_{\rm o}(t)=|t|^{p-1}t
                              &&\forall t\in\R,\\
 F_{j}(\omega,v)&=\mathcal{P}_{\omega} v-G_{j}(v)
                              &&\forall j\in\{\mathrm{e},\mathrm{o}\}.
 \end{aligned}
$$
As in Corollary~\ref{cor:profiles}, Sobolev embedding gives
$$
 H^{4}_{\rm rad}\hookrightarrow L^{2p}(\R^{N}),\qquad
 2p<\frac{2(N+4)}{N-4}<\frac{2N}{N-8}\quad\text{if }N>8 .
$$
For either extension, $G_{j}(0)=0$ and $|G_{j}'(t)|=p|t|^{p-1}$.
The superposition argument of Proposition~\ref{prop:PS}\textup{(i)} with $q=2p$ gives
$$
 G_{j}\in C^{1}(L^{2p}(\R^{N}),L^{2}(\R^{N})),\qquad
 \|G_{j}'(v)\phi\|_{2}\le p\|v\|_{2p}^{p-1}\|\phi\|_{2p}.
$$
Thus $F_{j}$ is $C^{1}$ from $(0,\infty)\times H^{4}_{\rm rad}$ to
$L^{2}_{\rm rad}(\R^{N})$, with
$$
 \partial_{\omega} F_{j}(\omega,v)=v,\qquad
 D_{v} F_{j}(\omega,v)\phi=\mathcal{P}_{\omega}\phi-G_{j}'(v)\phi .
$$

\smallskip\noindent\emph{Step 2. Invertibility of the radial derivative.}
Fix $\omega_{0}\in(0,\omega_{*}]$ and write $u=u_{\omega_{0}}$. 
By Lemma~\ref{pa:lem:kernels}\textup{(iii)}, $u\in H^{4}_{\rm rad}$.
Since $u>0$,  we have $F_{\rm e}(\omega_{0},u)=F_{\rm o}(\omega_{0},u)=0$ and
$$
 D_{v} F_{\rm e}(\omega_{0},u)=D_{v} F_{\rm o}(\omega_{0},u)
 =\mathcal{P}_{\omega_{0}}-pu^{p-1}=L_{+,\omega_{0}}.
$$
The operator $\mathcal{P}_{\omega_{0}}\colon H^{4}_{\rm rad}\to L^{2}_{\rm rad}(\R^{N})$ is an isomorphism by the symbol bounds
$$
 0<\min\{\gamma,\beta/2,\omega_{0}\}
 \le\frac{\gamma|\xi|^{4}+\beta|\xi|^{2}+\omega_{0}}{(1+|\xi|^{2})^{2}}
 \le\max\{\gamma,\beta/2,\omega_{0}\}\quad\forall\xi\in\R^{N} .
$$
By Lemma~\ref{pa:lem:kernels}, $u$ is bounded and vanishes at infinity. 
Multiplication by $\mathbf{1}_{B_{R}}u^{p-1}$ is compact from $H^{4}_{\rm rad}$ to $L^{2}_{\rm rad}$ by Rellich, and
$$
 \sup_{\|\phi\|_{H^{4}_{\rm rad}}\le1}
 \|\mathbf{1}_{\R^{N}\setminus B_{R}}u^{p-1}\phi\|_{2}
 \le\sup_{|x|\ge R}u(x)^{p-1}\longrightarrow0
 \quad\text{as }R\to\infty .
$$
Thus $L_{+,\omega_{0}}$ is Fredholm of index zero.
By Theorem~\ref{nd:thm:radial-gap}\textup{(i)},
$$
 \ker(L_{+,\omega_{0}}|_{H^{4}_{\rm rad}})
 \subseteq\{\phi\in H^{2}_{\rm rad}(\R^{N})\mid\gamma L_{p}\phi=0\}
 =\{0\}.
$$
Hence $L_{+,\omega_{0}}$ is an isomorphism, including at $\omega_{*}$.

\smallskip\noindent\emph{Step 3. Identification of the branch.}
The implicit function theorem gives an open interval $J\subset(0,\infty)$ about $\omega_{0}$ and locally unique $v_{j}\in C^{1}(J,H^{4}_{\rm rad})$ such that
$$
 v_{j}(\omega_{0})=u,\qquad F_{j}(\omega,v_{j}(\omega))=0
 \qquad\forall\omega\in J,\quad\forall j\in\{\mathrm{e},\mathrm{o}\}.
$$
Local uniqueness means that there is a ball $B\subset H^{4}_{\rm rad}$ about $u$ such that, for every $\omega\in J$ and each $j$, $v_{j}(\omega)$ is the only zero of $F_{j}(\omega,\cdot)$ in $B$. 
Shrink $J$ so that both branches remain nonzero. For
$\omega\in J\cap(0,\omega_{*}]$, Lemma~\ref{pa:lem:kernels}\textup{(ii)}
gives
$$
 \mathcal{P}_{\omega} v_{\rm e}(\omega)=|v_{\rm e}(\omega)|^{p}
 \quad\Longrightarrow\quad v_{\rm e}(\omega)>0 .
$$
By Proposition~\ref{prop:symmetry-N}, $v_{\rm e}(\omega)$ has a unique maximum. 
Radial symmetry forces it to be at the origin.
By Theorem~\ref{nd:thm:full-range}\textup{(i)} and positivity,
$$
 v_{\rm e}(\omega)=u_{\omega},\qquad
 F_{\rm o}(\omega,v_{\rm e}(\omega))
 =F_{\rm e}(\omega,v_{\rm e}(\omega))=0 .
$$
Since $v_{\rm e}(\omega)\in B$, local uniqueness for $F_{\rm o}$ therefore gives, after shrinking $J$,
$$
 v_{\rm o}(\omega)=v_{\rm e}(\omega)=u_{\omega}
 \qquad\forall\omega\in J\cap(0,\omega_{*}].
$$
The local branches thus agree on overlaps in $(0,\omega_{*}]$.
Differentiating in $L^{2}$ yields
$$
 0=u_{\omega}+\mathcal{P}_{\omega}\partial_{\omega} u_{\omega}
     -pu_{\omega}^{p-1}\partial_{\omega} u_{\omega}
  =u_{\omega}+L_{+,\omega}\partial_{\omega} u_{\omega} .
$$
At $\omega_{0}=\omega_{*}$ both local branches are defined on an open interval, so
\[
 \lim_{h\downarrow0}
 \frac{u_{\omega_{*}}-u_{\omega_{*}-h}}{h}
 =v_{\rm e}'(\omega_{*})=v_{\rm o}'(\omega_{*})\quad\text{in }H^{4}_{\rm rad} .\qedhere
\]
\end{proof}


\subsection{Sign change and radial oscillation above the threshold}\label{sec:oscillation}

Bonheure et al.~\cite[Theorem~3.7]{BCdSN} proved that, for $\omega>\omega_{*}$ and $1<p<p_{S}(N)$, every nonzero real radial $H^{2}$ solution changes sign.
In their notation, $\sigma=(p-1)/2$, so that for $N\ge5$ the condition $\sigma<4/(N-4)$ is equivalent to $p<p_{S}(N)$.
For $p=3$ and $N=2,3$, the argument of Bonheure and Nascimento~\cite[Section~6, Step~3 of the proof of Theorem~1.4]{BN} already shows that least-action solutions in the real radial class take both signs at arbitrarily large radii.
Here we give a direct proof of oscillation for all nonzero real radial solutions in the full range  $1<p<p_{S}(N)$. 
The key is to allow an arbitrary continuous coefficient vanishing at infinity in the radial equation. 
This makes the argument applicable to spherical means as well.

\Needspace{8\baselineskip}
\begin{proposition}[Sign change and radial oscillation]\label{prop:radial-oscillation}
Let $N\ge2$, $\gamma,\beta>0$, $1<p<p_{S}(N)$, and
$\omega>\omega_{*}=\frac{\beta^{2}}{4\gamma}$. Every nonzero real
$H^{2}(\R^{N})$ solution of
$$
 \gamma\Delta^{2}v-\beta\Delta v+\omega v=|v|^{p-1}v
 \quad\text{in }\R^{N}
$$
changes sign. If $v$ is radial, it takes both positive and negative
values at arbitrarily large radii.
\end{proposition}

\begin{proof}
\emph{Step 1. Regularity and decay.}
We need $C^{4}$ regularity for spherical averaging and decay for
the limiting equation. With $\mathcal{P}_{\omega_{*}}=\gamma(-\Delta+\frac{\beta}{2\gamma})^{2}$,
write
$$
 \begin{aligned}
 \mathcal{P}_{\omega_{*}}v&=|v|^{p-1}v-(\omega-\omega_{*})v,\\
 v&=\mathcal{P}_{\omega_{*}}^{-1}(|v|^{p-1}v)-(\omega-\omega_{*})\mathcal{P}_{\omega_{*}}^{-1}v .
 \end{aligned}
$$
Here we invert in $\mathscr{S}'(\R^{N})$ as in
Lemma~\ref{pa:lem:kernels}\textup{(ii)}. If $v\in L^{r}(\R^{N})$ with
$p<r<\infty$, then~\eqref{eq:elliptic-Lq} at the double root gives
$$
 \begin{aligned}
 \|\mathcal{P}_{\omega_{*}}^{-1}(|v|^{p-1}v)\|_{W^{4,r/p}}
     &\le C\||v|^{p-1}v\|_{r/p}=C\|v\|_{r}^{p},\\
 \|\mathcal{P}_{\omega_{*}}^{-1}v\|_{W^{4,r}}
     &\le C\|v\|_{r}.
 \end{aligned}
$$
For $N\ge5$ start at $r_{0}=2N/(N-4)>p$.
The exponent $s$ in~\eqref{eq:bootstrap-exponents} works for both terms since
$$
 \frac{1}{r}-\frac{4}{N}<\frac{1}{s}=\frac{p}{r}-\frac{4}{N}<\frac{1}{r}
 \qquad\forall r\ge r_{0}\ \text{with }r/p<N/4 .
$$
Both terms therefore embed into $L^{s}$, and
$$
 \|v\|_{s}\le C\big(\|v\|_{r}^{p}+(\omega-\omega_{*})\|v\|_{r}\big).
$$
The iteration reaches $r/p\ge N/4$ in finitely many steps since
$$
 \frac{1}{r}-\frac{1}{s}=\frac{4}{N}-\frac{p-1}{r}
 \ge\frac{4}{N}-\frac{p-1}{r_{0}}>0 .
$$
Strict inequality $r/p>N/4$ gives boundedness. At equality take
any finite $s>r$ and use
$$
 W^{4,r/p}(\R^{N})\hookrightarrow L^{s}(\R^{N}),\qquad
 W^{4,r}(\R^{N})\hookrightarrow L^{r}(\R^{N})\cap L^{\infty}(\R^{N})
 \hookrightarrow L^{s}(\R^{N}).
$$
Then $s/p>N/4$ and one further step suffices. For $N=4$ start
with any $r>\max\{2,p\}$. For $N=2,3$ boundedness follows directly
from $H^{2}(\R^{N})\hookrightarrow L^{\infty}(\R^{N})$.

Since $v\in L^{2}\cap L^{\infty}$, interpolation and~\eqref{eq:elliptic-Lq}
give, for every finite $q>N$,
$$
 \mathcal{P}_{\omega_{*}}v=|v|^{p-1}v-(\omega-\omega_{*})v\in L^{q}(\R^{N}),
 \qquad v\in W^{4,q}(\R^{N}).
$$
Uniform continuity and square integrability imply $v(x)\to0$ as
$|x|\to\infty$. By the chain rule,
$$
 \partial_{j}(\mathcal{P}_{\omega_{*}}v)
 =\bigl(p|v|^{p-1}-(\omega-\omega_{*})\bigr)\partial_{j}v\in L^{q}
 \quad\forall j\in\{1,\ldots,N\} .
$$
Commuting derivatives with $\mathcal{P}_{\omega_{*}}^{-1}$ in $\mathscr{S}'$
and applying~\eqref{eq:elliptic-Lq} once more gives
$$
 \|v\|_{W^{5,q}}\le C_{q}\|\mathcal{P}_{\omega_{*}}v\|_{W^{1,q}}<\infty,
 \qquad v\in C^{4}(\R^{N})
$$
by Sobolev embedding. Both sides of the equation are now continuous, so it holds pointwise in $\R^{N}$.

\smallskip\noindent
\emph{Step 2. Reduction to a radial equation.}
Write $\Delta_{r}=\partial_{r}^{2}+(N-1)r^{-1}\partial_{r}$.
For any real $\zeta\in C(0,\infty)$ tending to zero at infinity,
we claim that every nontrivial real $C^{4}$ solution of
$$
 \gamma\Delta_{r}^{2}w-\beta\Delta_{r}w+(\omega-\zeta(r))w=0
 \qquad\text{on }(0,\infty)
$$
takes both signs on every tail. Expanding $\Delta_{r}^{2}$ gives
$$
 \Delta_{r}^{2} w=w^{(4)}+\frac{2(N-1)}{r} w^{(3)}
 +\frac{(N-1)(N-3)}{r^{2}}\left(w''-\frac{w'}{r}\right).
$$
Hence for $r>0$,
$$
 \begin{aligned}
 w^{(4)}
 &=\frac{\zeta(r)-\omega}{\gamma}w
   +\left(\frac{\beta(N-1)}{\gamma r}
           +\frac{(N-1)(N-3)}{r^{3}}\right)w'\\
 &\quad+\left(\frac{\beta}{\gamma}
           -\frac{(N-1)(N-3)}{r^{2}}\right)w''
   -\frac{2(N-1)}{r}w^{(3)}.
 \end{aligned}
$$
Thus the Cauchy data satisfy
$$
 \mathbf{y}=(w,w',w'',w^{(3)})^{\mathsf{T}},\qquad
 \mathbf{y}'=A(r)\mathbf{y},\qquad
 A(r)\longrightarrow A_{\infty}=
 \begin{pmatrix}
 0&1&0&0\\0&0&1&0\\0&0&0&1\\
 -\frac{\omega}{\gamma}&0&\frac{\beta}{\gamma}&0
 \end{pmatrix}
$$
as $r\to\infty$. The last row of the companion matrix $A(r)$
consists of the four coefficients above. Since $A$ is continuous,
uniqueness for the Cauchy problem gives
$$
 w\not\equiv0\quad\Longrightarrow\quad
 |\mathbf{y}(r)|>0\qquad\forall r>0 .
$$

\smallskip\noindent\emph{Step 3. Oscillation of the limiting equation.}
Suppose, after changing the sign of $w$ if necessary, that
$w\ge0$ on $[R,\infty)$. Choose $r_{n}\ge R$ tending to infinity.
Normalizing the full Cauchy vector retains a nontrivial limit even
at a zero of $w$. By compactness of the unit sphere, along a subsequence,
$$
 \mathbf{y}_{n}(s)=\frac{\mathbf{y}(r_{n}+s)}{|\mathbf{y}(r_{n})|}\quad\forall s\ge0,\qquad
 \mathbf{y}_{n}(0)\to\mathbf{y}_{\infty}(0)\in\mathbb{S}^{3} .
$$
Fix $T>0$ and set $\mathbf{y}_{\infty}(s)=e^{sA_{\infty}}\mathbf{y}_{\infty}(0)$. Since
$$
 \sup_{0\le s\le T}\|A(r_{n}+s)-A_{\infty}\|
 \le\sup_{r\ge r_{n}}\|A(r)-A_{\infty}\|\longrightarrow0,
$$
the matrices $A(r_{n}+s)$ are uniformly bounded on $[0,T]$, say by
$C>0$. Since the normalizing denominator is independent of $s$,
the difference satisfies
$$
 (\mathbf{y}_{n}-\mathbf{y}_{\infty})'(s)
 =A(r_{n}+s)(\mathbf{y}_{n}-\mathbf{y}_{\infty})(s)
+\big(A(r_{n}+s)-A_{\infty}\big)\mathbf{y}_{\infty}(s).
$$
Integrating on $[0,s]\subset[0,T]$ and applying Gronwall's inequality
gives
$$
 \begin{aligned}
 \sup_{[0,T]}|\mathbf{y}_{n}-\mathbf{y}_{\infty}|
 &\le e^{CT}\bigg( |\mathbf{y}_{n}(0)-\mathbf{y}_{\infty}(0)|\\
 &\qquad+T\sup_{[0,T]}\|A(r_{n}+\cdot)-A_{\infty}\|
                  \sup_{[0,T]}|\mathbf{y}_{\infty}|\bigg)
 \longrightarrow0 .
 \end{aligned}
$$
This holds for each $T>0$.
The first component $w_{\infty}$ therefore satisfies
$$
 w_{\infty}(s)=\lim_{n\to\infty}
 \frac{w(r_{n}+s)}{|\mathbf{y}(r_{n})|}\ge0\qquad\forall s\ge0 .
$$
By the companion form of $A_{\infty}$,
$$
 \begin{aligned}
 \mathbf{y}_{\infty}&=(w_{\infty},w_{\infty}',w_{\infty}'',w_{\infty}^{(3)})^{\mathsf{T}},\\
 \gamma w_{\infty}^{(4)}-\beta w_{\infty}''+\omega w_{\infty}&=0 .
 \end{aligned}
$$
Thus $w_{\infty}\not\equiv0$ since $|\mathbf{y}_{\infty}(0)|=1$.
For $\omega>\omega_{*}$ the characteristic equation gives
$$
 \gamma z^{4}-\beta z^{2}+\omega=0,\qquad
 z^{2}=\frac{\beta\pm i\sqrt{4\gamma\omega-\beta^{2}}}{2\gamma}.
$$
The four roots are $\pm a\pm ib$ with $a,b>0$. Indeed,
$$
 a^{2}-b^{2}=\frac{\beta}{2\gamma},\qquad
 a^{2}+b^{2}=\sqrt{\frac{\omega}{\gamma}},
$$
so
$$
 a^{2}=\frac{2\sqrt{\gamma\omega}+\beta}{4\gamma}>0,\qquad
 b^{2}=\frac{2\sqrt{\gamma\omega}-\beta}{4\gamma}>0 .
$$
It follows that
$$
 w_{\infty}(s)=\sum_{\sigma=\pm1}e^{\sigma as}
        \big(c_{\sigma}\cos(bs)+d_{\sigma}\sin(bs)\big).
$$
If $(c_{+},d_{+})\ne(0,0)$, multiply $w_{\infty}(s)$ by $e^{-as}$.
Otherwise, multiply by $e^{as}$: the coefficients of the decaying
modes are then not both zero. In either case the resulting function
is nonnegative and has the form
$$
 M\cos(bs-\theta)+o(1)\qquad\text{as }s\to\infty
$$
for some $M>0$ and $\theta\in[0,2\pi)$. At
$s=(\theta+n\pi)/b$ this is $(-1)^{n} M+o(1)$ as $n\to\infty$.
This contradicts $w_{\infty}\ge0$ and proves the claim.
For radial $v$, Step~1 allows us to take $w=v$ and
$\zeta=|v|^{p-1}$. Thus $v$ takes both signs on every tail.

\smallskip\noindent
\emph{Step 4. Spherical means.}
Suppose now that $v$ has one sign. By oddness we may assume
$v\ge0$. With $\dd\sigma_{0}=|\mathbb{S}^{N-1}|^{-1}\dd\sigma$, set
$$
 m(r)=\int_{\mathbb{S}^{N-1}}v(r\theta)\dd\sigma_{0}(\theta),
 \qquad m_{p}(r)=\int_{\mathbb{S}^{N-1}}v(r\theta)^{p}\dd\sigma_{0}(\theta).
$$
Since $v\in C^{4}$ and is positive on some ball,
$m\in C^{4}(0,\infty)$, $m\not\equiv0$ and $m_{p}\in C(0,\infty)$.
To write $m_{p}$ as a continuous multiple of $m$, including at its
zeros, note that for each $r>0$,
$$
 0\le v(r\theta)^{p}\le \Big(\max_{|x|=r}v(x)^{p-1}\Big)v(r\theta).
$$
Integrating over the sphere yields
$$
 0\le m_{p}(r)\le m(r)\max_{|x|=r}v(x)^{p-1}.
$$
Thus $m(r)=0$ implies $m_{p}(r)=0$. We have $m_{p}=\zeta m$ throughout
$(0,\infty)$ if we set
$$
 \zeta(r)=
 \begin{cases}
   \frac{m_{p}(r)}{m(r)},&m(r)>0,\\
   0,&m(r)=0.
 \end{cases}
$$
By Step~1,
$$
 0\le \zeta(r)\le \max_{|x|=r}v(x)^{p-1}\longrightarrow0
 \qquad\text{as }r\to\infty.
$$

The quotient is continuous where $m>0$. If $m(r_{0})=0$ for some
$r_{0}>0$, continuity and nonnegativity give $v=0$ on $|x|=r_{0}$.
By uniform continuity on a closed annulus about this sphere,
$$
 \begin{aligned}
 0\le \zeta(r)&\le \max_{|x|=r}v(x)^{p-1}\\
 &=\sup_{\theta\in\mathbb{S}^{N-1}}
    |v(r\theta)-v(r_{0}\theta)|^{p-1}
 \longrightarrow0=\zeta(r_{0})\qquad\text{as }r\to r_{0} .
 \end{aligned}
$$
Thus $\zeta\in C(0,\infty)$. For either $f=v$ or $f=\Delta v$ we have
$f\in C^{2}$, so differentiation under the integral is valid twice.
In polar coordinates,
$$
 \Delta f=\Delta_{r} f+r^{-2}\Delta_{\mathbb{S}^{N-1}}f,\qquad
 \int_{\mathbb{S}^{N-1}}\Delta_{\mathbb{S}^{N-1}}[f(r\,\cdot)](\theta)
          \dd\sigma_{0}(\theta)=0\quad\forall r>0
$$
by the divergence theorem on the sphere. Applying this successively gives
$$
 \begin{aligned}
 \int_{\mathbb{S}^{N-1}}\Delta v(r\theta)\dd\sigma_{0}(\theta)
 &=m''(r)+\frac{N-1}{r}m'(r)=\Delta_{r} m(r),\\
 \int_{\mathbb{S}^{N-1}}\Delta^{2}v(r\theta)\dd\sigma_{0}(\theta)
 &=\Delta_{r}\int_{\mathbb{S}^{N-1}}\Delta v(r\theta)\dd\sigma_{0}(\theta)\\
 &=\Delta_{r}^{2}m(r).
 \end{aligned}
$$
Averaging the equation and using $|v|^{p-1}v=v^{p}$, we obtain
$$
 \gamma\Delta_{r}^{2}m-\beta\Delta_{r}m+\omega m=m_{p}=\zeta m
 \qquad\text{on }(0,\infty).
$$
By Steps~2 and~3 the nontrivial mean $m$ takes both signs on
every tail, contradicting $m\ge0$.
\end{proof}

\begin{proof}[Proof of Theorem~\ref{thm:frequency-threshold}]
Part~\textup{(iii)} is Proposition~\ref{prop:radial-oscillation}.
For~\textup{(i)}, we combine this proposition with
Theorem~\ref{nd:thm:full-range}\textup{(i)} to obtain, for every $N\ge2$,
$\gamma,\beta>0$ and $1<p<p_{S}(N)$,
$$
 \{\omega>0\mid\eqref{pa:eq:profile}\text{ has a positive }H^{2}(\R^{N})
 \text{ solution}\}
= (0,\omega_{*}].
$$
For a related approach by approximation on expanding balls, see~\cite{CLRT}.

For~\textup{(ii)}, Corollary~\ref{cor:global-branch} gives the $C^{1}$
dependence of $u_{\omega}$ on $\omega$ up to $\omega_{*}$. Taking
$\omega_{0}=\omega_{*}$ in Steps~2 and~3 of its proof, we obtain the
invertibility of the radial linearization and the locally unique
$C^{1}$ continuation $v_{\rm o}$ of $u_{\omega}$ to an open interval
$J$ about $\omega_{*}$, on which $v_{\rm o}$ and $v_{\rm e}$ are nonzero.

For every $\omega\in J$
with $\omega>\omega_{*}$, Proposition~\ref{prop:radial-oscillation} gives
oscillation of $v_{\rm o}(\omega)$ at infinity. The auxiliary solution
$v=v_{\rm e}(\omega)$ also changes sign. If $v\ge0$, the same
proposition applies. If $v\le0$, testing against $v$ gives
$$
 0<\int_{\R^{N}}\big(\gamma|\Delta v|^{2}+\beta|\nabla v|^{2}+\omega v^{2}\big)\dd x
 =\int_{\R^{N}}|v|^{p} v\dd x\le0 .
$$
Hence $\omega_{*}$ is the last frequency at which the continued
branch of radial standing waves is positive.
\end{proof}

\subsection*{Declaration of competing interests}
The authors declare that they have no competing interests.


\subsection*{Acknowledgments}
S.~Alarc\'on acknowledges support from FONDECYT grants 1211766 and
1221365 and from Universidad T\'ecnica Federico Santa Mar\'ia projects
PI\_LIR\_25\_11 and PI\_LIR\_26\_18. B.~Aceit\'on acknowledges support
from Universidad T\'ecnica Federico Santa Mar\'ia through Beca de
Mag\'ister No.~165/2026.

\subsection*{Use of AI}
During the preparation of this manuscript, the authors were assisted by AI in checking intermediate algebraic calculations, verifying bibliographic references, organizing the structure, and improving language clarity. All outputs were independently audited and rewritten by the authors, who assume full responsibility for the mathematical rigor and accuracy of the final publication.



\begin{thebibliography}{99}
\setlength{\itemsep}{4pt plus 1pt minus 0.5pt}
\setlength{\baselineskip}{.95\baselineskip}

\bibitem{Allegretto85}
W.~Allegretto,
\emph{Sturmian theorems for second order systems},
Proc.\ Amer.\ Math.\ Soc.\ \textbf{94} (1985), no.~2, 291--296.
\href{https://doi.org/10.1090/S0002-9939-1985-0784181-8}{doi:10.1090/S0002-9939-1985-0784181-8}.

\bibitem{Allegretto86}
W.~Allegretto,
\emph{Positive solutions and spectral properties of weakly coupled elliptic systems},
J.\ Math.\ Anal.\ Appl.\ \textbf{120} (1986), no.~2, 723--729.
\href{https://doi.org/10.1016/0022-247X(86)90191-5}{doi:10.1016/0022-247X(86)90191-5}.

\bibitem{AtkinsonHan}
K.~Atkinson and W.~Han,
\emph{Spherical Harmonics and Approximations on the Unit Sphere: An Introduction},
Lecture Notes in Math. \textbf{2044}, Springer, Berlin, Heidelberg, 2012.
\href{https://doi.org/10.1007/978-3-642-25983-8}{doi:10.1007/978-3-642-25983-8}.

\bibitem{Barta}
J.~Barta,
\emph{Sur la vibration fondamentale d'une membrane},
C.\ R.\ Acad.\ Sci.\ Paris \textbf{204} (1937), 472--473.

\bibitem{BCdSN}
D.~Bonheure, J.-B.~Cast\'eras, E.~Moreira dos Santos, and R.~Nascimento,
\emph{Orbitally stable standing waves of a mixed dispersion nonlinear
Schr\"odinger equation}, SIAM J.\ Math.\ Anal.\ \textbf{50} (2018), no.~5, 5027--5071.
\href{https://doi.org/10.1137/17M1154138}{doi:10.1137/17M1154138}.


\bibitem{BN}
D.~Bonheure and R.~Nascimento,
\emph{Waveguide solutions for a nonlinear Schr\"odinger equation
with mixed dispersion}, in \emph{Contributions to Nonlinear Elliptic
Equations and Systems}, Progr.\ Nonlinear Differential Equations Appl.,
vol.~86, Birkh\"auser, Cham, 2015, pp.~31--53.
\href{https://doi.org/10.1007/978-3-319-19902-3_4}{doi:10.1007/978-3-319-19902-3\_4}.

\bibitem{Brezis}
H.~Brezis,
\emph{Functional Analysis, Sobolev Spaces and Partial Differential Equations},
Universitext, Springer, New York, 2011.
\href{https://doi.org/10.1007/978-0-387-70914-7}{doi:10.1007/978-0-387-70914-7}.

\bibitem{BS}
J.~Busca and B.~Sirakov,
\emph{Symmetry results for semilinear elliptic systems in the whole space},
J.\ Differential Equations \textbf{163} (2000), no.~1, 41--56.
\href{https://doi.org/10.1006/jdeq.1999.3701}{doi:10.1006/jdeq.1999.3701}.

\bibitem{CLRT}
D.~Cassani, Z.~Liu, G.~Romani, and A.~Tarsia,
\emph{Positive radial ground states for nonlinear biharmonic equations:
maximum principles and expanding-domain approximation},
\href{https://arxiv.org/abs/2609.11773}{arXiv:2609.11773} (v2, 11 September 2026).

\bibitem{CassaniRomani}
D.~Cassani and G.~Romani,
\emph{Normalised Hamiltonian elliptic systems: a Gagliardo--Nirenberg
inequality for bilinear mass}, preprint,
\href{https://arxiv.org/abs/2610.08774}{arXiv:2610.08774}
(v1, 6 October 2026; v2, 26 October 2026; v3, 2 December 2026).

\bibitem{CGNT}
S.-M.~Chang, S.~Gustafson, K.~Nakanishi, and T.-P.~Tsai,
\emph{Spectra of linearized operators for NLS solitary waves},
SIAM J.\ Math.\ Anal.\ \textbf{39} (2007), no.~4, 1070--1111.
\href{https://doi.org/10.1137/050648389}{doi:10.1137/050648389}.

\bibitem{ChenWangGap}
M.-F.~Chen and F.-Y.~Wang,
\emph{Estimation of spectral gap for elliptic operators},
Trans.\ Amer.\ Math.\ Soc.\ \textbf{349} (1997), no.~3, 1239--1267.
\href{https://doi.org/10.1090/S0002-9947-97-01812-6}{doi:10.1090/S0002-9947-97-01812-6}.

\bibitem{ChenWang}
R.~Chen and J.~Wang,
\emph{Uniqueness and nondegeneracy of positive solutions for a quadratic
Schr\"odinger system},
\href{https://arxiv.org/abs/2612.05010v1}{arXiv:2612.05010v1} (2026).

\bibitem{ChoiHongSeok}
W.~Choi, Y.~Hong, and J.~Seok,
\emph{Uniqueness and symmetry of ground states for higher-order equations},
Calc.\ Var.\ Partial Differential Equations \textbf{57} (2018),
no.~3, Paper No.~77.
\href{https://doi.org/10.1007/s00526-018-1362-6}{doi:10.1007/s00526-018-1362-6}.

\bibitem{DjelloutWu}
H.~Djellout and L.~Wu,
\emph{Lipschitzian norm estimate of one-dimensional Poisson equations
and applications},
Ann.\ Inst.\ Henri Poincar\'e Probab.\ Stat.\ \textbf{47} (2011),
no.~2, 450--465.
\href{https://doi.org/10.1214/10-AIHP360}{doi:10.1214/10-AIHP360}.

\bibitem{Dunninger}
D.~R.~Dunninger,
\emph{A Picone integral identity for a class of fourth order elliptic
differential inequalities},
Atti Accad.\ Naz.\ Lincei Rend.\ Cl.\ Sci.\ Fis.\ Mat.\ Natur.\ (8)
\textbf{50} (1971), no.~6, 630--641.
\href{https://www.bdim.eu/item?id=RLINA_1971_8_50_6_630_0}{BDIM}.

\bibitem{FanLiZhang}
S.~Fan, G.-D.~Li, and J.~Zhang,
\emph{Symmetry, uniqueness and nondegeneracy of positive solutions of the Choquard equation},
\href{https://arxiv.org/abs/2611.02980v1}{arXiv:2611.02980v1} (2026).

\bibitem{FIP}
G.~Fibich, B.~Ilan, and G.~Papanicolaou,
\emph{Self-focusing with fourth-order dispersion}, SIAM J.\ Appl.\ Math.
\textbf{62} (2002), no.~4, 1437--1462.
\href{https://doi.org/10.1137/S0036139901387241}{doi:10.1137/S0036139901387241}.

\bibitem{FL}
R.~L.~Frank and E.~Lenzmann,
\emph{Uniqueness of non-linear ground states for fractional Laplacians in $\R$},
Acta Math.\ \textbf{210} (2013), no.~2, 261--318.
\href{https://doi.org/10.1007/s11511-013-0095-9}{doi:10.1007/s11511-013-0095-9}.

\bibitem{FLS}
R.~L.~Frank, E.~Lenzmann, and L.~Silvestre,
\emph{Uniqueness of radial solutions for the fractional Laplacian},
Comm.\ Pure Appl.\ Math. \textbf{69} (2016), no.~9, 1671--1726.
\href{https://doi.org/10.1002/cpa.21591}{doi:10.1002/cpa.21591}.

\bibitem{GermainSwan}
G.~Germain and Y.~Swan,
\emph{A note on one-dimensional Poincar\'e inequalities by Stein-type integration},
Bernoulli \textbf{29} (2023), no.~2, 1714--1740.
\href{https://doi.org/10.3150/22-BEJ1518}{doi:10.3150/22-BEJ1518}.

\bibitem{GT}
D.~Gilbarg and N.~S.~Trudinger,
\emph{Elliptic Partial Differential Equations of Second Order},
2nd ed., reprint of the 1998 edition, Classics in Mathematics,
Springer-Verlag, Berlin, 2001.
\href{https://doi.org/10.1007/978-3-642-61798-0}{doi:10.1007/978-3-642-61798-0}.

\bibitem{GlueckMironchenko}
J.~Gl\"uck and A.~Mironchenko,
\emph{Stability criteria for positive semigroups on ordered Banach spaces},
J.\ Evol.\ Equ.\ \textbf{25} (2025), Paper No.~12.
\href{https://doi.org/10.1007/s00028-024-01044-8}{doi:10.1007/s00028-024-01044-8}.

\bibitem{GP}
Q.~Guo and Y.~Pu,
\emph{Nondegeneracy and uniqueness of positive finite-energy solutions
of the Lane--Emden system with positive mass},
preprint, version~1, 17 December 2026,
\href{https://arxiv.org/abs/2612.27695v1}{arXiv:2612.27695v1}.

\bibitem{HulshofVdV}
J.~Hulshof and R.~van der Vorst,
\emph{Differential systems with strongly indefinite variational structure},
J.~Funct.\ Anal.\ \textbf{114} (1993), no.~1, 32--58.
\href{https://doi.org/10.1006/jfan.1993.1062}{doi:10.1006/jfan.1993.1062}.

\bibitem{Jaros}
J.~Jaro\v{s},
\emph{Picone's identity for the $p$-biharmonic operator with applications},
Electron.\ J.\ Differential Equations \textbf{2011} (2011),
\href{https://ejde.math.txstate.edu/Volumes/2011/122/jaros.pdf}{no.~122, 1--6}.

\bibitem{KarpmanShagalov}
V.~I.~Karpman and A.~G.~Shagalov,
\emph{Stability of solitons described by nonlinear Schr\"odinger-type
equations with higher-order dispersion}, Phys.\ D \textbf{144} (2000),
nos.~1--2, 194--210.
\href{https://doi.org/10.1016/S0167-2789(00)00078-6}{doi:10.1016/S0167-2789(00)00078-6}.

\bibitem{Kwong}
M.~K.~Kwong,
\emph{Uniqueness of positive solutions of $\Delta u-u+u^{p}=0$ in $\mathbb{R}^{n}$},
Arch.\ Rational Mech.\ Anal.\ \textbf{105} (1989), no.~3, 243--266.
\href{https://doi.org/10.1007/BF00251502}{doi:10.1007/BF00251502}.

\bibitem{LiuRomaniSu}
Z.~Liu, G.~Romani, and Y.~Su,
\emph{Mixed-dispersion Schr\"odinger equations and Gagliardo--Nirenberg
inequalities: ground states with critical mass and optimizers},
preprint, \href{https://arxiv.org/abs/2603.26493}{arXiv:2603.26493}
(v1, 27 March 2026; v2, 16 December 2026).


\bibitem{LTW}
X.~Luo, Z.~Tang, and L.~Wang,
\emph{Infinitely many solutions for nonlinear fourth-order Schr\"odinger
equations with mixed dispersion},
Appl.\ Anal.\ \textbf{103} (2024), no.~5, 898--926.
\href{https://doi.org/10.1080/00036811.2023.2213243}{doi:10.1080/\allowbreak{}00036811.\allowbreak{}2023.2213243}.

\bibitem{MaChen2008}
L.~Ma and D.~Chen,
\emph{Radial symmetry and monotonicity for an integral equation},
J.\ Math.\ Anal.\ Appl.\ \textbf{342} (2008), no.~2, 943--949.
\href{https://doi.org/10.1016/j.jmaa.2007.12.064}{doi:10.1016/j.jmaa.2007.12.064}.

\bibitem{NataliPastor}
F.~Natali and A.~Pastor,
\emph{The fourth-order dispersive nonlinear Schr\"odinger equation:
orbital stability of a standing wave},
SIAM J.\ Appl.\ Dyn.\ Syst.\ \textbf{14} (2015), 1326--1347.
\href{https://doi.org/10.1137/151004884}{doi:10.1137/151004884}.

\bibitem{Ollivier}
Y.~Ollivier,
\emph{Ricci curvature of Markov chains on metric spaces},
J.~Funct.\ Anal.\ \textbf{256} (2009), no.~3, 810--864.
\href{https://doi.org/10.1016/j.jfa.2008.11.001}{doi:10.1016/j.jfa.2008.11.001}.
Preprint \href{https://arxiv.org/abs/math/0701886v4}{arXiv:math/0701886v4}.

\bibitem{Palais}
R.~S.~Palais,
\emph{Morse theory on Hilbert manifolds}, Topology \textbf{2} (1963), 299--340.
\href{https://doi.org/10.1016/0040-9383(63)90013-2}{doi:10.1016/\allowbreak{}0040-9383(63)90013-2}.

\bibitem{PalaisSym}
R.~S.~Palais, \emph{The principle of symmetric criticality},
Comm.\ Math.\ Phys. \textbf{69} (1979), no.~1, 19--30.
\href{https://doi.org/10.1007/BF01941322}{doi:10.1007/BF01941322}.

\bibitem{Picone}
M.~Picone,
\emph{Sui valori eccezionali di un parametro da cui dipende un'equazione
differenziale lineare ordinaria del second'ordine},
Ann.\ Scuola Norm.\ Sup.\ Pisa Sci.\ Fis.\ Mat.\ (1)
\textbf{11} (1910), 1--144.
\href{https://www.numdam.org/item/ASNSP_1910_1_11__A1_0/}{NUMDAM}.

\bibitem{PucciSerrin}
P.~Pucci and J.~Serrin, \emph{A mountain pass theorem},
J.\ Differential Equations \textbf{60} (1985), no.~1, 142--149.
\href{https://doi.org/10.1016/0022-0396(85)90125-1}{doi:10.1016/\allowbreak{}0022-0396(85)90125-1}.

\bibitem{Salez}
J.~Salez,
\emph{Spectral gap and curvature of monotone Markov chains},
Ann.\ Probab.\ \textbf{52} (2024), no.~3, 1153--1161.
\href{https://doi.org/10.1214/24-AOP1688}{doi:10.1214/24-AOP1688}.
Preprint \href{https://arxiv.org/abs/2305.04688}{arXiv:2305.04688}.

\bibitem{SongZou}
L.~Song and W.~Zou,
\emph{Uniqueness of positive solutions of double-power nonlinear
stationary Schr\"odinger equations: the fixed frequency case and the
fixed mass case}, preprint, version~1, 14 September 2026,
\href{https://arxiv.org/abs/2609.15882v1}{arXiv:2609.15882v1}.

\bibitem{Strauss}
W.~A.~Strauss,
\emph{Existence of solitary waves in higher dimensions},
Comm.\ Math.\ Phys.\ \textbf{55} (1977), no.~2, 149--162.
\href{https://doi.org/10.1007/BF01626517}{doi:10.1007/BF01626517}.

\bibitem{TangBound}
M.~Tang,
\emph{Uniqueness of bound states to $\Delta u-u+|u|^{p-1}u=0$
in $\mathbb{R}^{n}$, $n\ge3$},
Invent.\ Math.\ \textbf{243} (2026), no.~2, 245--291.
\href{https://doi.org/10.1007/s00222-025-01379-0}{doi:10.1007/s00222-025-01379-0}.

\bibitem{vdVorst}
R.~C.~A.~M.~van der Vorst,
\emph{Variational identities and applications to differential systems},
Arch.\ Rational Mech.\ Anal.\ \textbf{116} (1992), no.~4, 375--398.
\href{https://doi.org/10.1007/BF00375674}{doi:10.1007/BF00375674}.

\bibitem{XZZ}
J.~Xia, C.~Zhang, and X.~Zhang,
\emph{Positive solutions to the nonlinear Choquard equation: symmetry, uniqueness, and nondegeneracy},
\href{https://arxiv.org/abs/2611.05138v1}{arXiv:2611.05138v1} (2026).

\end{thebibliography}
\end{document}